\documentclass[11pt,a4paper,reqno,twoside]{amsart}

\usepackage{amsmath,amssymb,amsthm}
\usepackage{microtype}
\usepackage[a4paper,textwidth=160mm,textheight=250mm,centering,
  headheight=12pt,headsep=16pt,footskip=27pt,
  marginparwidth=0pt,marginparsep=0pt]{geometry}
\usepackage{xcolor}
\usepackage[colorlinks=true,linkcolor=blue,citecolor=blue,urlcolor=blue]{hyperref}

\allowdisplaybreaks[4]
\theoremstyle{plain}
\newtheorem{thm}{Theorem}[section]
\newtheorem{lem}[thm]{Lemma}
\newtheorem{prop}[thm]{Proposition}

\theoremstyle{definition}

\theoremstyle{remark}
\newtheorem{rem}[thm]{Remark}
\numberwithin{equation}{section}

\DeclareMathOperator{\Tr}{Tr}

\DeclareMathOperator{\Ran}{Ran}
\DeclareMathOperator{\dist}{dist}
\DeclareMathOperator{\sgn}{sgn}
\DeclareMathOperator{\diag}{diag}
\DeclareMathOperator{\Var}{Var}
\DeclareMathOperator{\arsinh}{arsinh}
\DeclareMathOperator{\arcosh}{arcosh}

\title[Quadratic skew-shift Schr\"odinger operators]{all coupling localization for quadratic skew-shift Schr\"odinger operators}

\author[Jian]{Wenwen Jian}
\author[Shi]{Yunfeng Shi}
\author[Yan]{Dongfeng Yan}
    
    \address[Jian]{School of Mathematics and Statistics, Shanghai Polytechnic University, Shanghai 201209, China
	 }
     \email{wwjian@sspu.edu.cn}
\address[Shi]{School of Mathematics, Sichuan University, Chengdu 610064,
China
	 }
	 \email{yunfengshi@scu.edu.cn}
	 	
\address[Yan] {School of Mathematics and Statistics,
	Zhengzhou University,
	Zhengzhou 450001,
	China}
\email{yandongfeng@zzu.edu.cn}
\date{December 22, 2026}

\begin{document}

\begin{abstract}

In this paper, we study
\[
(H_{\alpha,\theta}u)(n)
=t\bigl(u(n+1)+u(n-1)\bigr)
+f(\{\theta+n^2\alpha\})u(n),~ n\in\mathbb{Z},~ t>0,
\]
where $\{\cdot\}$ denotes the fractional part and $f:[0,1]\to\mathbb R$ is nonconstant, nondecreasing and Lipschitz.
Assume that $f$ has a positive lower slope on a nonempty
subinterval of $(0,1)$.
For each fixed $t>0$ and $\theta\in\mathbb T$, we prove Anderson localization for Lebesgue-almost every $\alpha\in\mathbb T$,
with exact eigenfunction decay rate given by the Lyapunov exponent  $L_\alpha(E)$.


\end{abstract}

\maketitle

\section{Introduction and main results}\label{sec:introduction}
\subsection{The model }
On $\ell^2(\mathbb{Z})$, we consider the quadratic skew-shift Schr\"odinger operators 
\begin{equation}\label{eq:model}
(H_{\alpha,\theta}u)(n)
=t\bigl(u(n+1)+u(n-1)\bigr)
+f(\{\theta+n^2\alpha\})u(n), 
\qquad n\in\mathbb Z.
\end{equation}
Here $t>0$ is the hopping parameter, $\alpha\in\mathbb T=\mathbb R/\mathbb Z$ 
is the frequency and $\theta\in\mathbb T$ is the phase,  $\{s\}=s-\lfloor s\rfloor$ denotes the fractional part of $s\in\mathbb R$.
We assume that the sampling function
$f:[0,1]\to\mathbb R$ satisfies
\begin{equation}\label{eq:lip}
0\le f(v)-f(u)\le M(v-u),\qquad 0\le u<v\le 1,
\end{equation}
with $M=\operatorname{Lip}_{[0,1]}(f)<\infty$. 
We extend $f|_{[0,1)}$ periodically to $\mathbb{R}$ by taking the value $f(0)$ at integers, so that $f$ has a single downward jump of size
\begin{equation}\label{eq:jump}
J_f=f(1)-f(0)>0.
\end{equation}
Our main assumption is a local monotonicity condition: there exist an open interval $I_0\subset(0,1)$ and a constant $a>0$ such that
\begin{equation}\label{eq:lower-slope}
f(v)-f(u)\ge a(v-u),\qquad u,v\in I_0,\quad u<v.
\end{equation}
We call $a$ the local monotonicity constant. 
 Typical examples covered by \eqref{eq:lower-slope} are $f(s)=s$ and $f(s)=\min\{\max\{s-1/4,0\},1/2\}$.

\subsection{Motivation }
The quantum kicked rotor is a standard model for studying
how quantum interference can suppress classical chaotic diffusion.
Early numerical studies \cite{CCIF79} showed that, for suitable
parameters, the rate of energy absorption decreases substantially after
an initial period of diffusion.
Fishman, Grempel and Prange \cite{FGP82} related the Floquet eigenvalue problem to an Anderson-type lattice model, and provided a localization explanation of this behavior. Subsequent atom-optics experiments observed
exponentially localized momentum distributions after the quantum break time \cite{MRBSR95}. In the lattice formulation,
the Cayley transform of the quadratic phase gives a tangent potential,
while the kicking potential determines the hopping coefficients
\cite{GPF84}. The central physical prediction is that the pseudorandom behavior of the sequence $\{\tan\pi(\theta+n^2\alpha)\}_{n\in\mathbb Z}$ leads to Anderson localization\footnote{By Anderson localization we mean pure point spectrum with exponential decay of every eigenfunction.} at all coupling strengths, as in the one-dimensional Anderson model. 
 Recently, Shi and Wen \cite{SW26} proved Anderson localization
for the skew-shift Schr\"odinger operators
$t\Delta+\tan\pi(\theta+n^2\alpha)$
for each fixed $t>0$ and almost every pair $(\theta,\alpha)$,
addressing the nearest-neighbor form of the all coupling localization prediction motivated by Fishman--Grempel--Prange \cite{FGP82}.

A natural question is whether localization at all coupling strengths 
persists when the tangent potential is replaced by a bounded sampling 
function. The physical origin of this question can be traced back to the work of
Griniasty and Fishman \cite[p.~1334]{GF88}. In discussing localization of the  tangent model
$\Delta+\lambda\tan\bigl(\pi(\theta+n^2\alpha)\bigr)$ corresponded to the quantum kicked rotor, they remarked,
\emph{``One may suspect that for this model the localization results 
from the fact that the tangent is unbounded rather than from typical 
interference effects.''} For the bounded potential $V_n=\lambda\cos(\pi\alpha n^2)$,
they obtained numerical and perturbative evidence for
localization at weak disorder ($\lambda\ll 1$) \cite{GF88}.

One of the main motivations for the present work is to give
an affirmative answer to this question for nondecreasing
Lipschitz sampling functions satisfying \eqref{eq:lower-slope}.
More precisely, for each fixed $t>0$ and $\theta\in\mathbb T$,
we prove Anderson localization for Lebesgue-almost every
$\alpha\in\mathbb T$, with the exact exponential decay rate
of every eigenfunction given by the Lyapunov exponent.
Thus neither the poles nor the special algebraic structure
of the tangent potential is essential for all coupling
localization in this class.
We note that the smooth cosine skew-shift model lies
outside the scope of our results.

\subsection{Stationary family and Lyapunov exponent}
To state our main results precisely,
we first introduce the stationary two-phase skew-shift system. For fixed $\alpha\in\mathbb T$ and $z=(x,y)\in\mathbb T^2$, define
\begin{equation}\label{eq:skew-shift}
T_\alpha(x,y)=(x+y+\alpha,\,y+2\alpha)\pmod 1,
\end{equation}
so that $T_\alpha^n z=(x+ny+n^2\alpha,y+2n\alpha)\pmod 1$ for $n\in\mathbb Z$.
We define
\begin{equation}\label{eq:phase-seq}
q_n(z)=x+ny+n^2\alpha\pmod 1,\qquad n\in\mathbb Z.
\end{equation}
We also write $q_n^\alpha(z)$ to indicate the frequency.
We define the associated stationary operator family by
\begin{equation}\label{eq:stationary-family}
(H_z u)(n)=t\bigl(u(n+1)+u(n-1)\bigr)+f(q_n(z))u(n),\qquad n\in\mathbb Z,
\end{equation}
where $f(q_n(z))=f(\{q_n(z)\})$. In particular, $H_{\alpha,\theta}=H_{(\theta,0)}$. The phase sequence satisfies the covariance identity
\begin{equation}\label{eq:phase-shift}
q_j(T_\alpha^m z)=q_{j+m}(z),\qquad j,m\in\mathbb Z.
\end{equation}
The spectra of
$H_z$ and all its finite-volume Dirichlet restrictions lie in
\begin{equation}\label{eq:spectrum-interval}
\mathcal E=[f(0)-2t,\,f(1)+2t].
\end{equation}

We next introduce the Lyapunov exponent. Let $\mu$ be a $T_\alpha$-invariant Borel probability measure on
$\mathbb T^2$. Write $\mathbf 1_S$ for the indicator of a set $S$.
For a Borel set $J\subset\mathbb R$, define the
density-of-states measure by
\begin{equation}\label{eq:dos-mu}
\nu_\mu(J)=\int_{\mathbb T^2}
\langle\delta_0,\mathbf 1_J(H_z)\delta_0\rangle\,\mathrm d\mu(z),
\end{equation}
where $\delta_n$ is the $n$th canonical basis vector of
$\ell^2(\mathbb Z)$ and $\mathbf 1_J(H_z)$ is the spectral
projection of $H_z$ onto $J$.
We take inner products to be linear in the second argument.
For $\zeta\in\mathbb C$, the one-step and $n$-step transfer
matrices are
\[
A_\zeta(z)=
\begin{pmatrix}(\zeta-f(x))/t&-1\\1&0\end{pmatrix},
\qquad
A_\zeta^{(n)}(z)=A_\zeta(T_\alpha^{n-1}z)\cdots A_\zeta(z),
\quad n\ge1.
\]
Thus every solution of the difference equation $H_z u=\zeta u$
satisfies
\[
\begin{pmatrix}u(n)\\u(n-1)\end{pmatrix}
=A_\zeta^{(n)}(z)\begin{pmatrix}u(0)\\u(-1)\end{pmatrix},
\qquad n\ge1.
\]
The Lyapunov exponent averaged with respect to $\mu$ is
\[
L_\mu(\zeta)=\lim_{n\to\infty}\frac1n
\int_{\mathbb T^2}\log\|A_\zeta^{(n)}(z)\|\,\mathrm d\mu(z),
\]
where the limit exists by subadditivity and $\|\cdot\|$ denotes
the operator norm induced by the Euclidean norm. Since $\det A_\zeta(z)=1$
and $f$ is bounded, $0\le L_\mu(\zeta)<\infty$.
Applying the Thouless formula (see \cite{HJ71,Tho72} for its origins
and \cite[Theorem~5.15]{Teschl00} for the form used here)
to the ergodic components of $\mu$ gives
\begin{equation}\label{eq:thouless-mu}
L_\mu(\zeta)=\int_{\mathbb R}\log|\zeta-s|\,\mathrm d\nu_\mu(s)
-\log t,\qquad \zeta\in\mathbb C.
\end{equation}
Since $\nu_\mu$ has compact support and $L_\mu(E)$ is finite,
\eqref{eq:thouless-mu} implies that
$\log|E-\cdot|\in L^1(\nu_\mu)$ for every $E\in\mathbb R$. For the normalized Haar measures
$\mathrm d\mu(z)=\mathrm dz=\mathrm dx\,\mathrm dy$, we write
$\nu_\alpha$ and $L_\alpha$ for $\nu_\mu$ and $L_\mu$, respectively.
When $\alpha$ is irrational, $T_\alpha$ is ergodic with respect to
Haar measure and $L_\alpha$ is the usual Lyapunov exponent.
For rational $\alpha$, $L_\alpha$ denotes the Haar-averaged
exponent.

We also introduce the finite-volume quantities used to
construct a uniform lower bound for the Lyapunov exponent.
For a finite interval $B=[l,r]\cap\mathbb Z$, let $H_B(z)$
be the Dirichlet restriction of $H_z$ to $\ell^2(B)$ and denote its spectrum by $\sigma(H_B(z))$.
For $\zeta\in\mathbb C$, define the normalized Dirichlet determinant by
\begin{equation}\label{eq:norm-det}
p_B(\zeta)=t^{-|B|}\det(\zeta-H_B(z)),
\qquad p_{\varnothing}(\zeta)=1,
\end{equation}
where $|B|$ denotes the cardinality of $B$.
We omit the dependence on $z$ and $\alpha$ when they are fixed.
Under \eqref{eq:lower-slope}, set
$W_j=\mathbf 1_{I_0}(q_j(z))$.
For integers $0\le i<j$, write
$(i,j)=[i+1,j-1]\cap\mathbb Z$ and
$D_{(i,j)}(E)=p_{(i,j)}(E)$.
In particular, $D_{(i,i+1)}(E)=1$.
For $n\ge 2$, define
\begin{equation}\label{eq:Gn-def}
G_n(z;\alpha,E)
=\Biggl(
\sum_{0\le i<j<n}
W_iW_j|D_{(i,j)}(E)|^2
\Biggr)^{1/2}
\end{equation}
and
\begin{equation}\label{eq:An-def}
A_n(\alpha,E)
=\frac1n\int_{\mathbb T^2}
G_n(z;\alpha,E)\,\mathrm dz,
\qquad
A_n^*
=\inf_{\alpha\in\mathbb T,\,E\in\mathcal E}
A_n(\alpha,E).
\end{equation}
The infimum is attained by
Lemma~\ref{lem:cont-superadd}.
With $U=4+J_f/t$ and $[s]_+=\max\{s,0\}$,
we define
\begin{equation}\label{eq:call-def}
c_{\mathrm{all}}(f,t;I_0,a)
=\sum_{n=2}^{\infty}
2^{-n}
\frac{[A_n^*-4\pi t/a]_+}{2nU^n}.
\end{equation}

\subsection{Main results}\label{sec:main-results}

Our first result establishes all coupling localization at each fixed initial phase. 
\begin{thm}\label{thm:localization}
 Assume \eqref{eq:lip},\eqref{eq:jump} and \eqref{eq:lower-slope}. For each fixed $t>0$ and $\theta\in\mathbb T$, there exists a set $G_{t,\theta}\subset\mathbb T$ of irrational frequencies with full Lebesgue measure such that, for every $\alpha\in G_{t,\theta}$, the operator $H_{\alpha,\theta}$ in \eqref{eq:model} exhibits Anderson localization. Moreover, every nonzero eigenfunction $\psi$ of $H_{\alpha,\theta}$ with eigenvalue $E\in\mathcal E$ satisfies
\begin{equation}\label{eq:exact-decay}
\lim_{n\to\pm\infty}-\frac{1}{|n|}\log\bigl(|\psi(n)|^2+|\psi(n+1)|^2\bigr)^{1/2}=L_\alpha(E).
\end{equation}
In particular, with $c_{\mathrm{all}}=c_{\mathrm{all}}(f,t;I_0,a)>0$ defined by \eqref{eq:call-def}, we have 
\[
|\psi(n)|\le \mathrm C_\psi e^{-c_{\mathrm{all}}|n|},\qquad n\in\mathbb Z,
\]
for some $\mathrm C_\psi>0$. More generally, for each $0<c<L_\alpha(E)$, there exists $\mathrm C_{\psi,c}>0$ such that $|\psi(n)|\le \mathrm C_{\psi,c}e^{-c|n|}$ for all $n\in\mathbb Z$. The exceptional frequency set $\mathbb T\setminus G_{t,\theta}$ may depend on $t$, $\theta$ and $f$.
\end{thm}


Our second result gives a quantitative lower bound on $L_\alpha(E)$ that is uniform in both the frequency and the energy.

\begin{thm}\label{thm:lower-bounds}
Assume \eqref{eq:lip},\eqref{eq:jump} and \eqref{eq:lower-slope}. For every $t>0$, the series \eqref{eq:call-def} converges to a positive constant $c_{\mathrm{all}}$ and
\[
2c_{\mathrm{all}}\le \inf_{\alpha\in\mathbb T,\,E\in\mathcal E}L_\alpha(E).
\]
For every $N\ge 2$, the error in truncating \eqref{eq:call-def} to the terms with $n\le N$ is at most $2^{-N}/[2(N+1)]$. The finite-grid lower approximation $c_{\mathrm{grid}}$ constructed in Proposition~\ref{prop:positive-series} satisfies $0<c_{\mathrm{grid}}\le c_{\mathrm{all}}$ and admits the same tail bound.

Let $\ell=|I_0|$ and $r=a\ell^2/(4\pi t)$. If $r>1$, then
\begin{equation}\label{eq:arcosh-bound}
L_\alpha(E)\ge\frac{\ell^2}{2}\Bigl(\arcosh r-\sqrt{1-r^{-2}}\Bigr)>0,\qquad \alpha\in\mathbb T,\quad E\in\mathcal E.
\end{equation}
If we further assume $f(v)-f(u)\ge a_0(v-u)$ for all $0\le u<v\le 1$ and some $a_0>0$, then
\[
L_\alpha(E)\ge\log\frac{a_0}{2et},\qquad \alpha\in\mathbb T,\quad E\in\mathcal E.
\]
\end{thm}

Our third result applies to general nonconstant,
nondecreasing Lipschitz sampling functions without
the additional assumption \eqref{eq:lower-slope}.
For $s\in\mathbb R$, let
$\|s\|_{\mathbb T}=\dist(s,\mathbb Z)$.

\begin{thm}\label{thm:general-monotone}
Assume \eqref{eq:lip},\eqref{eq:jump}.
Then, for every $t>0$, the following statements hold.

\begin{enumerate}
\item[\textup{(i)}]
For every irrational $\alpha\in\mathbb T$,
the density-of-states measure $\nu_\alpha$
is absolutely continuous with respect to Lebesgue
measure, and $L_\alpha(E)>0$ for Lebesgue-almost
every $E\in\mathbb R$.
Moreover, for every $z\in\mathbb T^2$,
the operator $H_z$ in \eqref{eq:stationary-family} has no absolutely continuous spectrum.

\item[\textup{(ii)}]
For Lebesgue-almost every
$(\alpha,\theta)\in\mathbb T^2$,
 the restriction of $H_{\alpha,\theta}$ to
$\Ran \mathbf 1_{\{E\in\mathbb R:L_\alpha(E)>0\}}(H_{\alpha,\theta})$
exhibits Anderson localization.

\item[\textup{(iii)}]
Suppose that $\alpha\in\mathbb T$ satisfies
the Diophantine condition
\begin{equation}\label{eq:diophantine-tau}
\|k\alpha\|_{\mathbb T}
\ge\gamma |k|^{-\tau},
\qquad k\in\mathbb Z\setminus\{0\},
\end{equation}
for some $\gamma>0$ and $1\le\tau<\infty$.
Then, for Haar-almost every
$z\in\mathbb T^2$, the operator $H_z$
exhibits Anderson localization.
\end{enumerate}
\end{thm}

\subsection{Related work}\label{sec:related-work}

For analytic skew-shift sampling, Bourgain, Goldstein and Schlag \cite{BGS01} proved localization at sufficiently large disorder using finite-volume Green's function and Lyapunov exponent estimates. Bourgain \cite{Bou02a} developed multiscale Green's function estimates and applied them to the quantum kicked rotor at small kicking strength. For further results at large disorder, see
\cite{Bou05,Tao19}. Bourgain studied Lyapunov exponents at weak
disorder \cite{Bou00} and spectral properties of lattice operators
with deterministic potentials \cite{Bou02b,Bou02c}. Han, Lemm and Schlag \cite{HLS20a,HLS20b} developed finite-scale criteria for Lyapunov exponent positivity and studied the associated Weyl sums. Kr\"uger \cite{Kru12} constructed a special skew-shift sampling with positive Lyapunov exponent at a spectral energy for every positive coupling. Shi and Yuan obtained localization for tangent sampling at small hopping \cite{SY21} and for higher-dimensional skew-shift Jacobi matrices \cite{SY20}.

For the nearest-neighbor skew-shift
model with tangent sampling, Shi and Wen \cite{SW26} recently established all coupling Anderson localization.
Their proof relies on a Cayley 
factorization of the finite-volume Dirichlet determinant into a 
phase-independent factor and a quotient of two polynomials in 
$e^{2\pi i\theta}$.
Quadratic Weyl sums control the distribution of its zeros
on the unit circle, yielding Green's function estimates
on nonresonant intervals.
Double resonances are then eliminated through a transversality 
argument based on a joint variation of $\theta$ and $\alpha$, 
under which the eigenvalues of two well-separated blocks move 
in opposite directions.
The Cayley factorization, however, relies crucially on the special 
algebraic structure of the tangent potential and does not extend 
directly to general bounded Lipschitz sampling functions.

Localization for quasiperiodic Schr\"odinger operators with monotone 
sampling functions has been extensively studied for irrational rotations, 
both in one dimension \cite{JK19,JK24,JLS26,Kac19} and in higher 
dimensions \cite{CSZ25,KPS22,KPS25}. Related results for operators 
with power-law hopping can be found in \cite{CSW26,Shi23}.
For a potential generated by an irrational rotation, translating a 
finite block amounts to shifting its initial phase. In contrast, for 
the quadratic phase in \eqref{eq:model}, we have
\[
  \theta+(n+m)^2\alpha
  =(\theta+m^2\alpha)+2mn\alpha+n^2\alpha.
\]
The additional linear term $2mn\alpha$ introduces a second phase 
parameter, so that the estimates for translated blocks in 
\cite{JK19,JK24} do not apply directly.
We therefore need finite-volume
eigenvalue counting estimates uniform in both phases
of \eqref{eq:stationary-family}.
Moreover, since $\theta$ is prescribed, we must exclude
double resonances by varying $\alpha$ alone.

\subsection{Main ideas and new ingredients of the proof}\label{sec:main-ideas}

We combine the spectral approach  of \cite{JK24} and the parameter-dependent resonance analysis of \cite{SW26}. The main difficulty is to control translated blocks while keeping
$\theta$ fixed and allowing $f$ to have flat regions outside $I_0$.

We outline the main changes as follows.
\begin{enumerate}

\item \emph{Local monotonicity and spectral averaging.}
Each irrational frequency has a neighborhood $V$ in which
every block of $K+1$ sites contains two consecutive phases
in $I_0$, with $K$ uniform in $\alpha\in V$ and $z\in\mathbb T^2$
(Lemma~\ref{lem:adjacent-returns}).
The second-order recurrence bounds the mass on each block
by a constant times the mass at these two sites.
For any normalized eigenpair $(E_j(z),\varphi_j)$ of $H_B(z)$
with $|B|\ge K+1$, the Hellmann--Feynman formula thus gives
\[
 \partial_x E_j(z)
 \ge a\sum_{\substack{n\in B\\ q_n(z)\in I_0}}|\varphi_j(n)|^2
 \ge d>0
 \qquad\text{for a.e. }x,
\]
with $d$ as in \eqref{eq:mass-lower}.
Counting downward jumps by rank yields spectral averaging
and a bounded density of states
(Proposition~\ref{prop:spectral-flow}).

\item \emph{Positivity of the Lyapunov exponent.}
For irrational $\alpha$, the density bound and the Thouless formula
give $L_\alpha(E+iu)-L_\alpha(E)=O(u)$ as $u\downarrow0$.
Thus $L_\alpha(E)=0$ would imply an $L^2$-conjugacy to rotations
(Proposition~\ref{prop:conjugacy}).
We compare two nearby orbit segments related by a horizontal
shift that crosses the jump of $f$ at exactly one step.
In the rotation coordinates of the first orbit, the effect of
this single crossing dominates the errors at all other steps
and forces the norm of the second transfer product to exceed
one by a fixed amount. This contradicts the upper bound
obtained from the conjugacy along the second orbit
(Proposition~\ref{prop:positivity}).
\item \emph{Green's function estimates.}
Under \eqref{eq:diophantine-2}, quadratic Weyl sums
(Lemma~\ref{lem:discrepancy}), finite-rank comparisons
(Lemma~\ref{lem:counting-comp}) and the density bound yield a rate
of convergence for the eigenvalue counting functions, uniform in
$z$ and in the energy (Proposition~\ref{prop:counting-conv}). For $N=|B|$,
\[
\frac{1}{N}\log|p_B(E)|=\frac{1}{N}\sum_{j=1}^N\log|E-E_j(z)|-\log t,\qquad E\notin\sigma(H_B(z)).
\]
Following \cite{JK24}, we truncate the logarithmic singularity and integrate by parts to compare this average with $L_\alpha(E)$. This yields the nonresonant determinant estimate \eqref{eq:det-two-sided}. Cramer's rule then gives the decay estimate \eqref{eq:greens-decay} for Green's functions.

\item \emph{Exclusion of double resonances at a fixed phase.}
Fix $\theta$ and denote the Dirichlet eigenvalues on $B$
by $E_j(B;\alpha)$. Differentiation in $\alpha$ introduces
the weight $n^2$ in the Hellmann--Feynman formula.
Set $N=\lfloor |m|/D\rfloor$, $C_N=[-N,N]\cap\mathbb Z$
and $F_m=m+C_N$. For $D>2+\sqrt{M/d}$ and large $|m|$,
\eqref{eq:mass-lower} gives, for almost every $\alpha\in V$,
\[
 \partial_\alpha\bigl(E_j(F_m;\alpha)-E_i(C_N;\alpha)\bigr)
 \ge d(|m|-N)^2-MN^2
 \ge \bigl(d(D-1)^2-M\bigr)N^2.
\]
Summing over eigenvalue pairs and intervals of continuity
gives a summable bound on the measures of the double-resonance
sets (Lemma~\ref{lem:separation}).
A nonzero polynomially bounded solution forces $C_N$ to be
resonant for all large $N$. Hence, for almost every $\alpha$,
$F_m$ is eventually nonresonant, and \eqref{eq:greens-decay}
gives localization. A maximum principle and transfer matrix
bounds yield the exact decay rate $L_\alpha(E)$ in both directions.

\item \emph{An explicit uniform lower bound.}
For $\eta>0$, we add $i\eta W_j$ to the $j$th diagonal entry of $E-H_B(z)$. The lower slope on $I_0$
controls the change in the averaged logarithmic determinant.
The expansion estimate \eqref{eq:P-J-pos} then bounds $L_\alpha(E)$
from below in terms of $A_n(\alpha,E)$
(Proposition~\ref{prop:det-lower-bound}). Pointwise growth,
superadditivity of $nA_n$ and compactness give a scale at which $A_n^*>4\pi t/a$. This makes the series \eqref{eq:call-def}
strictly positive (Propositions~\ref{prop:uniform-growth}
and~\ref{prop:positive-series}).

\end{enumerate}

\subsection{Organization of the paper}\label{sec:organization}

In Section~\ref{sec:spectral-flow} we collect notation and prove the spectral averaging estimate and bound the density of states. In Section~\ref{sec:positivity} we prove the positivity of the Lyapunov exponent. Section~\ref{sec:counting-greens} is devoted to the uniform convergence of the counting functions, the resulting estimates for determinants and Green's functions. In Section~\ref{sec:localization} we exclude the double resonances at a fixed phase and prove Theorem~\ref{thm:localization}. In Sections~\ref{sec:imag-det} and \ref{sec:explicit-bounds} we compare determinants in the presence of an imaginary potential and prove Theorem~\ref{thm:lower-bounds}. We treat general monotone Lipschitz branches in Section~\ref{sec:general-monotone}, where we prove Theorem~\ref{thm:general-monotone}. The proofs of several auxiliary lemmas are given in Appendices~\ref{app:dynamics}--\ref{app:det}.

\section{Notation and monotone spectral flow}
\label{sec:spectral-flow}

In this section, we introduce some notation and use
monotone spectral flow to derive a finite-volume spectral
averaging estimate and, consequently, an upper bound on
the density of states (Proposition~\ref{prop:spectral-flow}).
The latter will be used in Sections~\ref{sec:positivity}
and~\ref{sec:counting-greens}.

\subsection{Notation}\label{sec:notation}
\begin{enumerate}
\renewcommand{\labelenumi}{\arabic{enumi}.}

\item \textbf{Sets, measures and norms.}
On $\mathbb Z$, $\mathbb R$ and $\mathbb T^d$, $|S|$ denotes
cardinality, Lebesgue measure and normalized Haar measure, respectively.
We write $\nu\ll\mu$ for absolute continuity of $\nu$ with respect to
$\mu$ and $\mathrm dE$ for Lebesgue measure. On $\mathbb R$, set
$\dist(S_1,S_2)=\inf_{s_1\in S_1,\,s_2\in S_2}|s_1-s_2|$ and
$\dist(s,S)=\dist(\{s\},S)$. For $s\in\mathbb T$ with representative $\widetilde s\in\mathbb R$, set
$\|s\|_{\mathbb T}=\dist(\widetilde s,\mathbb Z)$ and
$\dist_{\mathbb T}(s,S)=\inf_{r\in S}\|s-r\|_{\mathbb T}$.

For $B\subseteq\mathbb Z$, write $u|_B$ for the restriction of $u$ to $B$.
On $\ell^2(B)$ we use the canonical basis $(\delta_n)_{n\in B}$ and
$\|u\|_2^2=\sum_{n\in B}|u(n)|^2$. We write $\|g\|_\infty$ for the supremum
norm and $|v|$ for the Euclidean norm on $\mathbb C^m$. For matrices
$A$ and measurable matrix fields $F$ on $\mathbb T^2$, set
\[
\|A\|=\sup_{|v|=1}|Av|,\qquad
 \|F\|_{L^2(\mu)}^2=\int_{\mathbb T^2}\|F(z)\|^2\,\mathrm d\mu(z).
\]

\item \textbf{Green's functions and transfer matrices.}
For a finite interval $B$ and $\zeta\notin\sigma(H_B(z))$, we define
\[
G_B(\zeta)=(\zeta-H_B(z))^{-1},\qquad
G_B(j,k;\zeta)=\langle\delta_j,G_B(\zeta)\delta_k\rangle,
\quad j,k\in B.
\]
For fixed $E\in\mathbb R$ and $z\in\mathbb T^2$, write
\begin{equation}\label{eq:transfer-matrix}
A(z):=A_E(z),\qquad \mathcal{A}_j(E):=A(T_\alpha^j z),
\qquad j\in\mathbb Z.
\end{equation}
These matrices lie in $\mathrm{SL}(2,\mathbb R)$, whose rotation
subgroup we denote by $\mathrm{SO}(2)$.
Write $I_n$ (or $I$) for the $n\times n$ identity matrix and
$\zeta-A$ for $\zeta I-A$. We use $A^T$, $A^*$, $\Tr A$ and $\Ran A$
for the transpose, adjoint, unnormalized trace and range, respectively.
For transfer matrices, $e_1=(1,0)^T$ and $e_2=(0,1)^T$.

\item \textbf{Invariant phase measures.}
Let $Y\subset\mathbb T$ be measurable with $|Y|>0$ and
\begin{equation}\label{eq:Y-inv}
Y+2\alpha=Y\qquad\text{modulo null sets}.
\end{equation}
Define a probability measure on $\mathbb T^2$ by
\begin{equation}\label{eq:muY-def}
\mathrm d\mu_Y(x,y)
=\frac{\mathbf 1_Y(y)}{|Y|}\,\mathrm dx\,\mathrm dy.
\end{equation}
The measure $\mu_Y$ is $T_\alpha$-invariant
(see Section~\ref{sec:inv-dos}). For $Y=\mathbb{T}$, $\mu_{\mathbb T}$ is Haar measure.

\item \textbf{Complex energies.}
Write $\mathbb H=\{E+iu:E\in\mathbb R,\,u>0\}$.
For $\mu=\mu_Y$ and $E\in\mathbb R$, \eqref{eq:thouless-mu}
and monotone convergence give
\begin{equation}\label{eq:gamma-mu}
L_\mu(E+iu)
=\frac12\int_{\mathcal E}\log\bigl((E-s)^2+u^2\bigr)\,
\mathrm d\nu_\mu(s)-\log t
\downarrow L_\mu(E)\quad (u\downarrow0).
\end{equation}
Here the logarithm is bounded above on $\mathcal E$ uniformly
for $0<u\le1$.

\item \textbf{A uniform bound.}
For $E\in\mathcal E$ and $z=(x,y)\in\mathbb T^2$,
\eqref{eq:spectrum-interval} gives $|E-f(x)|\le J_f+2t$. Hence
\begin{equation}\label{eq:U-def}
\max\bigl\{\|A_E(z)\|,\|A_E(z)^{-1}\|\bigr\}
\le U=4+\frac{J_f}{t}.
\end{equation}
\item \textbf{Constants.}
In estimates, $\mathrm C$ denotes a positive constant that may change
from line to line. It is absolute unless its dependence is indicated,
as in $\mathrm C=\mathrm C(M,d,\gamma)$. Subscripted constants are fixed
within each argument.
\end{enumerate}

\subsection{Two-phase Haar distribution}\label{sec:two-phase-haar}

\begin{lem}\label{lem:two-phases}
Fix $\alpha\in\mathbb T$ and let $j,k\in\mathbb Z$ with $j\ne k$.
If $z$ is Haar distributed on $\mathbb T^2$, then the pair
$(q_j(z),q_k(z))$ defined by \eqref{eq:phase-seq} is Haar distributed
on $\mathbb T^2$.
\end{lem}

The proof is given in Appendix~\ref{app:dynamics}. In particular, for
any interval $I\subset\mathbb T$ and any $j\ne k$,
\[
 \bigl|\{z\in\mathbb T^2:q_j(z)\in I,\ q_k(z)\in I\}\bigr|
 =|I|^2.
\]

\subsection{Invariant phase measures and the density of states}
\label{sec:inv-dos}

For $\mu_Y$ as in \eqref{eq:Y-inv}--\eqref{eq:muY-def}
and any bounded measurable $g$, translation invariance gives
\begin{align*}
 \int_{\mathbb T^2} g\circ T_\alpha\,\mathrm d\mu_Y
 &=\frac1{|Y|}\int_Y\int_{\mathbb T}
   g(x+y+\alpha,y+2\alpha)\,\mathrm dx\,\mathrm dy\\
 &=\frac1{|Y|}\int_{Y+2\alpha}\int_{\mathbb T}
   g(x,y)\,\mathrm dx\,\mathrm dy
 =\int_{\mathbb T^2}g\,\mathrm d\mu_Y.
\end{align*}

\begin{lem}
\label{lem:fv-dos}
Let $\mu=\mu_Y$ as above, and let $B_N\subset\mathbb Z$ be intervals
of length $N$. Define the averaged eigenvalue counting measure
$\nu_{B_N,\mu}$ by
\[
 \int_{\mathcal E} g(s)\,\mathrm d\nu_{B_N,\mu}(s)
 :=\frac1N\int_{\mathbb T^2}
   \Tr g\bigl(H_{B_N}(z)\bigr)\,\mathrm d\mu(z),
 \qquad g\in C(\mathcal E).
\]
Then $\nu_{B_N,\mu}$ converges weakly to 
$\nu_\mu$ defined in \eqref{eq:dos-mu} as $N\to\infty$.
\end{lem}

The proof is given in Appendix~\ref{app:dynamics}.

\subsection{Uniform adjacent returns near an irrational frequency}
\label{sec:adjacent-returns}

 Condition \eqref{eq:lower-slope} is equivalent to
\begin{equation}\label{eq:local-slope}
 u\mapsto f(u)-au
 \quad\text{is nondecreasing on } I_0.
\end{equation}
Together with \eqref{eq:lip}, this gives
\begin{equation}\label{eq:fprime-lower}
 a\mathbf 1_{I_0}(u)\le f'(u)\le M
 \qquad\text{for almost every }u\in(0,1).
\end{equation}

To bound the mass of a finite-volume eigenfunction on the sites
with phase in $I_0$, we first show that every sufficiently long
block contains two consecutive such sites.

\begin{lem}\label{lem:adjacent-returns}
Let $\alpha_0\in\mathbb T$ be irrational.
There exist an integer $K=K(\alpha_0,I_0)\ge2$
and an open neighborhood $V$ of $\alpha_0$ such that,
for every $\alpha\in V$, $z\in\mathbb T^2$ and $m\in\mathbb Z$,
\[
 q_j^\alpha(z),\,q_{j+1}^\alpha(z)\in I_0
 \qquad\text{for some }j\in\{m,\ldots,m+K-1\}.
\]
\end{lem}

The proof is given in Appendix~\ref{app:dynamics}.

\subsection{Monotone spectral flow}\label{sec:monotone-flow}

On each block, the recurrence bounds the mass of an eigenfunction
in terms of its values at two consecutive sites with phases in $I_0$.
We use this bound in the Hellmann--Feynman formula.

\begin{prop}\label{prop:spectral-flow}
Assume \eqref{eq:local-slope} and fix an integer $K\ge2$. Suppose
that, for some $z\in\mathbb T^2$, every $K+1$ consecutive sites
contain an adjacent pair with both phases in $I_0$. Then, for every
finite interval $B\subset\mathbb Z$ with $|B|\ge K+1$, each
normalized eigenfunction $\psi$ of $H_B(z)$ satisfies
\begin{equation}\label{eq:mass-lower}
 a\sum_{\substack{n\in B\\q_n(z)\in I_0}}|\psi(n)|^2\ge d,
 \qquad d:=\frac{a}{(2K+1)U^{2K+2}},
\end{equation}
where $U$ is defined in \eqref{eq:U-def}.

If the return condition holds for every $(x,y)\in\mathbb T\times Y$,
where $Y\subset\mathbb T$ is measurable and $|Y|>0$, then for every
$y\in Y$, every such $B$, and every interval $J\subset\mathbb R$,
\begin{equation}\label{eq:spectral-avg}
 \int_{\mathbb T}\Tr\mathbf 1_J(H_B(x,y))\,\mathrm{d}x
 \le \frac{|B|\,|J|}{d}.
\end{equation}
If $Y$ also satisfies \eqref{eq:Y-inv}, then
\begin{equation}\label{eq:dos-bound}
 \mathrm{d}\nu_{\mu_Y}(s)\le d^{-1}\,\mathrm{d}s.
\end{equation}
\end{prop}

\begin{proof}
\emph{Eigenfunction mass.}
Let $B=[l,r]\cap\mathbb Z$ and $H_B(z)\psi=E\psi$, with
$\|\psi\|_{2}=1$ and $\psi(l-1)=\psi(r+1)=0$. Setting $\Psi(n)=(\psi(n+1),\psi(n))^T$, we have
$\Psi(n)=\mathcal A_n(E)\Psi(n-1)$ by \eqref{eq:transfer-matrix}.
Iterating in either direction and using \eqref{eq:U-def} gives

\begin{equation}\label{eq:transfer-iter}
 |\Psi(n)|\le U^{|n-m|}|\Psi(m)|,\qquad m,n\in B.
\end{equation}

For each $n\in B$, the interval starting at $\min(n,r-K)$ and
containing $K+1$ sites lies in $B$ and contains $n$. Choose an
adjacent pair $j_n,j_n+1$ in this interval with both phases in $I_0$.
Since $|n-j_n|\le K$, \eqref{eq:transfer-iter} gives
\[
 |\psi(n)|^2\le U^{2K+2}
 \bigl(|\psi(j_n)|^2+|\psi(j_n+1)|^2\bigr).
\]
A site $p$ in the selected pair satisfies $|n-p|\le K$, so it occurs
for at most $2K+1$ values of $n$. Summing yields
\[
 1\le (2K+1)U^{2K+2}
 \sum_{\substack{p\in B\\q_p(z)\in I_0}}|\psi(p)|^2,
\]
which implies \eqref{eq:mass-lower} since $U\ge1$.

\emph{Eigenvalue motion between cuts.}
Fix $y\in Y$ and let
\[
 \mathcal C_B(y):=\{x\in\mathbb T:q_n(x,y)=0
                         \text{ for some }n\in B\}.
\]
On each component of $\mathbb T\setminus\mathcal C_B(y)$, the matrix
$H_B(x,y)$ and its ordered eigenvalues $e_i(x)$ are Lipschitz. Let $\psi_i(\cdot;x)$ be a normalized eigenvector for $e_i(x)$.
Each eigenvalue is simple, since the left Dirichlet condition and
$\psi_i(l;x)$ determine the entire eigenfunction. At almost every $x$
on the component, the Hellmann--Feynman formula, \eqref{eq:fprime-lower},
and \eqref{eq:mass-lower} give
\begin{equation}\label{eq:eig-vel}
 d\le a\sum_{\substack{n\in B\\q_n(x,y)\in I_0}}|\psi_i(n;x)|^2
 \le e_i'(x)
 =\sum_{n\in B}f'(q_n(x,y))|\psi_i(n;x)|^2
 \le M,
\end{equation}
where the first sum is over $n\in B$.
Thus each branch is strictly increasing and its inverse is
$d^{-1}$-Lipschitz.

\emph{Crossings in one period.}
At a cut $x_*\in\mathcal C_B(y)$, let
$R_*=\{n\in B:q_n(x_*,y)=0\}$ and $r_*=|R_*|$. With $P_{R_*}$
the coordinate projection onto these sites, the one-sided limits satisfy
\[
 H_B(x_*+,y)=H_B(x_*-,y)-J_fP_{R_*}.
\]
For $N_s(A):=\Tr\mathbf 1_{(-\infty,s)}(A)$, finite-rank interlacing
therefore gives
\begin{equation}\label{eq:interlacing}
 0\le N_s(H_B(x_*+,y))-N_s(H_B(x_*-,y))\le r_*.
\end{equation}
Indeed, on $\ker P_{R_*}$ the two quadratic forms agree.
Intersecting the spectral subspace of $H_B(x_*+,y)$ below $s$ with
this kernel reduces its dimension by at most $r_*$. The upper bound
follows by min--max, and the lower bound follows from the sign of
the jump.

 Choose
\[
s\notin\bigcup_{x_*\in\mathcal C_B(y)}\bigl(\sigma(H_B(x_*-,y))\cup\sigma(H_B(x_*+,y))\bigr),
\] and let $C_s$ count the continuous upward crossings of $s$
in one period. Each crossing decreases $N_s$ by one. Since
$H_B(x+1,y)=H_B(x,y)$, the net change is zero, and hence
\begin{equation}\label{eq:crossing-sum}
 C_s
 =\sum_{x_*\in\mathcal C_B(y)}
   \bigl[N_s(H_B(x_*+,y))-N_s(H_B(x_*-,y))\bigr]
 \le\sum_{x_*\in\mathcal C_B(y)}r_*
 =|B|.
\end{equation}
The last equality holds because each site has exactly one phase cut
per period, with simultaneous cuts counted according to their rank.

\emph{Spectral averaging.}
Let $e_\gamma:O_\gamma\to\mathbb R$ range over the continuous
eigenvalue branches. By \eqref{eq:eig-vel} and \eqref{eq:crossing-sum},
\begin{align*}
 \int_{\mathbb T}\Tr\mathbf 1_J(H_B(x,y))\,\mathrm{d}x
 &=\sum_\gamma
   \bigl|\{x\in O_\gamma:e_\gamma(x)\in J\}\bigr|\\
 &\le \frac1d\sum_\gamma |J\cap e_\gamma(O_\gamma)|
 =\frac1d\int_J C_s\,\mathrm{d}s
 \le \frac{|B|\,|J|}{d}.
\end{align*}
This proves \eqref{eq:spectral-avg}.

Finally, assume \eqref{eq:Y-inv}. Averaging \eqref{eq:spectral-avg}
over $Y$ and dividing by $|B|$ gives
$\nu_{B,\mu_Y}(J)\le d^{-1}|J|$. For every open interval $J$,
Lemma~\ref{lem:fv-dos} and weak convergence yield
\[
 \nu_{\mu_Y}(J)
 \le \liminf_{|B|\to\infty}\nu_{B,\mu_Y}(J)
 \le d^{-1}|J|.
\]
Decomposition of open sets into disjoint intervals and outer
regularity extend the bound to all Borel sets, proving
\eqref{eq:dos-bound}.

This completes the proof.

\end{proof}

\section{Positivity of the Lyapunov exponent}\label{sec:positivity}
In this section, we prove that $L_{\mu_Y}(E)>0$ whenever
$\nu_{\mu_Y}$ has finite upper density at $E$.
We first show that $L_{\mu_Y}(E)\ge0$ and that
$L_{\mu_Y}(E+iu)-L_{\mu_Y}(E)=O(u)$ as $u\downarrow0$.
The latter estimate implies that $L_{\mu_Y}(E)=0$
forces the transfer matrix cocycle to be $L^2$-conjugate
to rotations (Proposition~\ref{prop:conjugacy}).
Such a conjugacy is ruled out by the shear induced by
a single crossing of the jump of $f$
(Proposition~\ref{prop:positivity}).

We assume only \eqref{eq:lip} and \eqref{eq:jump}. Fix $\alpha\in\mathbb T$ and $t>0$. For simplicity, we write $T=T_\alpha$ and $\mu=\mu_Y$ as in \eqref{eq:Y-inv}--\eqref{eq:muY-def}. 
For $E\in\mathbb R$, let $A(z)$ be given by \eqref{eq:transfer-matrix}, write $h(z)=(E-f(\{x\}))/t$ for $z=(x,y)\in\mathbb{T}^2$ and define the upper density of $\nu_\mu$ at $E$ by
\begin{equation}\label{eq:DE-def}
D_E=\sup_{r>0}\frac{\nu_\mu([E-r,E+r])}{2r}.
\end{equation}

If $D_E<\infty$, then $\nu_\mu(\{E\})=0$ and
\[
\int_{|s-E|<1}-\log|E-s|\,\mathrm d\nu_\mu(s)
=
\int_0^1
\frac{\nu_\mu([E-r,E+r])}{r}\,\mathrm dr
\le 2D_E.
\]
Since $\nu_\mu$ is compactly supported, it follows that
$\log|E-\cdot|\in L^1(\nu_\mu)$.
For $r_0,u>0$ we have 
\[\frac12\log(1+\frac{u^2}{r_0^2})=\int_{r_0}^\infty \frac{u^2}{r(r^2+u^2)}\,\mathrm d r=\int_{0}^\infty\frac{u^2}{r(r^2+u^2)}\mathbf{1}_{r\ge r_0}\,\mathrm{d}r.\]
Combining this identity with \eqref{eq:thouless-mu},
\eqref{eq:gamma-mu} and \eqref{eq:DE-def} and applying Tonelli's
theorem, we obtain
\begin{align}
0\le L_\mu(E+iu)-L_\mu(E)
&=\frac12\int_{\mathbb R}\log\biggl(1+\frac{u^2}{(E-s)^2}\biggr)\,\mathrm d\nu_\mu(s)\notag\\
&=\int_0^\infty\int_{\mathbb{R}}\frac{u^2}{r(r^2+u^2)}\mathbf{1}_{|E-s|\le r}\mathrm{d}\nu_\mu(s)\mathrm{d}r\notag\\
&=\int_0^\infty\frac{u^2\nu_\mu([E-r,E+r])}{r(r^2+u^2)}\,\mathrm d r\notag\\
&\le 2D_E\int_0^\infty\frac{u^2}{r^2+u^2}\,\mathrm d r=\pi D_E u.\label{eq:gamma-phi-lip}
\end{align}

 \emph{Step 1. Conjugacy to rotations.} We first use
Lemma~\ref{lem:fv-dos} to  express $L_\mu(E+it\eta)$ in terms of a solution of the Riccati equation. 

\begin{lem}\label{lem:riccati}
For every $\eta>0$, there exists a measurable function $r_\eta:\mathbb T^2\to\mathbb H$ satisfying
\begin{equation}\label{eq:riccati}
r_\eta(Tz)=h(z)+i\eta-\frac{1}{r_\eta(z)},\qquad \eta\le\operatorname{Im} r_\eta(z)\le|r_\eta(z)|\le\|h\|_\infty+\eta+\eta^{-1}.
\end{equation}
Writing $Y_\eta=\operatorname{Im} r_\eta$, one has
\begin{equation}\label{eq:riccati-gamma}
\int_{\mathbb T^2}\log|r_\eta(z)|\,\mathrm d\mu(z)=L_\mu(E+it\eta)
\end{equation}
and
\begin{equation}\label{eq:riccati-lower}
2L_\mu(E+it\eta)=\int_{\mathbb T^2}\log\frac{Y_\eta(Tz)}{Y_\eta(Tz)-\eta}\,\mathrm d\mu(z)\ge\eta\int_{\mathbb T^2}\frac{\mathrm d\mu(z)}{Y_\eta(z)}.
\end{equation}
\end{lem}

We next give a sufficient condition for an invariant measure on
$\mathbb T^2\times\mathbb H$ to yield a conjugacy to rotations.

\begin{lem}\label{lem:conjugacy}
Let $\rho$ be a probability measure on $\mathbb T^2\times\mathbb H$
with first marginal $\mu$. Suppose that $\rho$ is invariant under
$(z,w)\mapsto(Tz,A(z)\cdot w)$, where
$\bigl(\begin{smallmatrix}a&b\\ c&d\end{smallmatrix}\bigr)\cdot w
=(aw+b)/(cw+d)$. Assume that
\[
\int_{\mathbb T^2\times\mathbb H}g_{\mathbb H}(w)\,\mathrm d\rho(z,w)<\infty,\qquad g_{\mathbb H}(w)=\frac{1+|w|^2}{\operatorname{Im} w}.
\]
Then there exists a measurable real symmetric positive definite matrix function $B:\mathbb T^2\to\mathrm{SL}(2,\mathbb R)$ such that
\begin{equation}\label{eq:so2-conj}
\int_{\mathbb T^2}\Tr(B(z)^2)\,\mathrm d\mu(z)<\infty,\qquad B(Tz)^{-1}A(z)B(z)\in\mathrm{SO}(2)\quad\text{for }\mu\text{-a.e. }z.
\end{equation}
\end{lem}

The proofs of Lemmas~\ref{lem:riccati} and~\ref{lem:conjugacy} are given in Appendix~\ref{app:riccati}.

To apply Lemma~\ref{lem:conjugacy}, we take a weak limit of the graph
measures of $r_\eta$ as $\eta\downarrow0$.
\begin{prop}\label{prop:conjugacy}
 For every $E\in\mathbb R$, we have $L_\mu(E)\ge 0$. If
\[
L_\mu(E)=0\qquad\text{and}\qquad L_\mu(E+iu)-L_\mu(E)=O(u)\quad (u\downarrow 0),
\]
then there exists a measurable real symmetric positive definite matrix function $B:\mathbb T^2\to\mathrm{SL}(2,\mathbb R)$ satisfying \eqref{eq:so2-conj}.
\end{prop}

\begin{proof}
By \eqref{eq:riccati-lower}, $L_\mu(E+it\eta)\ge 0$ for every $\eta>0$. For $0<\eta\le 1$ and $s\in\mathcal E$, choose a common upper bound $\mathrm C_E$, depending only on $E,f,t$, for $\log|E+it\eta-s|$. As $\eta\downarrow 0$, monotone convergence applied to $\mathrm C_E-\log|E+it\eta-s|$ yields
\[
 L_\mu(E)=\lim_{\eta\downarrow 0}L_\mu(E+it\eta)\ge 0.
\]

Under the additional hypotheses, $L_\mu(E+iu)\le\mathrm C u$ for $0<u\le u_0$, where $\mathrm C,u_0>0$ depend only on $\alpha,\mu,E,f,t$. Set $\eta_0=\min\{1,u_0/t\}$. By \eqref{eq:riccati-lower},
\[
\sup_{0<\eta\le\eta_0}\int_{\mathbb T^2}\frac{\mathrm d\mu(z)}{Y_\eta(z)}
\le\sup_{0<\eta\le\eta_0}\frac{2L_\mu(E+it\eta)}{\eta}\le 2\mathrm C t.
\]
Since $Y_\eta(Tz)=\eta+Y_\eta(z)/|r_\eta(z)|^2$, \eqref{eq:riccati} gives, for $0<\eta\le\eta_0$,
\[
\frac{|r_\eta(Tz)|^2}{Y_\eta(Tz)}
=\frac{|h(z)+i\eta-r_\eta(z)^{-1}|^2}{Y_\eta(Tz)}
\le\frac{2(\|h\|_\infty+1)^2}{Y_\eta(Tz)}+\frac{2}{Y_\eta(z)}.
\]
Integrating and using the $T$-invariance of $\mu$, we obtain
\[
\sup_{0<\eta\le\eta_0}\int_{\mathbb T^2}g_{\mathbb H}(r_\eta(z))\,\mathrm d\mu(z)
\le 2\mathrm C t\bigl(3+2(\|h\|_\infty+1)^2\bigr)<\infty.
\]
The sublevel sets of $g_{\mathbb H}$ are compact in $\mathbb H$. Thus the measures $\rho_\eta(\mathrm d z,\mathrm d w)=\mu(\mathrm d z)\delta_{r_\eta(z)}(\mathrm d w)$ are tight. Passing to a subsequence $\eta_k\downarrow 0$, we have $\rho_{\eta_k}\Longrightarrow\rho$, where $\rho$ has marginal $\mu$ and $\int g_{\mathbb H}\,\mathrm d\rho<\infty$ by lower semicontinuity.

For $\eta\ge0$, set $\mathcal{F}_\eta(z,w)=(Tz,h(z)+i\eta-1/w)$. For $\eta>0$, \eqref{eq:riccati} implies that $\rho_\eta$ is $\mathcal{F}_\eta$-invariant. For every bounded Lipschitz function $\varphi$ on $\mathbb T^2\times\mathbb H$ (with the Euclidean metric on $\mathbb H$),
\[
\biggl|\int\varphi\circ \mathcal{F}_0\,\mathrm d\rho_\eta-\int\varphi\,\mathrm d\rho_\eta\biggr|
\le\int|\varphi\circ \mathcal{F}_0-\varphi\circ \mathcal{F}_\eta|\,\mathrm d\rho_\eta
\le\eta\operatorname{Lip}(\varphi).
\]
The discontinuities of $\mathcal{F}_0$ lie in $\{x=0\}$, a $\rho$-null set since the $x$-marginal is uniform. Weak convergence therefore gives $\int\varphi\circ \mathcal{F}_0\,\mathrm d\rho=\int\varphi\,\mathrm d\rho$. Thus $\rho$ is $\mathcal{F}_0$-invariant, and Lemma~\ref{lem:conjugacy} yields \eqref{eq:so2-conj}.
\end{proof}

\emph{Step 2. Exclusion of the conjugacy.} Suppose that a measurable real symmetric positive definite matrix $B$ with $\det B=1$ satisfies \eqref{eq:so2-conj}. To exclude this conjugacy, we compare the same product in the coordinates given by $B$ along two nearby orbits. Let $e_1=(1,0)^T$, $e_2=(0,1)^T$ and set
\[
w(z)=|B(z)^T e_1|^2,\qquad D_\delta(x,y)=(x+\delta,\,y)\pmod 1.
\]
We first restrict the measure to an invariant set on which the limiting averages of $w$ have a common upper bound.

\begin{lem}\label{lem:inv-set}
There exist $K_0=K_0(\alpha,\mu,B)\ge 1$ and a measurable set $\Omega=\mathbb T\times Y_0\subset\mathbb T\times Y$ of Haar measure $\beta>0$, invariant under $T$ modulo null sets, such that the probability measure $\mathrm d\widetilde\mu=\beta^{-1}\mathbf 1_\Omega\,\mathrm d x\,\mathrm d y$ satisfies $\widetilde\mu(F)\le\beta^{-1}|F|$ for every Borel set $F\subset\mathbb T^2$ and
\[
\frac{1}{N}\sum_{j=0}^{N-1}w(T^j z)\longrightarrow w_*(z)\le K_0\qquad\text{for }\widetilde\mu\text{-a.e. }z.
\]
Moreover, $\widetilde\mu$ is invariant under $T$ and under every horizontal translation $D_\delta$ ($\delta\in\mathbb R$).
\end{lem}

The proof is given in Appendix~\ref{app:riccati}.

Since $\widetilde\mu\ll\mu$, \eqref{eq:so2-conj} also holds for $\widetilde\mu$. In Lemmas~\ref{lem:near-jump} and \ref{lem:orbit-segment} below, we write $\mu$ in place of $\widetilde\mu$. For $0<\delta<1$, set
\[
C_\delta=[1-\delta,1)\times\mathbb T,\qquad z'=D_\delta z,\qquad \tau(z)=\frac{f(\{x+\delta\})-f(\{x\})}{t}.
\]
We also put
\[
J_0=\begin{pmatrix}0 & -1\\ 1 & 0\end{pmatrix},\qquad p(z)=B(z)^T e_1,\qquad N_z=(J_0 p(z))p(z)^T.
\]
The translation crosses the jump precisely on $C_\delta$. We show that $w$ is bounded away from zero on a fixed proportion of this strip.

\begin{lem}\label{lem:near-jump}
There exist constants $w_0,p_0,\delta_0>0$, depending only on $f,t,\mu$ and $B$, such that
\begin{equation}\label{eq:near-jump}
\mu\bigl(C_\delta\cap\{w\ge w_0\}\bigr)\ge p_0\delta,\qquad 0<\delta<\delta_0.
\end{equation}
\end{lem}

\begin{proof}
We compare the mean angular displacements on $C_\delta$
and its complement.

Fix $0<\delta<\min\{1,J_f/(2M)\}$.
By monotonicity and the Lipschitz bound on $f$, we have
\begin{equation}\label{eq:tau-bounds}
\begin{cases}
0\le\tau(z)\le M\delta/t,&z\notin C_\delta,\\
(J_f-M\delta)/t\le-\tau(z)\le J_f/t,&z\in C_\delta.
\end{cases}
\end{equation}
Since $\det B(z)=1$, we have $B(z)^{-1}J_0=J_0B(z)^T$, which implies
\begin{equation}\label{eq:shear-factor}
\begin{gathered}
A(z)^{-1}A(z')=I+\tau(z)e_2e_1^T,\quad
B(z)^{-1}A(z)^{-1}A(z')B(z)=I+\tau(z)N_z,
\end{gathered}
\end{equation}
with $N_z^2=0$ and $\|N_z\|=w(z)$.

For $v_u=(\cos u,\sin u)^T$, define the angular lift of $B(z)$ by
\[
b_z(u)=u+\arctan\frac{\det(v_u,B(z)v_u)}{\langle v_u,B(z)v_u\rangle}.
\]
Since $B(z)$ is symmetric positive definite, $\langle v_u,B(z)v_u\rangle>0$ and $b_z(u)-u\in(-\pi/2,\pi/2)$. Let $F_h$ be the angular lift of $\bigl(\begin{smallmatrix}h & -1\\ 1 & 0\end{smallmatrix}\bigr)$ normalized by $F_h(\pi/2)=\pi$, so that $F_h(u)-u\in[-\pi/2,3\pi/2]$. By \eqref{eq:so2-conj}, $b_{Tz}^{-1}F_{h(z)}b_z(u)=u+\gamma(z)$ for a bounded measurable function $\gamma$. Define
\[
\mathcal H_z=b_z^{-1}b_{z'},\qquad \mathrm{id}+\Delta_z=b_z^{-1}F_{h(z)}^{-1}F_{h(z')}b_z.
\]
Here $\mathrm{id}+\Delta_z$ is the endpoint of the lift of the path
$I+v\tau(z)N_z$, $0\le v\le1$, starting at the identity.
Since $TD_\delta=D_\delta T$, we obtain
\[
\mathcal H_z(u)+\Delta_z(\mathcal H_z(u))+\gamma(z)=\mathcal H_{Tz}(u+\gamma(z')).
\]

Average over $u\in[0,2\pi]$ and $z$. The periodic displacements
$\mathcal H_z(u)-u$ and $\mathcal H_{Tz}(u+\gamma(z'))-(u+\gamma(z'))$
have equal means by $T$-invariance. The means of $\gamma(z)$ and
$\gamma(z')$ agree by $D_\delta$-invariance. Hence we get
\begin{equation}\label{eq:delta-zero}
\int_{\mathbb T^2}\frac{1}{2\pi}\int_0^{2\pi}\Delta_z(\mathcal H_z(u))\,\mathrm d u\,\mathrm d\mu(z)=0.
\end{equation}

We next compute the contribution on $C_\delta^c$.
Write $p=p(z)$ and $v_\varphi=(\cos\varphi,\sin\varphi)^T$.
Since $\det(v_\varphi,J_0p)=p^Tv_\varphi$, a direct differentiation yields
\begin{equation}\label{eq:arg-deriv}
\frac{\mathrm d}{\mathrm ds}\arg\bigl((I+sN_z)v_\varphi\bigr)
=\frac{(p^Tv_\varphi)^2}{|(I+sN_z)v_\varphi|^2}\ge0.
\end{equation}
For $|s|w(z)\le1$, the denominator is at least $1/4$, since
$\|(I+sN_z)^{-1}\|=\|I-sN_z\|\le2$.
The segment $(I+sN_z)v_\varphi$ avoids the origin and turns by less
than $\pi$. Integrating \eqref{eq:arg-deriv} therefore gives
\[
\sgn\Delta_z=\sgn\tau(z)\quad\text{where }\Delta_z\ne0,
\qquad |\Delta_z|\le\min\{\pi,4|\tau(z)|w(z)\}.
\]

Since $B(z)$ is symmetric positive definite with determinant one,
$\|B(z)^{-1}\|^2=\|B(z)\|^2\le\Tr(B(z)^2)$.
Thus \eqref{eq:so2-conj} gives $B,B^{-1}\in L^2(\mu)$.
By Cauchy--Schwarz and the continuity of horizontal translations
in $L^2(\mu)$, as $\delta\downarrow0$ we have
\[
\int_{\mathbb T^2}\|B(z)^{-1}B(z')-I\|\,\mathrm d\mu(z)
\le\|B^{-1}\|_{L^2(\mu)}
   \|B\circ D_\delta-B\|_{L^2(\mu)}\longrightarrow0.
\]
Together with $|\mathcal H_{z}(u)-u|<\pi$, this implies
$\sup_u|\mathcal H_{z}(u)-u|\to0$ in measure.
For fixed $R<\infty$, on $C_\delta^c\cap\{w\le R\}$ the
denominator in \eqref{eq:arg-deriv} tends uniformly to $1$ for
$s$ between $0$ and $\tau(z)$, while
\[
\bigl|(p^Tv_{\mathcal H_{z}(u)})^2-(p^Tv_u)^2\bigr|
\le2R\sup_u|\mathcal H_{z}(u)-u|.
\]
We integrate \eqref{eq:arg-deriv} from $0$ to $\tau(z)$,
substitute $\varphi=\mathcal H_{z}(u)$ and average over $u$.  Outside $C_\delta$, we have $\tau(z)/\delta\to f'(x)/t$ almost everywhere and $|\Delta_z|/\delta\le 4Mw(z)/t\in L^1(\mu)$. By dominated convergence in measure and the identity $(2\pi)^{-1}\int_0^{2\pi}(p^T v_u)^2\,\mathrm d u=w(z)/2$, we obtain
\begin{equation}\label{eq:outside-limit}
\lim_{\delta\downarrow 0}\frac{1}{\delta}\int_{C_\delta^c}\frac{1}{2\pi}\int_0^{2\pi}\Delta_z(\mathcal H_z(u))\,\mathrm d u\,\mathrm d\mu(z)=\frac{1}{2t}\int_{\mathbb T^2}f'(x)w(z)\,\mathrm d\mu(z)>0.
\end{equation}
The last inequality follows from $w>0$, the uniform $x$-marginal
and $\int_0^1f'(x)\,\mathrm dx=J_f>0$.

On $C_\delta$, we have $\Delta_z\le 0$ and $|\Delta_z|\le \mathrm C_\Delta\min\{1,w(z)\}$ with $\mathrm C_\Delta=\max\{\pi,4J_f/t\}$. 
Combining this estimate with \eqref{eq:delta-zero} and
\eqref{eq:outside-limit} yields
\[
\int_{C_\delta}\min\{1,w\}\,\mathrm d\mu\ge c_0\delta,
\qquad
c_0=\min\biggl\{1,\frac1{4t\mathrm C_\Delta}
\int_{\mathbb T^2}f'(x)w(z)\,\mathrm d\mu(z)\biggr\}>0
\]
for all sufficiently small $\delta$.
Since $\mu(C_\delta)=\delta$ and $c_0\le1$, we have
\[
c_0\delta\le\frac{c_0}{2}\delta
+\mu\bigl(C_\delta\cap\{w\ge c_0/2\}\bigr).
\]
Taking $w_0=p_0=c_0/2$ proves \eqref{eq:near-jump}.
\end{proof}

We next choose an orbit segment with exactly one visit to $C_\delta$, at which $w\ge w_0$. We also need to control the sum of $w$ along the segment and the change of $B$ at both endpoints.

\begin{lem}\label{lem:orbit-segment}
Fix $0<\epsilon<\beta p_0/4$ and $\xi>0$. For all sufficiently small $\delta>0$, put $n=\lfloor\epsilon/\delta\rfloor$. There exists a measurable set $G_\delta\subset\Omega$ with $\mu(G_\delta)>0$ such that for every $z\in G_\delta$ some $j_*\in\{0,\dots,n-1\}$ satisfies
\begin{align*}
\{j\in\{0,\dots,n-1\}:T^j z\in C_\delta\}&=\{j_*\},&& w(T^{j_*}z)\ge w_0,\\
\delta\sum_{j=0}^{n-1}w(T^j z)&\le 2K_0\epsilon,
\end{align*}
and, with $z'=D_\delta z$,
\[
\|B(z')^{-1}B(z)\|\le 1+\xi,\qquad \|B(T^n z)^{-1}B(T^n z')\|\le 1+\xi.
\]
\end{lem}

\begin{proof}
Set $Z_n=\sum_{j=0}^{n-1}\mathbf 1_{C_\delta}\circ T^j$ and $X_n=\sum_{j=0}^{n-1}\mathbf 1_{C_\delta\cap\{w\ge w_0\}}\circ T^j$. By Lemma~\ref{lem:two-phases}, the bound $\mu(F)\le\beta^{-1}|F|$ from Lemma~\ref{lem:inv-set} and \eqref{eq:near-jump}, we have
\[
\int_{\mathbb T^2}Z_n(Z_n-1)\,\mathrm d\mu\le\frac{n(n-1)\delta^2}{\beta},\qquad \int_{\mathbb T^2}X_n\,\mathrm d\mu\ge np_0\delta.
\]
Since $X_n\le Z_n(Z_n-1)$ on $\{Z_n\ge 2\}$, we obtain
\[
\mu(Z_n=X_n=1)\ge np_0\delta-\frac{n(n-1)\delta^2}{\beta}\longrightarrow \epsilon p_0-\frac{\epsilon^2}{\beta}>0\qquad (\delta\downarrow 0).
\]
By Birkhoff's ergodic theorem and Lemma~\ref{lem:inv-set}, the orbit-sum bound $\delta\sum_{j=0}^{n-1}w(T^j z)\le 2K_0\epsilon$ holds outside a set of measure $o(1)$ as $\delta\downarrow 0$. Horizontal translation continuity gives $B(z')^{-1}B(z)\to I$ in measure. Since $T^n$ preserves $\mu$ and commutes with $D_\delta$, $B(T^n z)^{-1}B(T^n z')\to I$ in measure as well. Removing these exceptional sets of measure $o(1)$ from $\{Z_n=X_n=1\}$ proves the lemma.
\end{proof}

The following lemma isolates the shear at the unique crossing, and its proof is given in Appendix~\ref{app:riccati}.

\begin{lem}\label{lem:one-shear}
Let $R_j\in\mathrm{SO}(2)$, $p_j\in\mathbb R^2$, $\tau_j\in\mathbb R$, $N_j=(J_0 p_j)p_j^T$ and $w_j=|p_j|^2$ for $0\le j\le n-1$. Fix $j_*\in\{0,\dots,n-1\}$ with $s=|\tau_{j_*}|w_{j_*}>0$ and put $\lambda=\sum_{j\ne j_*}|\tau_j|w_j$. Then
\[
\bigl\|R_{n-1}(I+\tau_{n-1}N_{n-1})\cdots R_0(I+\tau_0 N_0)\bigr\|\ge\sqrt{1+\frac{s^2}{4}}+\frac{s}{2}-(1+s)(e^\lambda-1).
\]
\end{lem}

 Now we are ready to establish the positivity of the Lyapunov exponent.
\begin{prop}\label{prop:positivity}
Let $\alpha\in\mathbb T$ and let $\mu=\mu_Y$ be given by
\eqref{eq:Y-inv}--\eqref{eq:muY-def}.
For every $E\in\mathbb R$, there is no measurable
symmetric positive definite matrix function
$B:\mathbb T^2\to\mathrm{SL}(2,\mathbb R)$
satisfying \eqref{eq:so2-conj}.

Consequently,
\[
L_\mu(E)>0
\qquad\text{whenever }D_E<\infty.
\]
\end{prop}

\begin{proof}
Suppose for contradiction that a matrix function $B$ satisfying \eqref{eq:so2-conj} exists. Apply Lemma~\ref{lem:inv-set} and then Lemma~\ref{lem:near-jump} and choose $s_0=J_f w_0/(2t)>0$. Choose constants $\kappa,\epsilon,\xi>0$ such that
\[
\kappa<\frac{s_0}{4},\qquad \epsilon<\frac{\beta p_0}{4},\qquad e^{2MK_0\epsilon/t}-1\le\frac{s_0}{4(1+s_0)},\qquad (1+\xi)^2\le 1+\kappa.
\]
Fix $\delta>0$ small enough that $M\delta\le J_f/2$ and Lemma~\ref{lem:orbit-segment} applies with $n=\lfloor\epsilon/\delta\rfloor$. Let $\mathcal N$ be the $\mu_Y$-null set where the conjugacy in \eqref{eq:so2-conj} fails. Since $\widetilde\mu\ll\mu_Y$ and $\widetilde\mu$ is invariant under $T$ and $D_\delta$,
\[
\widetilde\mu\biggl(\bigcup_{j=0}^{n-1}
\bigl(T^{-j}\mathcal N\cup D_\delta^{-1}T^{-j}\mathcal N\bigr)\biggr)=0.
\]
Since $\widetilde\mu(G_\delta)>0$ by Lemma~\ref{lem:orbit-segment}, we may choose $z\in G_\delta$ outside this union. Let $j_*$ be the corresponding index. Writing $z'=D_\delta z$ and $R(v)=B(Tv)^{-1}A(v)B(v)$, we have $R(T^jz),R(T^jz')\in\mathrm{SO}(2)$ for $0\le j<n$. Consider the product
\[
P=B(T^n z)^{-1}A(T^{n-1}z')\cdots A(z')B(z).
\]
Conjugating along the translated orbit $z'$ gives
\[
P=\bigl[B(T^n z)^{-1}B(T^n z')\bigr]\,R(T^{n-1}z')\cdots R(z')\,\bigl[B(z')^{-1}B(z)\bigr],
\]
by Lemma~\ref{lem:orbit-segment}, we have
\begin{equation}\label{eq:P-upper}
\|P\|\le(1+\xi)^2\le 1+\kappa.
\end{equation}
On the other hand, inserting \eqref{eq:shear-factor} at each step along the orbit of $z$ gives, with factors ordered from $n-1$ down to $0$,
\[
P=\prod_{j=n-1}^{0}R(T^j z)\bigl(I+\tau(T^j z)N_{T^j z}\bigr).
\]
Since $M\delta\le J_f/2$, \eqref{eq:tau-bounds} and Lemma~\ref{lem:orbit-segment} imply
\[
s=|\tau(T^{j_*}z)|w(T^{j_*}z)\ge s_0,\qquad \lambda=\sum_{j\ne j_*}|\tau(T^j z)|w(T^j z)\le\frac{M\delta}{t}\sum_{j=0}^{n-1}w(T^j z)\le\frac{2MK_0\epsilon}{t}.
\]
Because the function $s\mapsto s/(1+s)$ is increasing on $(0,\infty)$, our choice of $\epsilon$ gives $(1+s)(e^\lambda-1)\le s/4$. Applying Lemma~\ref{lem:one-shear} therefore yields
\[
\|P\|\ge 1+\frac{s}{2}-(1+s)(e^\lambda-1)\ge 1+\frac{s}{4}\ge 1+\frac{s_0}{4},
\]
which contradicts \eqref{eq:P-upper}.

If $D_E<\infty$ and $L_\mu(E)=0$, then \eqref{eq:gamma-phi-lip}
and Proposition~\ref{prop:conjugacy} give the excluded conjugacy.
Thus $L_\mu(E)>0$. Under the hypotheses of \eqref{eq:dos-bound},
$D_E\le d^{-1}$ for every $E\in\mathbb R$.

 This completes the proof.
\end{proof}

\section{Counting functions and Green's function estimates}\label{sec:counting-greens}

In this section we combine quadratic Weyl discrepancy estimates with the counting-function and determinant method of \cite{JK24} to obtain uniform finite-volume determinant estimates (Lemma~\ref{lem:det-bounds}) and exponential off-diagonal decay of nonresonant Green's functions (Lemma~\ref{lem:greens}).

Fix $\alpha\in\mathbb T$. For $E\in\mathbb R$ and $z\in\mathbb T^2$,
let
\[
 F(E):=\nu_\alpha((-\infty,E]),\qquad
 F_N(E;z):=\frac1N\Tr\mathbf 1_{(-\infty,E]}
             \bigl(H_{[0,N-1]}(z)\bigr).
\]
Thus $F$ is the integrated density of states and $F_N$ is the
normalized finite-volume counting function. For $N\ge 1$ and $z\in\mathbb T^2$, define the discrepancy
of the orbit segment $\{T_\alpha^jz\}_{j=0}^{N-1}$ by
\[
 \mathcal D_N(z):=\sup_R
 \left|\frac1N\sum_{j=0}^{N-1}\mathbf 1_R(T_\alpha^jz)-|R|\right|,
\]
where $R$ ranges over all half-open axis-parallel rectangles
in $\mathbb T^2$ and $|R|$ denotes its normalized Haar measure.

We first establish the discrepancy estimate.
\begin{lem}
\label{lem:discrepancy}
If $\alpha\in\mathbb T$ satisfies the Diophantine condition
\begin{equation}\label{eq:diophantine-2}
\|k\alpha\|_{\mathbb T}\ge\gamma|k|^{-2},\qquad k\in\mathbb Z\setminus\{0\},
\end{equation}
for some $\gamma>0$, then there exists a constant $\mathrm C=\mathrm C(\gamma)>0$ such that
\begin{equation}\label{eq:discrepancy-bound}
\sup_{z\in\mathbb T^2}\mathcal D_N(z)\le \mathrm C N^{-1/20},\qquad N\ge 1.
\end{equation}
\end{lem}

The proof 
is given in Appendix~\ref{app:dynamics}.

To compare $F_N$ with $F$, we average the counts on blocks of
length $K$ along the orbit.
\begin{lem}\label{lem:counting-comp}
Let $K,N,P$ be positive integers with $K\le N$ and $u=(K+1)/P<1/2$. There exists an absolute constant $\mathrm C>0$ such that for all $E\in\mathbb R$ and $z\in\mathbb T^2$,
\begin{equation}\label{eq:counting-comp}
F(E-Mu)-b_N(z)\le F_N(E;z)\le F(E+Mu)+b_N(z),
\end{equation}
where $b_N(z)=\mathrm C\bigl(K^{-1}+K/N\bigr)+2u+P^2\mathcal D_N(z)$. 
\end{lem}
The proof is given in Appendix~\ref{app:dynamics}.
\begin{rem}
The estimate \eqref{eq:counting-comp} requires no lower-slope assumption on $f$.
\end{rem}

\begin{prop}\label{prop:counting-conv}
Assume \eqref{eq:local-slope} and \eqref{eq:diophantine-2}.
Let $d>0$ be the constant in Proposition~\ref{prop:spectral-flow}
for $\mathbb T^2$. Then
\begin{equation}\label{eq:counting-conv}
 \sup_{E\in\mathbb R,\,z\in\mathbb T^2}|F_N(E;z)-F(E)|
 \le \mathrm C N^{-1/120}\qquad(N\ge1),
\end{equation}
where $\mathrm C=\mathrm C(M,d,\gamma)$.
\end{prop}

\begin{proof}
Lemma~\ref{lem:adjacent-returns} gives the uniform return condition
on $\mathbb T^2$. Hence \eqref{eq:dos-bound} yields
\[
 |F(E')-F(E)|\le d^{-1}|E'-E|
 \qquad(E,E'\in\mathbb R).
\]
Take $K=\lfloor N^{1/120}\rfloor$ and $P=\lfloor N^{1/60}\rfloor$.
For sufficiently large $N$, $u=(K+1)/P<1/2$. Applying the Lipschitz
bound at $E\pm Mu$ in \eqref{eq:counting-comp} and using
\eqref{eq:discrepancy-bound}, we obtain
\begin{align*}
 |F_N(E;z)-F(E)|
 &\le (M/d+2)u+\mathrm C\bigl(K^{-1}+K/N\bigr)
      +\mathrm C(\gamma) P^2 N^{-1/20}\\
 &\leq \mathrm C(M,d,\gamma)\bigl(
      N^{-1/120}+N^{-119/120}+N^{-1/60}\bigr)
 \leq \mathrm C(M,d,\gamma) N^{-1/120}.
\end{align*}

The estimate is uniform in $E$ and $z$, which completes the proof.
\end{proof}

To apply \eqref{eq:counting-conv} in the Thouless formula,
we truncate $\log|E-s|$ near $s=E$.

We use the Thouless formula to estimate the normalized Dirichlet
determinants $p_B(E)$ defined in \eqref{eq:norm-det}. The boundary
Green's function estimates then follow from Cramer's rule.

\begin{lem}\label{lem:det-bounds}
Under the assumptions of Proposition~\ref{prop:counting-conv},
$L_\alpha$ is continuous on $\mathcal E$. For every finite interval
$B\subset\mathbb Z$ of length $|B|\ge1$, every $z\in\mathbb T^2$, and
every $E\in\mathcal E$,
\begin{equation}\label{eq:det-upper}
 \frac{1}{|B|}\log|p_B(E)|\le L_\alpha(E)+\mathrm C |B|^{-\frac{1}{240}}.
\end{equation}
Moreover, if $\dist(E,\sigma(H_B(z)))\ge e^{-|B|^{1/240}}$, then
\begin{equation}\label{eq:det-two-sided}
 \left|\frac{1}{|B|}\log|p_B(E)|-L_\alpha(E)\right|
 \le \mathrm C |B|^{-\frac{1}{240}}.
\end{equation}
Here $\mathrm C=\mathrm C(f,t,d,\gamma)$, and we take
$\log 0=-\infty$.
\end{lem}

The proof is given in Appendix~\ref{app:dynamics}.

\begin{lem}\label{lem:greens}
 Assume the hypotheses of Proposition~\ref{prop:counting-conv}.
Then $\min_{E\in\mathcal E}L_\alpha(E)>0$. Fix $R_0\ge0$ and
let $B=[k-N,k+N]\cap\mathbb Z$, $N\ge1$. If $j\in B$,
$|j-k|\le R_0$, and $E\in\mathcal E$ satisfies
\[
 \dist(E,\sigma(H_B(z)))\ge e^{-(2N+1)^{\frac{1}{240}}},
\]
then
\begin{equation}\label{eq:greens-decay}
 t\max_{\sigma=\pm1}|G_B(j,k+\sigma N;E)|
 \le e^{-\left(L_\alpha(E)-\mathrm C_{\mathrm G} N^{-\frac{1}{240}}\right)N},
\end{equation}
where $\mathrm C_{\mathrm G}=\mathrm C_{\mathrm G}(f,t,d,\gamma,R_0)$.
\end{lem}

\begin{proof}
Let $B=[h,k]\cap\mathbb Z$ and $E\notin\sigma(H_B(z))$. For each
$j\in B$, Cramer's rule and the tridiagonal structure of $EI-H_B(z)$
give
\[
 |G_B(j,h;E)|
 =\frac{t^{j-h}|\det(EI-H_{[j+1,k]}(z))|}
        {|\det(EI-H_B(z))|},
 \qquad
 |G_B(j,k;E)|
 =\frac{t^{k-j}|\det(EI-H_{[h,j-1]}(z))|}
        {|\det(EI-H_B(z))|}.
\]
Using the normalization \eqref{eq:norm-det}, we obtain
\begin{equation}\label{eq:cramer}
 t|G_B(j,h;E)|=\frac{|p_{[j+1,k]}(E)|}{|p_B(E)|},
 \qquad
 t|G_B(j,k;E)|=\frac{|p_{[h,j-1]}(E)|}{|p_B(E)|},
\end{equation}
with the convention $p_{\varnothing}(E)=1$.
From Proposition~\ref{prop:positivity} and \eqref{eq:dos-bound}, $L_\alpha(E)>0$ on $\mathcal E$. By Lemma~\ref{lem:det-bounds}, $L_\alpha$ is continuous, so its minimum on $\mathcal E$ is positive.
Moreover, the Thouless formula gives
\[
 0<\min_{E\in\mathcal E}L_\alpha(E)
 \le \max_{E\in\mathcal E}L_\alpha(E)
 \le \log\!\left(\frac{\operatorname{diam}(\mathcal E)}{t}\right).
\]
For $B=[k-N,k+N]\cap\mathbb Z$, the numerator intervals in
\eqref{eq:cramer} have lengths $N-(j-k)$ and $N+(j-k)$, both at most
$N+R_0$. Applying \eqref{eq:det-upper} to the numerators and
\eqref{eq:det-two-sided} to the denominator gives
\begin{align*}
 \log\!\left(t\max_{\sigma=\pm1}|G_B(j,k+\sigma N;E)|\right)
 &\le -N L_\alpha(E)+(R_0-1)L_\alpha(E)\\
 &\quad+\mathrm C(f,t,d,\gamma)\bigl((N+R_0)^{\frac{239}{240}}
                         +(2N+1)^{\frac{239}{240}}\bigr)\\
 &\le -N L_\alpha(E)+\mathrm C_{\mathrm G} N^{\frac{239}{240}}.
\end{align*}
Exponentiating proves \eqref{eq:greens-decay}.
\end{proof}

\section{Localization and exact decay for a fixed initial phase}\label{sec:localization}

Under \eqref{eq:lower-slope}, we adapt the argument of
\cite{SW26} to exclude double resonances at large scales
by varying $\alpha$ alone. Combining this with the Green's
function estimate \eqref{eq:greens-decay}, we establish
exponential localization (Proposition~\ref{prop:localization})
and the exact decay rate in both directions
(Proposition~\ref{prop:exact-decay}), completing the proof
of Theorem~\ref{thm:localization}.

Fix $t>0$ and $\theta\in\mathbb T$, and set $b=1/240$.
In this section, $H_B(\alpha)$ denotes the Dirichlet restriction
of $H_{\alpha,\theta}$ to $B$. Write $E_i(B;\alpha)$ for its $i$th
eigenvalue in increasing order and $\varphi_i$ for a corresponding
normalized eigenvector. We begin with a Shnol-type spectral criterion
for pure point spectrum.

\begin{lem}\label{lem:shnol}
Let $H$ be a bounded self-adjoint nearest-neighbor Schr\"odinger operator on $\ell^2(\mathbb Z)$ with nonzero real constant hopping and let $S\subset\mathbb R$ be a Borel set. If every polynomially bounded solution of $Hu=Eu$ with $E\in S$ belongs to $\ell^2(\mathbb Z)$, then the restriction of $H$ to $\Ran\mathbf 1_S(H)$ has pure point spectral type.
\end{lem}
The proof of this lemma is given in Appendix~\ref{app:spectral}.

\begin{lem}\label{lem:separation}
Assume \eqref{eq:local-slope} and let $V\subset\mathbb T$ be an open arc supplied by Lemma~\ref{lem:adjacent-returns}. With $K$ as in that lemma, take $d$ from \eqref{eq:mass-lower} and $L_V=K+1$. Then
\begin{equation}\label{eq:mass-fixed-theta}
a\sum_{\substack{j\in B\\ \{\theta+j^2\alpha\}\in I_0}}|\varphi(j)|^2\ge d
\end{equation}
for every $\alpha\in V$, every finite interval $B\subset\mathbb Z$
with $|B|\ge L_V$ and every normalized eigenfunction $\varphi$
of $H_B(\alpha)$.

Choose an integer $D>2+\sqrt{M/d}$ and set, for $m\in\mathbb Z$ with $|m|\ge D L_V$,
\[
N=\lfloor|m|/D\rfloor,\qquad C_N=[-N,N]\cap\mathbb Z,\qquad F_m=m+C_N,\qquad s_N=e^{-N^b}.
\]
For the resonant frequency set
\[
B_m=\bigl\{\alpha\in V:\dist\bigl(\sigma(H_{C_N}(\alpha)),\,\sigma(H_{F_m}(\alpha))\bigr)<2s_N\bigr\},
\]
there exists a constant $\mathrm C=\mathrm C(V,M,d,D)>0$ such that
\begin{equation}\label{eq:bad-set-measure}
|B_m|\le \mathrm C N^3 e^{-N^b}.
\end{equation}
Consequently, for almost every $\alpha\in V$ and all sufficiently large $|m|$,
\begin{equation}\label{eq:sep-ae}
\dist\bigl(\sigma(H_{C_N}(\alpha)),\,\sigma(H_{F_m}(\alpha))\bigr)\ge 2s_N.
\end{equation}
\end{lem}

\begin{proof}
Estimate \eqref{eq:mass-fixed-theta} follows directly from Proposition~\ref{prop:spectral-flow} and Lemma~\ref{lem:adjacent-returns}, uniformly for $\alpha\in V$. For each $j\in(C_N\cup F_m)\setminus\{0\}$, the equation $\theta+j^2\alpha\in\mathbb Z$ has at most $j^2$ solutions in $\mathbb T$. Summing $j^2$ over $j\in C_N\cup F_m$ (where $|j|\le |m|+N\le(D+1)N+D$) shows that these jump points divide $V$ into at most $\mathrm C(D)N^3$ open intervals.

On each continuity interval, the simple Dirichlet eigenvalues of $H_B(\alpha)$ are Lipschitz in $\alpha$. For $B\in\{C_N,F_m\}$,   the Hellmann--Feynman formula gives, almost everywhere,
\[
E_i'(B;\alpha)=\sum_{j\in B\setminus\{0\}}j^2 f'(\{\theta+j^2\alpha\})|\varphi_i(j)|^2.
\]
The potential at  $j=0$ is independent of $\alpha$. For $j\ne 0$, the preimage of the exceptional null set for $f'$ under  $\alpha\mapsto\theta+j^2\alpha \pmod 1$ is null. Using $0\le f'\le M$ on $C_N$ and \eqref{eq:mass-fixed-theta} on $F_m$ (where $|j|\ge|m|-N\ge(D-1)N$), we obtain
\[
0\le E_i'(C_N;\alpha)\le MN^2,\qquad E_j'(F_m;\alpha)\ge d(|m|-N)^2\ge d(D-1)^2 N^2.
\]
Setting $\kappa=d(D-1)^2-M>0$, we deduce that $(E_j(F_m;\alpha)-E_i(C_N;\alpha))'\ge\kappa N^2$ almost everywhere on each continuity interval. By absolute continuity, the measure of $\{\alpha:|E_j(F_m;\alpha)-E_i(C_N;\alpha)|<2s_N\}$ within a single continuity interval is at most $4s_N/(\kappa N^2)$. Summing over at most $\mathrm C(D) N^3$ intervals and $(2N+1)^2$ eigenvalue pairs yields
\[
|B_m|\le \mathrm C(D) N^3(2N+1)^2\frac{4s_N}{\kappa N^2}\le \mathrm C(V,M,d,D) N^3 e^{-N^b},
\]
which proves \eqref{eq:bad-set-measure}. Since $N=\lfloor|m|/D\rfloor$ and $b>0$, $\sum_m|B_m|<\infty$, so the Borel--Cantelli lemma proves \eqref{eq:sep-ae}.
\end{proof}
By \eqref{eq:sep-ae}, a resonance on $C_N$ excludes one on $F_m$
at the same energy. Now we are ready to obtain the localization for fixed $\theta.$
\begin{prop}\label{prop:localization}
Assume \eqref{eq:local-slope}. For each fixed $t>0$ and $\theta\in\mathbb T$,
there exists a full-measure set $G_{t,\theta}\subset\mathbb T$
of irrational frequencies with the following property. For every
$\alpha\in G_{t,\theta}$, $H_{\alpha,\theta}$ has pure point spectral
type and every polynomially bounded solution of $H_{\alpha,\theta}u=Eu$,
$E\in\mathcal E$, decays exponentially. For fixed $\alpha$, the decay
exponent can be chosen independently of $E$ and $u$. The prefactor
may depend on $u$.
\end{prop}

\begin{proof}
By the Borel--Cantelli lemma, almost every $\alpha$ satisfies
\eqref{eq:diophantine-2} for some $\gamma=\gamma(\alpha)>0$,
since $\sum_{k\ge1}|\{\alpha:\|k\alpha\|_{\mathbb T}<k^{-2}\}|<\infty$.
Cover the irrational frequencies by countably many arcs $V$ from
Lemma~\ref{lem:adjacent-returns}. Remove from the above Diophantine
set the exceptional null sets in Lemma~\ref{lem:separation} for these
arcs. The remaining set $G_{t,\theta}$ is independent of $E$ and $u$.

Fix $\alpha\in G_{t,\theta} $ and $E\in\mathcal E$, select an arc $V$ containing $\alpha$ and let $D$ be the integer from Lemma~\ref{lem:separation}. By Lemma~\ref{lem:greens},
\[
L=L_\alpha(E)\ge L_*=\min_{E'\in\mathcal E}L_\alpha(E')>0.
\]
Let $0\ne u$ solve $H_{\alpha,\theta}u=Eu$ with $|u(n)|\le \mathrm C_u(1+|n|)^p$ for some $p\ge 0$ and $\mathrm C_u\in(0,\infty)$. For any finite interval $B=[h,k]\cap\mathbb Z$ with $E\notin\sigma(H_B(\alpha))$, the resolvent identity gives
\begin{equation}\label{eq:poisson}
u(j)=tG_B(j,h;E)u(h-1)+tG_B(j,k;E)u(k+1),\qquad j\in B.
\end{equation}
Choose $j_0\in\{0,1\}$ with $u(j_0)\ne 0$. We take the same $\mathrm C_{\mathrm G}$ for $R_0=0,1$. Note that $s_N=e^{-N^b}>e^{-(2N+1)^b}$ for all $N\ge 1$. If $\dist(E,\sigma(H_{C_N}(\alpha)))\ge s_N$ held along an infinite sequence of integers $N$, then applying \eqref{eq:greens-decay} with $R_0=1$ and \eqref{eq:poisson} on $C_N$ would give
\[
0<|u(j_0)|\le 2\mathrm C_u(N+2)^p\exp\bigl(-NL+\mathrm C_{\mathrm G} N^{1-b}\bigr)\longrightarrow 0,
\]
which is a contradiction. Thus $\dist(E,\sigma(H_{C_N}(\alpha)))<s_N$ for all sufficiently large $N$. It follows from \eqref{eq:sep-ae} that \[\dist(E,\sigma(H_{F_m}(\alpha)))>s_N>e^{-(2N+1)^b},\]
for all sufficiently large $|m|$. Applying \eqref{eq:poisson} and \eqref{eq:greens-decay} with $R_0=0$ on $F_m=[m-N,m+N]\cap\mathbb Z$ yields
\begin{equation}\label{eq:u-decay-step}
|u(m)|\le\exp\bigl(-NL+\mathrm C_{\mathrm G} N^{1-b}\bigr)\bigl(|u(m-N-1)|+|u(m+N+1)|\bigr),\qquad N=\lfloor|m|/D\rfloor,
\end{equation}
for all sufficiently large $|m|$. Since $N=|m|/D+O(1)$ and  
\[|u(m\pm(N+1))|\le \mathrm C_u(1+|m|+N+1)^p,\]  we obtain
\[|u(m)|\le \mathrm C_u' e^{-L_*|m|/(3D)}\] for all $m\in\mathbb Z$. Applying Lemma~\ref{lem:shnol} with $S=\mathcal E$ proves that $H_{\alpha,\theta}$ has pure point spectral type.
\end{proof}

To sharpen the decay rate from $L_*/(3D)$ to the Lyapunov exponent $L_\alpha(E)$, we combine a maximum-principle comparison lemma \ref{lem:exp-comp} with a transfer-matrix upper bound lemma \ref{lem:transfer-upper}. Both lemmas are proved in Appendix~\ref{app:spectral}.

\begin{lem}\label{lem:exp-comp}
Let $u:\mathbb Z\to\mathbb C$ be bounded, $D>1$ and $L>0$. Suppose that for all sufficiently large $|m|$,
\[
|u(m)|\le e^{-LN+o(N)}\bigl(|u(m-N-1)|+|u(m+N+1)|\bigr),\qquad N=\lfloor|m|/D\rfloor.
\]
Then for every $0<c<L$, there exists $\mathrm C_{u,c}\in(0,\infty)$ such that $|u(n)|\le \mathrm C_{u,c}e^{-c|n|}$ for all $n\in\mathbb Z$.
\end{lem}
\begin{lem}\label{lem:transfer-upper}
Under the assumptions of Proposition~\ref{prop:counting-conv}, fix $E\in\mathcal E$ and set $L=L_\alpha(E)>0$. For any interval $[h,k]\cap\mathbb Z$ of length $m=k-h+1\ge 1$, define the transfer product $P_{[h,k]}=\mathcal{A}_k(E)\cdots \mathcal{A}_h(E)$ with $\mathcal{A}_j(E)$ as in \eqref{eq:transfer-matrix}. Then, uniformly in $z\in\mathbb T^2$ and $h\le k$, we have
\[
\|P_{[h,k]}^{-1}\|=\|P_{[h,k]}\|\le\exp\bigl(mL+\mathrm C_{\mathrm{tr}}m^{1-b}\bigr),
\]
where $\mathrm C_{\mathrm{tr}}=\mathrm C_{\mathrm{tr}}(f,t,d,\gamma)$.
\end{lem}

\begin{prop}\label{prop:exact-decay}
For every $\alpha\in G_{t,\theta}$ and every nonzero eigenfunction $\psi$ of $H_{\alpha,\theta}$ with eigenvalue $E\in\mathcal E$,
\begin{equation}\label{eq:exact-decay-prop}
\lim_{n\to\pm\infty}-\frac{1}{|n|}\log\bigl(|\psi(n)|^2+|\psi(n+1)|^2\bigr)^{1/2}=L_\alpha(E).
\end{equation}
In particular, for every $0<c<L_\alpha(E)$ there exists $\mathrm C_{\psi,c}\in(0,\infty)$ such that $|\psi(n)|\le \mathrm C_{\psi,c}e^{-c|n|}$ for all $n\in\mathbb Z$.
\end{prop}

\begin{proof}
Set $L=L_\alpha(E)>0$ and $w_n=(\psi(n+1),\psi(n))^T$. By \eqref{eq:u-decay-step} and Lemma~\ref{lem:exp-comp}, we have 
\[\liminf_{n\to\pm\infty}-|n|^{-1}\log|w_n|\ge L.\]
On the other hand, $w_0=P_{[1,n]}^{-1}w_n$ for $n>0$ and $w_0=P_{[n+1,0]}w_n$ for $n<0$. Since $\psi\ne 0$ implies $w_0\ne 0$, Lemma~\ref{lem:transfer-upper} gives
\[
0<|w_0|\le\exp\bigl(|n|L+\mathrm C_{\mathrm{tr}}|n|^{1-b}\bigr)|w_n|,
\]
whence $\limsup_{n\to\pm\infty}-|n|^{-1}\log|w_n|\le L$. This proves \eqref{eq:exact-decay-prop}.
\end{proof}

\begin{proof}[Proof of Theorem~\ref{thm:localization}]
By Proposition~\ref{prop:localization}, for each fixed $t>0$ and $\theta\in\mathbb T$, $H_{\alpha,\theta}$ exhibits Anderson localization for every $\alpha\in G_{t,\theta}$. Proposition~\ref{prop:exact-decay} yields \eqref{eq:exact-decay} and the bound $|\psi(n)|\le\mathrm C_{\psi,c}e^{-c|n|}$ for every $0<c<L_\alpha(E)$. Finally, Proposition~\ref{prop:positive-series} below shows that \[0<2c_{\mathrm{all}}\le\inf_{\alpha\in\mathbb T,\,E\in\mathcal E}L_\alpha(E),\] so taking $c=c_{\mathrm{all}}<L_\alpha(E)$ yields \[|\psi(n)|\le\mathrm C_\psi e^{-c_{\mathrm{all}}|n|}\]
for all $n\in\mathbb Z$.
\end{proof}

\section{Determinant bounds with a positive imaginary potential}
\label{sec:imag-det}

In this section, we introduce a positive imaginary potential supported
on visits to $I_0$. Combining the expansion estimate in
Lemma~\ref{lem:j-form} with Jacobi's determinant formula in
Lemma~\ref{lem:det-comp}, we derive a lower bound for $L_\alpha(E)$
in terms of averaged real Dirichlet determinants
(Proposition~\ref{prop:det-lower-bound}).

Assume \eqref{eq:lower-slope}. Set
\[
 V_j=f(q_j(z)),\qquad W_j=\mathbf 1_{I_0}(q_j(z)),\qquad
 e_1=(1,0)^T,\qquad e_2=(0,1)^T.
\]
For $E\in\mathbb R$ and $\delta,\eta\ge0$, define
\[
 \mathcal{A}_j^{\delta,\eta}
 =\begin{pmatrix}
 \dfrac{E-V_j+i(\delta+\eta W_j)}{t} & -1\\
 1 & 0
 \end{pmatrix},
 \qquad
 P_n^{\delta,\eta}
 =\mathcal{A}_{n-1}^{\delta,\eta}\cdots \mathcal{A}_0^{\delta,\eta},
 \qquad P_0^{\delta,\eta}=I_2.
\]
For a square matrix $A$, set $\operatorname{Im}A=(A-A^*)/(2i)$.
For Hermitian matrices, $A\ge B$ means $v^*(A-B)v\ge0$ for all $v$.
In particular, $\mathcal{A}_j^{0,0}=\mathcal{A}_j(E)$ by \eqref{eq:transfer-matrix}.

Let
\[
 J=\begin{pmatrix}0&i\\-i&0\end{pmatrix}.
\]
A direct computation gives
\begin{equation}\label{eq:A-J-pos}
 (\mathcal{A}_j^{\delta,\eta})^*J\mathcal{A}_j^{\delta,\eta}-J
 =\frac{2(\delta+\eta W_j)}{t}e_1e_1^T\ge0,
\end{equation}
and
\begin{equation}\label{eq:P-J-pos}
 (P_n^{\delta,\eta})^*JP_n^{\delta,\eta}-J
 =\frac2t\sum_{j=0}^{n-1}(\delta+\eta W_j)
 (P_j^{\delta,\eta})^*e_1e_1^TP_j^{\delta,\eta}
 \ge0.
\end{equation}
The following lemma quantifies this expansion.

\begin{lem}\label{lem:j-form}
Let $P\in\mathrm{SL}(2,\mathbb C)$ satisfy $D=P^*JP-J\ge0$
and define
\[
 m(P)=\inf_{v^*Jv>0}
 \left(\frac{v^*P^*JPv}{v^*Jv}\right)^{1/2}.
\]
Then
\begin{equation}\label{eq:mP-formula}
 1\le m(P)\le\|P\|, 
 \qquad
 \log m(P)=\arsinh\left(\frac{\sqrt{\det D}}{2}\right).
\end{equation}
For any two such matrices $P_1,P_2$, one gets
\[
 m(P_2P_1)\ge m(P_2)m(P_1).
\]
In particular, these estimates apply to $P_n^{\delta,\eta}$
by \eqref{eq:P-J-pos}.
\end{lem}

The proof is given in Appendix~\ref{app:det}.

We apply Lemma~\ref{lem:j-form} to products of length $kn$ and
let $k\to\infty$ with $n$ fixed.

\begin{lem}\label{lem:det-comp}
For every $\alpha\in\mathbb{T}$, $E\in\mathbb{R}$, $n\ge 1$, and $\eta\ge 0$,
we have
\begin{equation}\label{eq:imag-pot-bound}
L_\alpha(E) \ge \frac{1}{n}\int_{\mathbb{T}^{2}} \log m(P_{n}^{0,\eta})\,\mathrm dz - \frac{2\pi\eta}{a}.
\end{equation}
\end{lem}

The proof is given in Appendix~\ref{app:det}.

By \eqref{eq:mP-formula}, it remains to bound a $2\times 2$ determinant
from below in terms of $G_n$.

\begin{lem}\label{lem:det-lower}
Let $B_0=B_0^*$ and $W\ge0$ be matrices of the same size. Then $|\det(B_0+i\eta W)|\ge|\det B_0|$ for all $\eta\ge 0$. Moreover, with $G_n(z;\alpha,E)$ defined in \eqref{eq:Gn-def}, for $\alpha\in\mathbb{T},E\in\mathbb{R}$, $z\in\mathbb{T}^2$ and $\eta\ge0$,
\begin{equation}\label{eq:det-Dn-lower}
\det\bigl((P_n^{0,\eta})^*JP_n^{0,\eta}-J\bigr)\ge\biggl(\frac{2\eta}{t}\biggr)^2 G_n(z;\alpha,E)^2,\qquad n\ge 2.
\end{equation}
\end{lem}

The proof is given in Appendix~\ref{app:det}.

\begin{prop}
\label{prop:det-lower-bound}
For every $\alpha\in\mathbb T$, $E\in\mathbb R$, $n\ge 2$, and $\eta\ge 0$,
\begin{equation}\label{eq:phi-Gn}
L_\alpha(E)\ge\frac{1}{n}\int_{\mathbb T^2}\arsinh\biggl(\frac{\eta}{t}G_n(z;\alpha,E)\biggr)\,\mathrm d z-\frac{2\pi\eta}{a}.
\end{equation}
\end{prop}

\begin{proof}
Let \[D_n=(P_n^{0,\eta})^*JP_n^{0,\eta}-J.\]
By \eqref{eq:det-Dn-lower}, since $\eta, G_n\ge 0$ and $t>0$, we have
\[\frac{1}{2}\sqrt{\det D_n}\ge\frac{\eta}{t}G_n(z;\alpha,E).\]
Applying \eqref{eq:mP-formula} and the monotonicity of $\arsinh$ on $[0,\infty)$ yields
\[
\log m(P_n^{0,\eta})=\arsinh\biggl(\frac{\sqrt{\det D_n}}{2}\biggr)\ge\arsinh\biggl(\frac{\eta}{t}G_n(z;\alpha,E)\biggr).
\]
Integrating over $\mathbb T^2$, dividing by $n$ and applying
Lemma~\ref{lem:det-comp}, we obtain \eqref{eq:phi-Gn}.

This completes the proof.
\end{proof}

\section{Explicit lower bounds for the decay rate}\label{sec:explicit-bounds}

In this section we use Proposition~\ref{prop:det-lower-bound} to derive the uniform quantitative lower bounds on $L_\alpha(E)$ over $\mathbb T\times\mathcal E$, by which we prove Theorem~\ref{thm:lower-bounds}. Assume \eqref{eq:lower-slope}, write $\ell=|I_0|$ and recall $U=4+J_f/t$ from \eqref{eq:U-def}.

\subsection{Two elementary lower bounds}\label{sec:elem-bounds}
 Since $D_{(0,1)}(E)=1$
and $W_j\in\{0,1\}$, \eqref{eq:Gn-def} gives
\[
G_2(z;\alpha,E)
=\sqrt{W_0W_1}
=W_0W_1
=\mathbf 1_{I_0}(q_0(z))
 \mathbf 1_{I_0}(q_1(z)).
\]
By Lemma~\ref{lem:two-phases}, we obtain
\[
\bigl|\{z\in\mathbb T^2:
q_0(z)\in I_0,\ q_1(z)\in I_0\}\bigr|
=|I_0|^2=\ell^2.
\]
Hence, for every $\eta>0$, we have
\[
\int_{\mathbb T^2}
\arsinh\biggl(\frac{\eta}{t}G_2(z;\alpha,E)\biggr)
\,\mathrm dz
=\ell^2\arsinh\biggl(\frac{\eta}{t}\biggr).
\]
Applying Proposition~\ref{prop:det-lower-bound}
with $n=2$, we obtain
\[
L_\alpha(E)\ge
F(\eta):=
\frac{\ell^2}{2}\arsinh\biggl(\frac{\eta}{t}\biggr)
-\frac{2\pi\eta}{a}.
\]

By calculation we get
\[
 F'(\eta)=\frac{\ell^2}{2t\sqrt{1+(\eta/t)^2}}-\frac{2\pi}{a}.
\]
If $r=a\ell^2/(4\pi t)>1$, the maximum of $F(\eta)$ is attained at $\eta_*=t\sqrt{r^2-1}$, yielding
\begin{equation}\label{eq:elem-arcosh}
L_\alpha(E)\ge\frac{\ell^2}{2}\Bigl(\arcosh r-\sqrt{1-r^{-2}}\Bigr)>0,\qquad \alpha\in\mathbb T,\quad E\in\mathcal E,
\end{equation}
where we use the fact that the function $r\mapsto\arcosh r-\sqrt{1-r^{-2}}$ vanishes at $r=1$ and has derivative $\sqrt{r^2-1}/r^2>0$ for $r>1$.

Under the global lower-slope assumption, $f'\ge a_0$ almost
everywhere on $[0,1]$. Between jumps, the Hellmann--Feynman formula
gives $e_i'(x)\ge a_0\sum_{n\in B}|\psi_i(n;x)|^2=a_0$ almost
everywhere. The crossing count \eqref{eq:crossing-sum} and the
averaging argument in the proof of Proposition~\ref{prop:spectral-flow}
therefore give $\mathrm d\nu_\alpha\le a_0^{-1}\,\mathrm ds$ for every
$\alpha\in\mathbb T$. In particular, $\nu_\alpha([E-r,E+r])\le2r/a_0$.
If $X$ has law $\nu_\alpha$, the quantile function $Q_E$ of $|E-X|$
satisfies $Q_E(p)\ge a_0p/2$ for $0<p<1$. Hence
\begin{equation}\label{eq:elem-global-slope}
L_\alpha(E)=\int_0^1\log Q_E(p)\,\mathrm d p-\log t\ge\int_0^1\log\frac{a_0 p}{2}\,\mathrm d p-\log t=\log\frac{a_0}{2et}.
\end{equation}

\subsection{Uniform growth of averaged determinants}\label{sec:uniform-growth}

Set $G_1=A_1=0$ and recall $A_n(\alpha,E)$ and $A_n^*$ from \eqref{eq:An-def} for $n\ge 2$. We also write
\[
\mathcal T_j=P_j^{0,0},\qquad h_j=e_1^T\mathcal T_j,\qquad Q_n=\sum_{j=0}^{n-1}W_j h_j^T h_j.
\]
To treat rational and irrational frequencies uniformly, we first construct an invariant set with uniform adjacent returns for every $\alpha\in\mathbb T$.

\begin{lem}\label{lem:inv-returns}
For every $\alpha\in\mathbb T$, there exist a
$T_\alpha$-invariant measurable set
$\Omega=\mathbb T\times Y$ with $\beta=|Y|>0$ and
an integer $K\ge 3$ such that every $K$ consecutive
sites of every orbit in $\Omega$ contain an adjacent
pair in $I_0$. Writing
$\mathrm d\mu_\Omega=\beta^{-1}\mathbf 1_\Omega\,\mathrm d z$,
$\nu_\Omega=\nu_{\mu_\Omega}$ and
$L_\Omega=L_{\mu_\Omega}$, one has $L_\Omega(E)>0$
for every $E\in\mathbb R$.
\end{lem}

\begin{proof}
Set $T=T_\alpha$ and
\[
 \mathcal U=\{(x,y)\in\mathbb T^2:
 x,\ x+y+\alpha\in I_0\}.
\]
We first construct a $T$-invariant set
$\Omega=\mathbb T\times Y$ with $|Y|>0$ and
 $K\ge 3$ such that
\[
 \Omega\subset\bigcup_{j=0}^{K-2}T^{-j}\mathcal U.
\]
If $\alpha$ is irrational, take $\Omega=\mathbb T^2$
and $K=K_0+1$, where $K_0$ is given by
Lemma~\ref{lem:adjacent-returns}.

Suppose that $\alpha$ is rational. Choose $q\ge 1$
with $q\alpha\in\mathbb Z$. Then
\[
 T^q(x,y)=(x+qy,y)\pmod 1.
\]
Choose an irrational $y_*$ such that
$I_0\cap(I_0-y_*-\alpha)\ne\varnothing$.
By minimality of the rotation $x\mapsto x+qy_*$,
\[
 \mathbb T\times\{y_*\}
 \subset\bigcup_{r\ge 0}T^{-rq}\mathcal U.
\]
By compactness and the openness of $\mathcal U$,
there exist an integer $N\ge 2$ and an open
neighborhood $V$ of $y_*$ such that
\[
 \mathbb T\times V
 \subset\bigcup_{r=0}^{N-1}T^{-rq}\mathcal U.
\]
Set
\[
 Y=\bigcup_{k=0}^{q-1}(V-2k\alpha),
 \qquad \Omega=\mathbb T\times Y.
\]
Then $|Y|>0$, $Y+2\alpha=Y$ and
\[
 \Omega
 =\bigcup_{k=0}^{q-1}T^{-k}(\mathbb T\times V)
 \subset\bigcup_{k=0}^{q-1}\bigcup_{r=0}^{N-1}
 T^{-(rq+k)}\mathcal U
 =\bigcup_{j=0}^{qN-1}T^{-j}\mathcal U.
\]
Thus $K=qN+1$ suffices.

In both cases, for every $z\in\Omega$ and
$m\in\mathbb Z$, $T^mz\in\Omega$. Hence
\[
 q_j(z),\,q_{j+1}(z)\in I_0
 \quad\text{for some }j\in\{m,\ldots,m+K-2\}.
\]
Applying Proposition~\ref{prop:spectral-flow}
with $K-1$ in place of $K$, we obtain
$\mathrm d\nu_\Omega(s)\le d^{-1}\,\mathrm ds$,
where
\[
 d=\frac{a}{(2K-1)U^{2K}}.
\]
Proposition~\ref{prop:positivity} now gives
$L_\Omega(E)>0$ for every $E\in\mathbb R$.
\end{proof}

\begin{lem}\label{lem:pointwise-growth}
For every fixed $(\alpha,E)\in\mathbb T\times\mathcal E$,
one has $A_n(\alpha,E)\to\infty$ as $n\to\infty$.
\end{lem}

\begin{proof}
Let $\Omega$, $\beta$, $K$ and $\mu_\Omega$ be as in
Lemma~\ref{lem:inv-returns}. As in the proof of
Lemma~\ref{lem:det-lower}, the Cauchy--Binet formula gives
\[
 \det Q_n
 =\sum_{0\le i<j<n}W_iW_j
 \left|\det\begin{pmatrix}h_i\\ h_j\end{pmatrix}\right|^2
 =\sum_{0\le i<j<n}W_iW_j|D_{(i,j)}(E)|^2
 =G_n^2.
\]
For $n\ge 2K$ and $z\in\Omega$, choose $j_1,j_2$ such that
\[
 1\le j_1\le K-1,\qquad n-K+1\le j_2\le n-1,\qquad
 W_{j_i-1}=W_{j_i}=1\quad(i=1,2).
\]
Since $\mathcal T_j=\bigl(\begin{smallmatrix}h_j\\ h_{j-1}
\end{smallmatrix}\bigr)$ for $j\ge1$, the two disjoint pairs give
\[
 Q_n\ge \mathcal T_{j_1}^T\mathcal T_{j_1}
       +\mathcal T_{j_2}^T\mathcal T_{j_2}.
\]
By $\|(\mathcal{A}_j^{0,0})^{\pm1}\|\le U$,
\[
 \|\mathcal T_{j_1}^{-1}\|\le U^{j_1}\le U^{K-1},
 \qquad
 \|\mathcal T_n\mathcal T_{j_2}^{-1}\|
 \le U^{n-j_2}\le U^{K-1}.
\]
Hence $Q_n\ge U^{-2(K-1)}(I_2+\mathcal T_n^T\mathcal T_n)$ and
\[
 G_n\ge U^{-2(K-1)}
 \sqrt{\det(I_2+\mathcal T_n^T\mathcal T_n)}
 \ge U^{-2(K-1)}\|\mathcal T_n\|.
\]

Since $\mathcal T_n=A_E^{(n)}(z)$ and $\mu_\Omega$ is
$T_\alpha$-invariant, Jensen's inequality and subadditivity give
\begin{align*}
 nA_n(\alpha,E)
 &\ge \beta\int_\Omega G_n\,\mathrm d\mu_\Omega\\
 &\ge \beta U^{-2(K-1)}
 \exp\left(\int_\Omega\log\|\mathcal T_n\|\,
 \mathrm d\mu_\Omega\right)
 \ge \beta U^{-2(K-1)}e^{nL_\Omega(E)}.
\end{align*}
Since $L_\Omega(E)>0$ by Lemma~\ref{lem:inv-returns},
$A_n(\alpha,E)\to\infty$ as $n\to\infty$.
\end{proof}

We use continuity of $A_n$ and superadditivity of $nA_n$
to make this divergence uniform.
\begin{lem}\label{lem:cont-superadd}
Each $A_n$ ($n\ge 2$) is continuous on $\mathbb T\times\mathcal E$, so the infimum $A_n^*$ in \eqref{eq:An-def} is attained. Moreover, for all $n,m\ge 1$,
\begin{equation}\label{eq:superadd}
(n+m)A_{n+m}(\alpha,E)\ge nA_n(\alpha,E)+mA_m(\alpha,E),
\end{equation}
and $0\le G_n(z;\alpha,E)\le nU^n$, $0\le A_n(\alpha,E)\le U^n$.
\end{lem}

The proof is given in Appendix~\ref{app:det}.

Moreover, the infimum of $A_n$ has uniform growth.
\begin{prop}\label{prop:uniform-growth}
One has $A_n^*\to\infty$ as $n\to\infty$.
\end{prop}

\begin{proof}
Suppose otherwise. By Lemma~\ref{lem:cont-superadd} and
compactness, there exist $R>0$, $N_k\to\infty$ and
$(\alpha_k,E_k)\to(\alpha,E)$ in $\mathbb T\times\mathcal E$
such that
\[
 A_{N_k}(\alpha_k,E_k)=A_{N_k}^*\le R.
\]
Fix $n\ge2$. For $N_k\ge n$, repeated use of
\eqref{eq:superadd} and $A_j\ge0$ gives
\[
 R\ge A_{N_k}(\alpha_k,E_k)
 \ge \frac{n\lfloor N_k/n\rfloor}{N_k}\,
 A_n(\alpha_k,E_k)
 \longrightarrow A_n(\alpha,E)
 \qquad(k\to\infty),
\]
where the limit follows from the continuity of $A_n$.
Thus $A_n(\alpha,E)\le R$ for all $n\ge2$,
contrary to Lemma~\ref{lem:pointwise-growth}.
\end{proof}
\subsection{A positive series and finite-grid approximation}\label{sec:positive-series}

Set $L_{\mathcal E}=J_f+4t=|\mathcal E|$. For each $n\ge 2$, define
\[
d_n=1+n+n^2,\qquad H_n=U^n\biggl(\frac{n(L_{\mathcal E}+Md_n)}{t}+6nd_n\biggr),\qquad P=\lceil n(1+H_n)\rceil.
\]
For $E_r=f(0)-2t+L_{\mathcal E}r/P$ ($0\le r\le P$), define the finite-grid approximation
\[
\widehat A_n=\min_{\substack{0\le k<P\\ 0\le r\le P}}\frac{1}{nP^2}\sum_{p,q=0}^{P-1}G_n\bigl((p/P,q/P);\,k/P,\,E_r\bigr).
\]
Then we can control the error between $\widehat A_n$ and $A_n^*.$
\begin{lem}\label{lem:grid-approx}
For every $n\ge 2$,
\begin{equation}\label{eq:grid-approx}
|\widehat A_n-A_n^*|\le\frac{1}{n}.
\end{equation}
\end{lem}

The proof is given in Appendix~\ref{app:det}.

Now we are in position to prove the lower bound of $L_\alpha(E)$.
\begin{prop}\label{prop:positive-series}
Let $c_{\mathrm{all}}=c_{\mathrm{all}}(f,t;I_0,a)$ be defined by \eqref{eq:call-def}. Then
\[
0<2c_{\mathrm{all}}\le\inf_{\alpha\in\mathbb T,\,E\in\mathcal E}L_\alpha(E),
\]
and the partial sum $c_{\mathrm{all}}^{(N)}=\sum_{n=2}^{N}2^{-n}[A_n^*-4\pi t/a]_+/(2nU^n)$ satisfies
\begin{equation}\label{eq:tail-bound}
0\le c_{\mathrm{all}}-c_{\mathrm{all}}^{(N)}\le\frac{2^{-N}}{2(N+1)},\qquad N\ge 2.
\end{equation}
Replacing $A_n^*$ by $\widehat A_n-1/n$ in \eqref{eq:call-def} defines a series $c_{\mathrm{grid}}$ satisfying $0<c_{\mathrm{grid}}\le c_{\mathrm{all}}$ with the same tail bound \eqref{eq:tail-bound}. Its partial sums use finitely many evaluations of $f$ and are strictly positive for all sufficiently large $N$.
\end{prop}

\begin{proof}
Choose $\eta=t/(nU^n)$ in \eqref{eq:phi-Gn}. By Lemma~\ref{lem:cont-superadd}, $0\le(\eta/t)G_n\le 1$. Using $\arsinh s\ge s/2$ for $s\in[0,1]$ yields
\[
L_\alpha(E)\ge\frac{A_n(\alpha,E)-4\pi t/a}{2nU^n}\ge\frac{A_n^*-4\pi t/a}{2nU^n}.
\]
Since $L_\alpha(E)\ge 0$ by Proposition~\ref{prop:conjugacy} and $A_n^*\le U^n$ by Lemma~\ref{lem:cont-superadd}, the terms $b_n=[A_n^*-4\pi t/a]_+/(2nU^n)$ satisfy
\[
0\le b_n\le\min\biggl\{L_\alpha(E),\,\frac{1}{2n}\biggr\},\qquad \alpha\in\mathbb T,\quad E\in\mathcal E.
\]
Since $\sum_{n=2}^{\infty}2^{-n}=1/2$ and Proposition~\ref{prop:uniform-growth} implies $b_n>0$ for all sufficiently large $n$, we obtain $$0<c_{\mathrm{all}}\le\frac{1}{2}\inf_{\alpha\in\mathbb T,\,E\in\mathcal E}L_\alpha(E).$$ Furthermore,
\[
\sum_{n>N}2^{-n}b_n\le\frac{1}{2(N+1)}\sum_{n>N}2^{-n}=\frac{2^{-N}}{2(N+1)},
\]
which proves \eqref{eq:tail-bound}. By \eqref{eq:grid-approx}, $A_n^*-2/n\le\widehat A_n-1/n\le A_n^*$, so the same argument establishes all assertions for $c_{\mathrm{grid}}$.
\end{proof}

\begin{proof}[Proof of Theorem~\ref{thm:lower-bounds}]
The positivity of $c_{\mathrm{all}}$, the uniform bound $2c_{\mathrm{all}}\le\inf_{\alpha\in\mathbb T,\,E\in\mathcal E}L_\alpha(E)$, the tail bound \eqref{eq:tail-bound} and the properties of $c_{\mathrm{grid}}$ follow from Proposition~\ref{prop:positive-series}. The elementary bounds \eqref{eq:arcosh-bound} and $L_\alpha(E)\ge\log(a_0/(2et))$ are established by \eqref{eq:elem-arcosh} and \eqref{eq:elem-global-slope}.
\end{proof}

\section{General monotone Lipschitz potentials}\label{sec:general-monotone}
In this section, we assume only \eqref{eq:lip}, \eqref{eq:jump} and prove Theorem~\ref{thm:general-monotone}.

Let $g=f'$ at points of differentiability in $(0,1)$ and set $g=0$
elsewhere on $\mathbb T$. Then $0\le g\le M$ and
$\int_{\mathbb T}g(x)\,\mathrm dx=J_f>0$.
Thus $g$ is bounded below by a positive constant on a set of
positive measure, which need not contain an interval.

We use pairs of consecutive visits to such a set twice. For irrational
$\alpha$, they allow us to deduce $\nu_\alpha\ll\mathrm dE$ from
spectral averaging with weight $g$.  For localization, we use the fact that a nonzero polynomially bounded solution cannot vanish at both sites.
When $L_\alpha(E)>0$, we find a Dirichlet eigenvalue near
$E$ whose normalized eigenvector has sufficient mass at one
of these sites to exclude double resonances.
Write $P_z(S)=\mathbf 1_S(H_z)$ and $J_E(r)=[E-r,E+r]$ for $r>0$.

\subsection{Weighted spectral averaging and positivity}\label{sec:weighted-avg}
\begin{lem}\label{lem:weighted-avg}
For every $\alpha\in\mathbb T$ and every Borel set
$S\subset\mathbb R$,
\begin{equation}\label{eq:weighted-avg}
 \int_{\mathbb T^2}g(x)
 \langle\delta_0,P_z(S)\delta_0\rangle\,\mathrm dz
 \le |S|.
\end{equation}
If $\alpha$ is irrational, then $\nu_\alpha\ll\mathrm dE$ and
$L_\alpha(E)>0$ for both Lebesgue-almost every and
$\nu_\alpha$-almost every $E\in\mathbb R$.
\end{lem}

\begin{proof}
Fix $y\in\mathbb T$ and let $\Lambda\subset\mathbb Z$ be an
interval of length $m$. Denote the eigenvalues and normalized
eigenvectors of $H_\Lambda(x,y)$ by $e_j(x)$ and $\varphi_j(\cdot;x)$,
respectively. We use the cut set $\mathcal C_\Lambda(y)$, cut multiplicities $r_*$ and counting function $N_s$ from the proof of Proposition~\ref{prop:spectral-flow}. On each continuity interval, the Hellmann--Feynman
formula gives
\[
 e_j'(x)=\sum_{n\in\Lambda}
 g(q_n(z))|\varphi_j(n;x)|^2
\]
for almost every $x$. Thus, for every nonnegative
$h\in C_c(\mathbb R)$,
\begin{equation*}
 \sum_{n\in\Lambda}g(q_n(z))
 \langle\delta_n,h(H_\Lambda(z))\delta_n\rangle
 =\sum_{j=1}^m h(e_j(x))e_j'(x)=-\frac{\mathrm d}{\mathrm dx}
 \int_{\mathbb R}h(s)N_s(H_\Lambda(x,y))\,\mathrm ds,
\end{equation*}
where the last equality follows from
\[
 \int_{\mathbb R}h(s)N_s(H_\Lambda(x,y))\,\mathrm ds
 =\sum_{j=1}^m\int_{e_j(x)}^\infty h(s)\,\mathrm ds.
\]

At each cut $x_*\in\mathcal C_\Lambda(y)$,
\eqref{eq:interlacing} gives
\[
 0\le N_s(H_\Lambda(x_*+,y))
      -N_s(H_\Lambda(x_*-,y))\le r_*.
\]
By periodicity and $\sum_{x_*}r_*=m$, we obtain
\begin{equation*}
 \frac1m\int_{\mathbb T}\sum_{n\in\Lambda}
 g(q_n(z))
 \langle\delta_n,h(H_\Lambda(z))\delta_n\rangle\,\mathrm dx \le\frac1m\sum_{x_*\in\mathcal C_\Lambda(y)}
 r_*\int_{\mathbb R}h(s)\,\mathrm ds
 =\int_{\mathbb R}h(s)\,\mathrm ds.
\end{equation*}

For a polynomial $p$ of degree $k$, the finite-volume restriction
affects at most $2k$ boundary sites. By covariance and Haar
invariance,
\begin{align*}
 \int_{\mathbb T^2}g(q_n(z))
 \langle\delta_n,p(H_z)\delta_n\rangle\,\mathrm dz
=\int_{\mathbb T^2}g(x)
 \langle\delta_0,p(H_z)\delta_0\rangle\,\mathrm dz.
\end{align*}
Since $0\le g\le M$, it follows that
\begin{align*}
 \left|\frac1m\int_{\mathbb T^2}\sum_{n\in\Lambda}
 g(q_n(z))
 \langle\delta_n,p(H_\Lambda(z))\delta_n\rangle\,\mathrm dz
 \right.
 \left.
 -\int_{\mathbb T^2}g(x)
 \langle\delta_0,p(H_z)\delta_0\rangle\,\mathrm dz\right|
 \le\frac{4Mk}{m}\sup_{s\in\mathcal E}|p(s)|.
\end{align*}
By polynomial approximation on $\mathcal E$, integrating the
finite-volume estimate in $y$ and letting $m\to\infty$ yields
\[
 \int_{\mathbb T^2}g(x)
 \langle\delta_0,h(H_z)\delta_0\rangle\,\mathrm dz
 \le\int_{\mathbb R}h(s)\,\mathrm ds.
\]
By regularity of Borel measures, this proves
\eqref{eq:weighted-avg}.

Suppose now that $\alpha$ is irrational and $|S|=0$.
By \eqref{eq:weighted-avg} and covariance, for every
$n\in\mathbb Z$,
\[
 \int_{\mathbb T^2}g(q_n(z))
 \|P_z(S)\delta_n\|_2^2\,\mathrm dz=0.
\]
Hence, for almost every $z$ and all $n\in\mathbb Z$,
\[
 g(q_n(z))>0
 \quad\Longrightarrow\quad
 P_z(S)\delta_n=0.
\]
Since $\int_{\mathbb T}g\,\mathrm dx=J_f>0$, the set
$A_0=\{g>0\}$ has positive measure.  By Lemma~\ref{lem:two-phases},
\[
 \bigl|\{z:q_0(z),q_1(z)\in A_0\}\bigr|=|A_0|^2>0.
\]
Ergodicity of $T_\alpha$ therefore implies that, for almost every
$z$, there exists $n\in\mathbb Z$ such that
\[
 P_z(S)\delta_n=P_z(S)\delta_{n+1}=0.
\]
Since $P_z(S)$ commutes with $H_z$,
\[
 tP_z(S)\delta_{n-1}
 =P_z(S)H_z\delta_n
 =H_zP_z(S)\delta_n=0.
\]
Iterating in both directions gives $P_z(S)\delta_j=0$ for every
$j\in\mathbb Z$. Thus $P_z(S)=0$ almost everywhere, and
\[
 \nu_\alpha(S)
 =\int_{\mathbb T^2}
 \langle\delta_0,P_z(S)\delta_0\rangle\,\mathrm dz=0.
\]
This proves $\nu_\alpha\ll\mathrm dE$.

Finally, by the Lebesgue differentiation theorem,
\[
 \lim_{r\downarrow0}\frac{\nu_\alpha(J_E(r))}{2r}
 =\frac{\mathrm d\nu_\alpha}{\mathrm dE}(E)<\infty
\]
for Lebesgue-almost every $E$. Since $\nu_\alpha$ is a
probability measure, it follows that
\[
 D_E=\sup_{r>0}\frac{\nu_\alpha(J_E(r))}{2r}<\infty
\]
for almost every $E$. Proposition~\ref{prop:positivity} gives
$L_\alpha(E)>0$ for Lebesgue-almost every $E$, and absolute
continuity gives the same conclusion for $\nu_\alpha$-almost
every $E$.
\end{proof}

\begin{lem}[Absence of absolutely continuous spectrum]\label{lem:no-ac}
If $\alpha\in\mathbb T$ is irrational, then $H_z$ in \eqref{eq:stationary-family} has trivial absolutely continuous subspace for every $z\in\mathbb T^2$.
\end{lem}

The proof of this lemma is based on Remling's theorem \cite[Theorem~1.4]{Rem11} and the Kato--Rosenblum theorem \cite{Kat57,Ros57}, and is given in Appendix~\ref{app:spectral}.

\subsection{Finite-volume Green's function estimates}
\label{sec:gen-fv}

For $m\ge1$, set $\Lambda_m=[0,m-1]\cap\mathbb Z$ and
\[
 \mu_{m,z}(S)=\frac1m\Tr\mathbf 1_S(H_{\Lambda_m}(z)),
 \qquad S\subset\mathbb R\ \text{Borel}.
\]
By covariance, the corresponding measure for $j+\Lambda_m$
is $\mu_{m,T_\alpha^jz}$.

With $F_m$ as in Section~\ref{sec:counting-greens}, we have
\[
 \mu_{m,z}(J_E(r))
 =F_m(E+r;z)-\lim_{\varepsilon\downarrow0}
 F_m(E-r-\varepsilon;z).
\]
Under \eqref{eq:diophantine-tau}, we apply
\eqref{eq:counting-comp} at both endpoints of $J_E(r)$.
Keeping the energy shifts gives \eqref{eq:gen-counting}
without a uniform bound on the density of $\nu_\alpha$.
For any fixed $B_0>0$, this estimate controls the contribution
of eigenvalues near $E$ to the logarithmic integral truncated
at $\eta=N^{-B_0}$. 

Next, we use the Green's function estimate at $E+i\eta$ to find
an eigenvalue near $E$ on the central interval and the estimate
at $E$ to prove decay on distant intervals.
\begin{lem}\label{lem:gen-det-greens}
Assume \eqref{eq:diophantine-tau} and set $b_\tau=(48\tau+48)^{-1}$.
There exists a constant $\mathrm C_{\mathrm{cnt}}=\mathrm C_{\mathrm{cnt}}(M,\gamma,\tau)\ge1$
such that, with $d_m=\mathrm C_{\mathrm{cnt}}m^{-b_\tau}$,
\begin{equation}\label{eq:gen-counting}
 \mu_{m,z}(J_E(r))\le\nu_\alpha(J_E(r+d_m))+d_m
\end{equation}
for all $m\ge1$, $z\in\mathbb T^2$, $E\in\mathbb R$ and $r>0$.

Fix $E\in\mathbb R$, $B_0>0$ and $R_0\ge0$. Set $\eta=N^{-B_0}$.
For $|m-N|\le R_0$ or $m=2N+1$,
\begin{align*}
 \int_{\mathcal E}\log\max\{|E-s|,\eta\}\,\mathrm d\mu_{m,z}(s)-\log t
 &=L_\alpha(E)+o(1),\\
 \frac1m\log|p_{\Lambda_m}(E+i\eta)|
 &=L_\alpha(E)+o(1).
\end{align*}
For $B=[k-N,k+N]\cap\mathbb Z$,
\begin{equation}\label{eq:gen-greens}
 t\max_{\substack{|j|\le R_0\\ \sigma=\pm1}}
 |G_B(k+j,k+\sigma N;E+i\eta)|
 \le \exp\bigl(-NL_\alpha(E)+o(N)\bigr).
\end{equation}
The same bound holds at $E$ if $\dist(E,\sigma(H_B(z)))\ge\eta$.
For fixed $f,t,\alpha,\gamma,\tau,E,B_0,R_0$, all error terms
are uniform in the phase and the interval location as $N\to\infty$.
\end{lem}

The proof is given in Appendix~\ref{app:dynamics}.

\subsection{Eigenvalue separation and proof of Theorem~\ref{thm:general-monotone}}\label{sec:gen-sep}

Fix $a>0$ such that $A=\{x\in\mathbb T:g(x)\ge a\}$ has positive measure $|A|>0$. In the two families below, $\omega$ denotes the parameter pair
and $q_n$ is taken modulo $1$.
\begin{center}
\begin{tabular}{ccc}
\hline
$\omega$ & $q_n$ & $\mathrm d\omega$ \\
\hline
$(\theta,\alpha)\in\mathbb T^2$ & $\theta+n^2\alpha$ & $\mathrm d\theta\,\mathrm d\alpha$ \\
$(x,y)\in\mathbb T^2$ & $x+ny+n^2\alpha$ & $\mathrm d x\,\mathrm d y$ \\
\hline
\end{tabular}
\end{center}
In the second family, $\alpha$ is fixed and irrational.

\begin{lem}\label{lem:gen-visits}
In each parameter family, almost every parameter satisfies
\[
\lim_{L\to\infty}\frac{1}{L}\sum_{n=0}^{L-1}\mathbf 1_A(q_n)\mathbf 1_A(q_{n+1})=|A|^2.
\]
\end{lem}

The proof is given in Appendix~\ref{app:dynamics}.

To separate the relevant eigenvalues, we vary the parameters
so that the phases on the central and distant intervals move
in opposite directions.
\begin{lem}\label{lem:gen-sep}
Fix $n_0\in\mathbb Z$ and integers $s\ge 1$, $p>5+2s$. For $m\in\mathbb Z$ with $|m|\ge5$, set $N=\lfloor|m|/5\rfloor$, $C=[-N,N]\cap\mathbb Z$, $F=m+C$ and $\rho=N^{-p}$. Write $e_i(B)$ for the $i$th Dirichlet eigenvalue on $B$ in increasing order. In either parameter family, for almost every parameter and all sufficiently large $|m|$, no eigenvalue pair $e_i(C),e_j(F)$ with normalized central eigenvector $\varphi_i$ satisfies simultaneously
\[
q_{n_0}\in A,\qquad |\varphi_i(n_0)|\ge N^{-s},\qquad |e_j(F)-e_i(C)|<3\rho.
\]
The full-measure set can be chosen simultaneously for all $n_0\in\mathbb Z$ and integers $s\ge 1$, $p>5+2s$.
\end{lem}

\begin{proof}[Proof of Lemma~\ref{lem:gen-sep}]
For $|m|$ large enough that $n_0\in C$, let $\mathcal R_m$
be the set of parameters $\omega$ for which some pair $(i,j)$
satisfies the three conditions above.
Put $\varepsilon=\sgn m$.
We use the following changes of variables
(see \cite{SW26} for the first).
Write $b_n=\partial_v q_n$ at fixed $h$ and
$D=\min_{n\in C}(-b_n)$.
Since $4N\le\varepsilon n\le6N+4$ on $F$,
\[
\begin{array}{c|c|c|c|c}
 \text{family} & (h,v) & b_n & D & b_n\ (n\in F)
 \\ \hline
 1 & (\theta+4N^2\alpha,\alpha)
 & n^2-4N^2 & 3N^2 & \ge12N^2 \\
 2 & (x+2\varepsilon Ny,\varepsilon y)
 & \varepsilon n-2N & N & \ge2N
\end{array}
\]
The determinants are $1$ and $\varepsilon$, respectively, so
$\mathrm d\omega=\mathrm dh\,\mathrm dv$.
For fixed $h$, each $q_n$ with $n\in C\cup F$ has $|b_n|$ zeros
in $[0,1)$. These zeros divide $(0,1)$ into at most
$1+\sum_{n\in C\cup F}|b_n|\le\mathrm C ND$ open intervals.

On each such interval $J$, the Dirichlet eigenvalues are simple
and Lipschitz in $v$. Let $\psi_j$ be a normalized eigenvector
for $e_j(F)$ and set $d_{ij}=e_j(F)-e_i(C)$.
Since $b_n\ne0$ on $C\cup F$, the Hellmann--Feynman formula gives
for almost every $v\in J$
\[
 d_{ij}'(v)
 =\sum_{n\in F}b_n g(q_n)|\psi_j(n)|^2
 -\sum_{n\in C}b_n g(q_n)|\varphi_i(n)|^2
 \ge Dg(q_{n_0})|\varphi_i(n_0)|^2\ge0.
\]
For $V_i=\{v\in J:q_{n_0}\in A,\ |\varphi_i(n_0)|\ge N^{-s}\}$,
monotonicity and absolute continuity of $d_{ij}$ give
\[
 aDN^{-2s}\bigl|V_i\cap\{|d_{ij}|<3\rho\}\bigr|
 \le\int_{J\cap\{|d_{ij}|<3\rho\}}d_{ij}'(v)\,\mathrm dv
 \le6\rho.
\]
Summing over $i,j$ and $J$, then integrating in $h$, gives
\[
 |\mathcal R_m|
 \le (2N+1)^2\,\mathrm C ND\,\frac{6\rho N^{2s}}{aD}
 \le\frac{\mathrm C}{a}N^{3+2s-p}.
\]
Since $p>5+2s$, $\sum_m|\mathcal R_m|<\infty$.
The Borel--Cantelli lemma and a countable intersection over
$(n_0,s,p)$ complete the proof.
\end{proof}
To apply Lemma~\ref{lem:gen-sep}, we need an eigenvalue near $E$
whose normalized eigenvector satisfies the lower bound at $n_0$.

\begin{lem}[Finite-volume approximation of a solution]\label{lem:fv-approx}
Assume \eqref{eq:diophantine-tau}. Fix $E\in\mathbb R$, $n_0\in\mathbb Z$ and $r\ge0$. Let $H_z u=Eu$ with $u(n_0)\ne 0$, $L_\alpha(E)>0$ and $|u(n)|\le\mathrm C_u(1+|n|)^r$. Choose integers $s>r+1$, $p>5+2s$ and $B_0>p+s+2$ and set $\rho=N^{-p}$, $\eta=N^{-B_0}$. For every sufficiently large $N$, the matrix $H_C(z)$ on $C=[-N,N]\cap\mathbb Z$ has a normalized eigenpair $(e_i,\varphi_i)$ satisfying $|E-e_i|\le\rho$ and $|\varphi_i(n_0)|\ge N^{-s}$.
\end{lem}

The proof is given in Appendix~\ref{app:spectral}.

Now we are in position to prove Theorem ~\ref{thm:general-monotone}.
\begin{proof}[Proof of Theorem~\ref{thm:general-monotone}]
Assertion (i) follows directly from Lemmas~\ref{lem:weighted-avg} and \ref{lem:no-ac}.

For (ii), intersect the full-measure sets of Lemmas~\ref{lem:gen-visits} and \ref{lem:gen-sep} (first family) with the full-measure set of frequencies $\alpha$ satisfying \eqref{eq:diophantine-tau} with $\tau=2$. This set is independent of $E$ and $u$. Fix a parameter $(\theta,\alpha)$ in this intersection and set $z=(\theta,0)$. Fix an energy $E\in\mathcal E$ with $L=L_\alpha(E)>0$ and a nonzero polynomially bounded solution $u$ of $H_{\alpha,\theta}u=Eu$. Because two consecutive zeros of $u$ force $u\equiv 0$, Lemma~\ref{lem:gen-visits} supplies a site $n_0\in\mathbb Z$ with $q_{n_0}\in A$ and $u(n_0)\ne 0$. Choose a growth exponent $r$ for $u$ and integers $s,p,B_0$ as in Lemma~\ref{lem:fv-approx}. For all sufficiently large $|m|$ with $N=\lfloor|m|/5\rfloor$, $\rho=N^{-p}$, $\eta=N^{-B_0}$ and $F=[m-N,m+N]\cap\mathbb Z$, Lemmas~\ref{lem:fv-approx} and \ref{lem:gen-sep} imply $\dist(E,\sigma(H_F(z)))\ge 2\rho>\eta$. Applying the real-energy version of \eqref{eq:gen-greens} together with \eqref{eq:poisson} on $F$ yields
\[
|u(m)|\le e^{-NL+o(N)}\bigl(|u(m-N-1)|+|u(m+N+1)|\bigr)\le e^{-L|m|/5+o(|m|)}.
\]
Since $\{E\in\mathbb R:L_\alpha(E)>0\}$ is a Borel set (by monotone regularization of the logarithm), Lemma~\ref{lem:shnol} proves (ii).

For (iii), fix $\alpha$ satisfying \eqref{eq:diophantine-tau} and apply the same argument to the second parameter family, obtaining pure point spectrum with exponentially decaying eigenfunctions on $\{E\in\mathbb R:L_\alpha(E)>0\}$ for Haar-almost every $z\in\mathbb T^2$. For $Z_\alpha=\{E\in\mathbb R:L_\alpha(E)=0\}$, Lemma~\ref{lem:weighted-avg} and covariance give
\[
\int_{\mathbb T^2}\|\mathbf 1_{Z_\alpha}(H_z)\delta_j\|_2^2\,\mathrm d z=\nu_\alpha(Z_\alpha)=0,\qquad j\in\mathbb Z.
\]
Taking the countable intersection over $j\in\mathbb Z$ shows that $\mathbf 1_{Z_\alpha}(H_z)=0$ for Haar-almost every $z\in\mathbb T^2$. Since $L_\alpha\ge 0$ by Proposition~\ref{prop:conjugacy}, this proves (iii).

This completes the proof.
\end{proof}


\appendix

\section{Dynamics and finite-volume estimates}\label{app:dynamics}

\begin{proof}[Proof of Lemma~\ref{lem:two-phases}]
By \eqref{eq:phase-seq},
\[
 \begin{pmatrix}q_j(z)\\ q_k(z)\end{pmatrix}
 =
 \begin{pmatrix}1&j\\1&k\end{pmatrix}
 \begin{pmatrix}x\\y\end{pmatrix}
 +\alpha\begin{pmatrix}j^2\\k^2\end{pmatrix}
 \pmod{\mathbb Z^2}.
\]
The integer matrix has determinant $k-j\ne0$, so it induces a
surjective endomorphism of $\mathbb T^2$. Its pushforward of normalized
Haar measure is translation invariant and hence equals normalized Haar
measure. The translation by $\alpha(j^2,k^2)$ also preserves this
measure, so $(q_j(z),q_k(z))$ is Haar distributed on $\mathbb T^2$.
\end{proof}

\begin{proof}[Proof of Lemma~\ref{lem:fv-dos}]
Let $p$ be a polynomial of degree $h$. Since $H_z$ has nearest-neighbor
hopping, for every $n$ with $[n-h,n+h]\cap\mathbb Z\subset B_N$, we get
\[
 \langle\delta_n,p(H_{B_N}(z))\delta_n\rangle
 =\langle\delta_n,p(H_z)\delta_n\rangle.
\]
At most $2h$ sites of $B_N$ fail this condition. Since both spectra
lie in $\mathcal E$, the two diagonal entries differ at each such
site by at most $2\sup_{s\in\mathcal E}|p(s)|:=2\|p\|_\infty$.

By covariance, $T_\alpha$-invariance of $\mu$, and \eqref{eq:dos-mu}, we arrive at
\[
 \int_{\mathbb T^2}
 \langle\delta_n,p(H_z)\delta_n\rangle\,\mathrm{d}\mu(z)
 =
 \int_{\mathbb T^2}
 \langle\delta_0,p(H_{T_\alpha^n z})\delta_0\rangle\,\mathrm{d}\mu(z)
 =
 \int_{\mathcal E}p(s)\,\mathrm{d}\nu_\mu(s).
\]
Summing over $n\in B_N$ and dividing by $N$, we obtain
\[
 \left|\int_{\mathcal E}p\,\mathrm d\nu_{B_N,\mu}
       -\int_{\mathcal E}p\,\mathrm d\nu_\mu\right|
 \le \frac{4h}{N}\|p\|_\infty
 \longrightarrow 0
 \qquad (N\to\infty).
\]
For $g\in C(\mathcal E)$ and $\varepsilon>0$, choose a
polynomial $p$ such that $\|g-p\|_\infty<\varepsilon$.
Since both measures are probability measures on $\mathcal E$,
the preceding estimate gives
\[
 \limsup_{N\to\infty}
 \left|\int_{\mathcal E}g\,\mathrm d\nu_{B_N,\mu}
       -\int_{\mathcal E}g\,\mathrm d\nu_\mu\right|
 \le 2\|g-p\|_\infty<2\varepsilon.
\]
Letting $\varepsilon\downarrow0$ yields
$\nu_{B_N,\mu}\Longrightarrow\nu_\mu$ weakly.
\end{proof}

\begin{proof}[Proof of Lemma~\ref{lem:adjacent-returns}]
For $z=(x,y)$ and $(k,\ell)\in\mathbb Z^2\setminus\{(0,0)\}$,
set $\chi_{k,\ell}(z)=e^{2\pi i(kx+\ell y)}$.
By \eqref{eq:skew-shift},
\begin{equation}\label{eq:skew-character-average}
 \frac1N\sum_{n=0}^{N-1}\chi_{k,\ell}(T_\alpha^n z)
 =
 \frac{\chi_{k,\ell}(z)}{N}\sum_{n=0}^{N-1}
 \exp\!\left(2\pi i\bigl[k\alpha n^2+(ky+2\ell\alpha)n\bigr]\right).
\end{equation}
For $\alpha=\alpha_0$, the leading coefficient of the phase
polynomial is $k\alpha_0$ if $k\ne0$ and $2\ell\alpha_0$ if $k=0$.
In either case it is irrational. Hence, by Weyl's theorem,
\[
 \lim_{N\to\infty}\frac1N\sum_{n=0}^{N-1}
 \chi_{k,\ell}(T_{\alpha_0}^n z)=0
 \qquad (z\in\mathbb T^2).
\]
By Weyl's criterion, every forward orbit of $T_{\alpha_0}$
is equidistributed in $\mathbb T^2$.

Set $\rho=|I_0|/4$ and
\[
 I_*=\{s\in I_0:\dist_{\mathbb T}(s,I_0^c)>\rho\},
 \qquad
 \mathcal O=\{z\in\mathbb T^2:
 q_0^{\alpha_0}(z),\,q_1^{\alpha_0}(z)\in I_*\}.
\]
The set $\mathcal O$ is open and, by Lemma~\ref{lem:two-phases},
$|\mathcal O|=|I_*|^2>0$. Thus every forward orbit meets
$\mathcal O$. By compactness, there exists an integer
$K=K(\alpha_0,I_0)\ge2$ such that
\begin{equation}\label{eq:open-cover}
 \mathbb T^2=\bigcup_{j=0}^{K-1}T_{\alpha_0}^{-j}\mathcal O.
\end{equation}

Let $V=\{\alpha\in\mathbb T:
\|\alpha-\alpha_0\|_{\mathbb T}<\rho/K^2\}$.
For $\alpha\in V$, \eqref{eq:phase-seq} gives
\[
 \max_{0\le i\le K}
 \|q_i^\alpha(w)-q_i^{\alpha_0}(w)\|_{\mathbb T}
 \le K^2\|\alpha-\alpha_0\|_{\mathbb T}<\rho
 \qquad (w\in\mathbb T^2).
\]
Fix $z\in\mathbb T^2$ and $m\in\mathbb Z$.
Apply \eqref{eq:open-cover} to $w=T_\alpha^m z$ and choose
$0\le j<K$ such that $T_{\alpha_0}^j w\in\mathcal O$.
By \eqref{eq:phase-shift}, for $i=j,j+1$,
\[
 q_i^{\alpha_0}(w)\in I_*
 \quad\Longrightarrow\quad
 q_{m+i}^\alpha(z)=q_i^\alpha(w)\in I_0.
\]
Since $m\le m+j\le m+K-1$, the proof is complete.
\end{proof}

\begin{proof}[Proof of Lemma~\ref{lem:discrepancy}]
Set $Q=\lfloor N^{1/8}\rfloor$. For $0<|\ell|\le Q$, 
\eqref{eq:diophantine-2} and the geometric-series bound give
\[
 \left|\frac1N\sum_{n=0}^{N-1}\chi_{0,\ell}(T_\alpha^n z)\right|
 \le \frac{1}{2N\|2\ell\alpha\|_{\mathbb T}}
 \le \frac{2Q^2}{\gamma N}.
\]
For $0<|k|\le Q$ and $|\ell|\le Q$, the $r$-step difference
of the phase in \eqref{eq:skew-character-average} is linear
in $n$ with coefficient $2kr\alpha$. Applying the
Weyl--van der Corput inequality
\cite[Lemma~2.5]{GK91} with $H=Q$,
we obtain
\begin{align*}
 \left|\frac1N\sum_{n=0}^{N-1}
 \chi_{k,\ell}(T_\alpha^n z)\right|^2
 &\leq \frac{\mathrm C}{Q}
 +\frac{\mathrm C}{NQ}
 \sum_{r=1}^{Q}\frac{1}{\|2kr\alpha\|_{\mathbb T}}\\
 &\leq \frac{\mathrm C}{Q}
 +\frac{\mathrm C(\gamma)k^2}{NQ}
 \sum_{r=1}^{Q}r^2\\
 &\leq \frac{\mathrm C}{Q}
 +\frac{\mathrm C(\gamma)Q^4}{N}
 \leq \mathrm C(\gamma)N^{-1/8}.
\end{align*}
Thus  $\left|\frac1N\sum_{n=0}^{N-1}\chi_{k,\ell}(T_\alpha^n z)\right|\leq \mathrm C(\gamma) N^{-1/16}$ uniformly in $z$
and $0<\max\{|k|,|\ell|\}\le Q$.  The Erd\H{o}s--Tur\'an--Koksma inequality
\cite[Theorem~1.21]{DT97} yields 
\begin{align*}
 \sup_{z\in\mathbb T^2}\mathcal D_N(z)
 &\leq\frac{\mathrm C}{Q} +
\mathrm C(\gamma) N^{-1/16}\sum_{0<\max\{|k|,|\ell|\}\le Q}
 \frac{1}{\max\{1,|k|\}\max\{1,|\ell|\}}\\
 &\leq \mathrm C(\gamma) \left(N^{-1/8}+(1+\log N)^2N^{-1/16}\right)
 \le \mathrm C(\gamma) N^{-1/20}.
\end{align*}

\end{proof}

\begin{proof}[Proof of Lemma \ref{lem:counting-comp}.]
Fix $E\in\mathbb R$ and $z\in\mathbb T^2$. For each
$r\in\{0,\ldots,K-1\}$, take all blocks $[j,j+K-1]$ with
$0\le j\le N-K$ and $j= r\pmod K$. These blocks are disjoint
and leave fewer than $2K$ sites uncovered. To separate the blocks
from one another and from the remaining sites, we cut at most
$N/K+1$ bonds.

Cutting the bond between $n$ and $n+1$ sets the two hopping entries
$H_{n,n+1}=H_{n+1,n}=t$ to zero. The resulting perturbation has rank
two, so by \eqref{eq:interlacing} each cut changes the number of
eigenvalues at or below $E$ by at most two. The uncovered sites
contribute fewer than $2K$ eigenvalues. Hence
\[
\left|
F_N(E;z)
-\frac{K}{N}
 \sum_{\substack{0\le j\le N-K\\ j= r\pmod K}}
 F_K(E;T_\alpha^jz)
\right|
\le \frac{2(N/K+1)+2K}{N}
\le \mathrm C\left(\frac1K+\frac KN\right).
\]

Each starting index $0\le j\le N-K$ belongs to exactly one residue
class modulo $K$. Thus averaging the preceding estimate over
$r=0,\ldots,K-1$ gives the block sum
\[
 \frac{1}{K}\sum_{r=0}^{K-1}\frac KN
 \sum_{\substack{0\le j\le N-K\\ j= r\pmod K}}
 F_K(E;T_\alpha^jz)
 =\frac1N\sum_{j=0}^{N-K}F_K(E;T_\alpha^jz).
\]
Since $0\le F_K\le1$, extending the sum to $j=N-1$ adds at most
$(K-1)/N$. We therefore have
\begin{equation}\label{eq:tile-avg}
 \left|F_N(E;z)-\frac1N\sum_{j=0}^{N-1}F_K(E;T_\alpha^jz)\right|
 \le \mathrm C\left(\frac1K+\frac KN\right).
\end{equation}

On $[0,mK-1]$, the $m$ blocks starting at $0,K,\ldots,(m-1)K$
cover the entire interval. Cutting the $m-1$ bonds between them gives
\[
 \left|F_{mK}(E;z)
 -\frac1m\sum_{i=0}^{m-1}F_K(E;T_\alpha^{iK}z)\right|
 \le \frac{2(m-1)}{mK}.
\]
By Haar invariance, each term in the block average has the same
integral as $F_K(E;\cdot)$. Therefore
\[
 \left|\int_{\mathbb T^2}F_{mK}(E;z)\,\mathrm dz
       -\int_{\mathbb T^2}F_K(E;z)\,\mathrm dz\right|
 \le\frac2K.
\]
At every continuity point of $F$, Lemma~\ref{lem:fv-dos} gives
$\int_{\mathbb T^2}F_{mK}(E;z)\,\mathrm dz\to F(E)$ as $m\to\infty$.
Since both $F$ and the averaged counting function are right-continuous, we get
\begin{equation}\label{eq:F-FK}
 \left|F(E)-\int_{\mathbb T^2}F_K(E;z)\,\mathrm dz\right|
 \le\frac2K,\qquad E\in\mathbb R.
\end{equation}

Partition $\mathbb T^2$ into $P^2$ half-open squares of side $1/P$.
For $z=(x,y)$ and $z'=(x',y')$ in the same square, one has
\[
 |(x'-x)+j(y'-y)|\le\frac{1+j}{P}\le u,
 \qquad 0\le j<K.
\]
Let $\mathcal B_K(z):=\{0\le j<K:\|q_j(z)\|_{\mathbb T}\le u\}$.
For $j\notin \mathcal B_K(z)$, $q_j(z)$ and $q_j(z')$ stay in the same branch of $f$, so
the diagonal entry changes by at most $Mu$. The remaining diagonal
changes have rank at most $|\mathcal B_K(z)|$. By min--max principle and finite-rank interlacing, we have
\begin{equation}\label{eq:square-comp}
 F_K(E-Mu;z)-\frac{|\mathcal B_K(z)|}K
 \le F_K(E;z')
 \le F_K(E+Mu;z)+\frac{|\mathcal B_K(z)|}K.
\end{equation}
Each $q_j$ is Haar distributed, and $u<1/2$, so
\[
 \frac1K\int_{\mathbb T^2}|\mathcal B_K(z)|\,\mathrm{d}z
 =\frac1K\sum_{j=0}^{K-1}
   \bigl|\{z:\|q_j(z)\|_{\mathbb T}\le u\}\bigr|
 =2u.
\]

Let $F_K^-$ and $F_K^+$ denote the infimum and supremum of
$F_K(E;\cdot)$ on each square. Taking extrema over $z'$ in
\eqref{eq:square-comp} and integrating in $z$ yields
\begin{align*}
 \int_{\mathbb T^2}F_K^-\,\mathrm{d}z
 &\ge \int_{\mathbb T^2}F_K(E-Mu;z)\,\mathrm{d}z-2u,\\
 \int_{\mathbb T^2}F_K^+\,\mathrm{d}z
 &\le \int_{\mathbb T^2}F_K(E+Mu;z)\,\mathrm{d}z+2u.
\end{align*}
Since $F_K^\pm$ are constant on each square and take values in $[0,1]$,
the definition of $\mathcal D_N(z)$ gives
\[
 \left|\frac1N\sum_{j=0}^{N-1}F_K^\pm(T_\alpha^jz)
       -\int_{\mathbb T^2}F_K^\pm\,\mathrm{d}z\right|
 \le P^2\mathcal D_N(z).
\]
Using $F_K^-\le F_K(E;\cdot)\le F_K^+$ in \eqref{eq:tile-avg}
and applying \eqref{eq:F-FK} at $E\pm Mu$, we obtain
\[
 F(E-Mu)-b_N(z)\le F_N(E;z)\le F(E+Mu)+b_N(z),
\]
where the term $2/K$ is absorbed into the absolute constant
$\mathrm C$ in $b_N(z)$.
\end{proof}

\begin{proof}[Proof of Lemma~\ref{lem:det-bounds}]
Fix a finite interval $B$ of length $n$, and set
$z_B=T_\alpha^{\min B}z$. By covariance, $F_n(\cdot;z_B)$ is the
normalized counting function of $H_B(z)$. For $E\in\mathcal E$, let
\[
 g_{E,n}(s):=\log\max\{|E-s|,e^{-n^{1/240}}\}.
\]
Since $g_{E,n}$ is monotone on either side of $E$ and $\mathcal E$
is bounded, its total variation satisfies
\[
 \Var_{\mathcal E}(g_{E,n})\le \mathrm C(f,t)n^{1/240}.
\]
Both counting measures are supported on $\mathcal E$ and have total
mass one. Stieltjes integration by parts and \eqref{eq:counting-conv}
therefore give
\[
{\begin{aligned}
 &\left|\int_{\mathcal E}g_{E,n}(s)\,\mathrm dF_n(s;z_B)
       -\int_{\mathcal E}g_{E,n}(s)\,\mathrm d\nu_\alpha(s)\right|
 \\
 &\quad\le \Var_{\mathcal E}(g_{E,n})
      \sup_{s\in\mathbb R}|F_n(s;z_B)-F(s)|
 \le \mathrm C(f,t,d,\gamma) n^{-1/240}.
\end{aligned}}
\]
By \eqref{eq:dos-bound}, the truncation error satisfies
\[
 0\le
 \int_{\mathcal E}\bigl(g_{E,n}(s)-\log|E-s|\bigr)\,
       \mathrm d\nu_\alpha(s)
 \le \frac2d\int_0^{e^{-n^{1/240}}}
       \log\frac{e^{-n^{1/240}}}{r}\,\mathrm dr
 =\frac2d e^{-n^{1/240}}.
\]
Thus the continuous functions
$E\mapsto\int_{\mathcal E}g_{E,n}(s)\,\mathrm d\nu_\alpha(s)-\log t$
converge uniformly to $L_\alpha$ on $\mathcal E$, proving continuity.
Combining the two estimates yields
\[
 \left|\int_{\mathcal E}g_{E,n}(s)\,\mathrm dF_n(s;z_B)
       -\log t-L_\alpha(E)\right|
 \le \mathrm C(f,t,d,\gamma) n^{-1/240}.
\]
By \eqref{eq:norm-det},
\[
 \frac1n\log|p_B(E)|
 =\int_{\mathcal E}\log|E-s|\,\mathrm dF_n(s;z_B)-\log t
 \le\int_{\mathcal E}g_{E,n}(s)\,\mathrm dF_n(s;z_B)-\log t.
\]
which gives \eqref{eq:det-upper}.

If $\dist(E,\sigma(H_B(z)))\ge e^{-n^{1/240}}$, then
$g_{E,n}(s)=\log|E-s|$ at every eigenvalue of $H_B(z)$.
The last inequality is then an equality, and the absolute error bound
gives \eqref{eq:det-two-sided}.
\end{proof}

\begin{proof}[Proof of Lemma~\ref{lem:gen-det-greens}]
\emph{Eigenvalue counts.}
Set $u_\tau=24b_\tau=(2\tau+2)^{-1}$ and $Q=\lfloor m^{u_\tau}\rfloor$.
Let $S_{k,\ell}$ be the average in \eqref{eq:skew-character-average}
with $N=m$. Repeating the proof of Lemma~\ref{lem:discrepancy}
with \eqref{eq:diophantine-tau}, we obtain for $0<\max\{|k|,|\ell|\}\le Q$
\[
 |S_{0,\ell}|\le\mathrm C(\gamma,\tau)Q^\tau/m,\qquad
 |S_{k,\ell}|^2\le\mathrm C(\gamma,\tau)(Q^{-1}+Q^{2\tau}/m)
 \quad(k\ne0).
\]
The Erd\H{o}s--Tur\'an--Koksma inequality gives
\[
 \sup_z\mathcal D_m(z)
 \le\mathrm C(\gamma,\tau)
 \bigl(Q^{-1}+(1+\log Q)^2m^{-u_\tau/2}\bigr)
 \le\mathrm C(\gamma,\tau)m^{-8b_\tau}.
\]
In \eqref{eq:counting-comp} take $N=m$, $K=\lfloor m^{b_\tau}\rfloor$
and $P=\lfloor m^{2b_\tau}\rfloor$. Then $u=(K+1)/P<1/2$ for large $m$
and $Mu+2\sup_z b_m(z)=O_{M,\gamma,\tau}(m^{-b_\tau})$.
Using the upper bound at $E+r$ and the lower bound at $(E-r)^-$ gives
\[
 \mu_{m,z}(J_E(r))\le \nu_\alpha(J_E(r+Mu))+2b_m(z).
\]
This proves \eqref{eq:gen-counting} upon increasing
$\mathrm C_{\mathrm{cnt}}$ for bounded $m$.
By Lemma~\ref{lem:weighted-avg}, $F$ is uniformly continuous.
Hence \eqref{eq:counting-comp} gives $\sup_{x,z}|F_m(x;z)-F(x)|\to0$.

\emph{Determinants.}
Write $L=L_\alpha(E)$, $\ell_r(s)=\log\max\{|E-s|,r\}$ and
$\omega_E(r)=\int_0^r\nu_\alpha(J_E(v))\,\mathrm dv/v$.
By \eqref{eq:thouless-mu}, $\log|E-\cdot|\in L^1(\nu_\alpha)$.
For $0<r<1$, Tonelli's theorem gives
\begin{equation}\label{eq:log-tail}
 |\log r|\,\nu_\alpha(J_E(r))+\omega_E(r)
 =\int_{J_E(r)}\log\frac1{|E-s|}\,\mathrm d\nu_\alpha(s)
 \longrightarrow0\qquad(r\downarrow0).
\end{equation}
For fixed $0<\delta<1/2$, $\ell_\delta\in C(\mathcal E)$.
Thus uniform weak convergence and \eqref{eq:thouless-mu} give
\[
 \int\ell_\delta\,\mathrm d\mu_{m,z}-\log t
 =\int\ell_\delta\,\mathrm d\nu_\alpha-\log t+o(1)
 =L+\omega_E(\delta)+o(1).
\]
For $\eta<\delta$, \eqref{eq:gen-counting} and
$r+d_m\le2\max\{r,d_m\}$ give
\[
\begin{aligned}
 0&\le\int(\ell_\delta-\ell_\eta)\,\mathrm d\mu_{m,z}
 =\int_\eta^\delta\frac{\mu_{m,z}(J_E(r))}{r}\,\mathrm dr\\
 &\le\int_\eta^\delta
 \frac{\nu_\alpha(J_E(r+d_m))+d_m}{r}\,\mathrm dr\\
 &\le\omega_E(2\delta)
 +\bigl(\nu_\alpha(J_E(2d_m))+d_m\bigr)\log(\delta/\eta)
 =\omega_E(2\delta)+o(1).
\end{aligned}
\]
Here we used \eqref{eq:log-tail} and
$\log(\delta/\eta)/|\log(2d_m)|\to B_0/b_\tau$.
Since $\ell_\eta(s)\le\log|E+i\eta-s|\le\ell_\delta(s)+\eta^2/(2\delta^2)$,
we obtain uniformly in $z$
\begin{align*}
 L-\omega_E(2\delta)-o(1)
 &\le\int\ell_\eta\,\mathrm d\mu_{m,z}-\log t
 \le\frac1m\log|p_{\Lambda_m}(E+i\eta)|\\
 &=\int\log|E+i\eta-s|\,\mathrm d\mu_{m,z}(s)-\log t
 \le L+\omega_E(\delta)+o(1).
\end{align*}
Letting $N\to\infty$ and then $\delta\downarrow0$ proves both limits.

\emph{Green's functions.}
For $|j|\le R_0$ and $\sigma=\pm1$, the numerator interval
$B_\sigma$ in \eqref{eq:cramer} has length $N+\sigma j$.
For $\zeta=E+i\eta$, covariance and the determinant estimate give
\[
 t|G_B(k+j,k+\sigma N;\zeta)|
 =\frac{|p_{B_\sigma}(\zeta)|}{|p_B(\zeta)|}
 \le\frac{e^{(N+\sigma j)L+o(N)}}{e^{(2N+1)L+o(N)}}
 =e^{-NL+o(N)}.
\]
If $\dist(E,\sigma(H_B(z)))\ge\eta$, truncation at $\eta$
leaves $|p_B(E)|$ unchanged and can only increase $|p_{B_\sigma}(E)|$.
The truncated logarithmic estimate thus gives the same bound at $E$.
\end{proof}

\begin{proof}[Proof of Lemma~\ref{lem:gen-visits}]
For a measurable set $B\subset\mathbb T$, write
\[
 S_L(B)=\frac1L\sum_{n=0}^{L-1}\mathbf 1_B(q_n),
 \qquad
 R_L(B)=\frac1L\sum_{n=0}^{L-1}
 \mathbf 1_B(q_n)\mathbf 1_B(q_{n+1}).
\]

Suppose first that $B$ is a finite union of arcs.
By \eqref{eq:phase-shift},
\[
 (q_n,q_{n+1})=(q_0^\alpha,q_1^\alpha)(T_\alpha^n z),
 \qquad
 z=(\theta,0)\ \text{or}\ (x,y),
\]
respectively. For irrational $\alpha$, every forward orbit of
$T_\alpha$ is equidistributed by the proof of
Lemma~\ref{lem:adjacent-returns}. Since $|\partial B|=0$,
Lemma~\ref{lem:two-phases} gives
\[
 \lim_{L\to\infty}R_L(B)
 =\int_{\mathbb T^2}
 \mathbf 1_B(q_0^\alpha(w))\mathbf 1_B(q_1^\alpha(w))\,\mathrm dw
 =|B|^2.
\]

For $0\le n<k$, the linear parts of
$\omega\mapsto(q_n,q_k)$ in the two families are
\[
 \begin{pmatrix}1&n^2\\1&k^2\end{pmatrix},
 \qquad
 \begin{pmatrix}1&n\\1&k\end{pmatrix},
\]
respectively. Both have nonzero determinant, so both maps
preserve Haar measure. Thus, for each fixed measurable $B$,
\[
 \int_{\mathbb T^2}\bigl(S_L(B)-|B|\bigr)^2\,\mathrm d\omega
 =\frac{|B|(1-|B|)}{L}.
\]
Summing over $L=h^2$ and applying Tonelli's theorem, we obtain
\[
 \sum_{h=1}^\infty\bigl(S_{h^2}(B)-|B|\bigr)^2<\infty
 \qquad\text{for almost every }\omega.
\]
For $h^2\le L<(h+1)^2$,
\[
 |S_L(B)-S_{h^2}(B)|
 \le\frac{L-h^2}{L}\le\frac{2h+1}{h^2}.
\]
Hence $S_L(B)\to|B|$ for almost every $\omega$.

Choose finite unions of arcs $A_j$ such that
$B_j=A\triangle A_j$ satisfies $|B_j|\to0$.
For almost every $\omega$, we have simultaneously for all $j$
\[
 R_L(A_j)\longrightarrow |A_j|^2,
 \qquad S_L(B_j)\longrightarrow |B_j|.
\]
Since
\[
 |R_L(A)-R_L(A_j)|
 \le\frac1L\sum_{n=0}^{L-1}
 \bigl(\mathbf 1_{B_j}(q_n)+\mathbf 1_{B_j}(q_{n+1})\bigr)
 \le 2S_L(B_j)+\frac1L,
\]
we obtain
\[
 \limsup_{L\to\infty}\bigl|R_L(A)-|A|^2\bigr|
 \le 2|B_j|+\bigl||A_j|^2-|A|^2\bigr|
 \le 4|B_j|\longrightarrow0
 \qquad (j\to\infty).\qedhere
\]
\end{proof}

\section{Riccati equations and matrix conjugacy}\label{app:riccati}

\begin{proof}[Proof of Lemma~\ref{lem:riccati}]
 Fix $\eta>0$ and set $\zeta=E+it\eta$. For $\Lambda_N=[-N,-1]\cap\mathbb Z$, put
\[
D_N(z)=t^{-N}\det(\zeta-H_{\Lambda_N}(z)),\qquad
r_{\eta,N}(z)=\frac{D_N(z)}{D_{N-1}(T^{-1}z)},\qquad D_0=1.
\]
Expanding at the right endpoint and using \eqref{eq:phase-shift}, we obtain
\[
r_{\eta,1}(Tz)=h(z)+i\eta,\qquad
r_{\eta,N+1}(Tz)=h(z)+i\eta-\frac{1}{r_{\eta,N}(z)}.
\]
It follows by induction that
\[
\eta\le\operatorname{Im}r_{\eta,N}(z)\le |r_{\eta,N}(z)|
\le\|h\|_\infty+\eta+\eta^{-1}.
\]
By Cramer's rule,
\[
r_{\eta,N}(z)^{-1}
=t\langle\delta_{-1},(\zeta-H_{\Lambda_N}(z))^{-1}\delta_{-1}\rangle.
\]
Extended by zero to the left half-line, $H_{\Lambda_N}(z)$ converges strongly to the Dirichlet restriction of $H_z$ to that half-line. The resolvent identity and the bound $(t\eta)^{-1}$ on the resolvent norms give convergence of the last matrix element. The upper bound on $|r_{\eta,N}|$ keeps the limit of $r_{\eta,N}^{-1}$ away from zero. Thus $r_{\eta,N}$ converges pointwise to a measurable function $r_\eta$ satisfying \eqref{eq:riccati}.

By $T$-invariance of $\mu$, we have
\[
\begin{aligned}
 \frac1N\sum_{k=1}^N
 \int_{\mathbb T^2}\log|r_{\eta,k}(z)|\,\mathrm d\mu(z)
 &=\frac1N\int_{\mathbb T^2}
 \log|D_N(z)|\,\mathrm d\mu(z)\\
 &=\int_{\mathcal E}\log|\zeta-s|\,
 \mathrm d\nu_{\Lambda_N,\mu}(s)-\log t.
\end{aligned}
\]
By dominated convergence,
\[
 \int_{\mathbb T^2}\log|r_{\eta,k}|\,\mathrm d\mu
 \longrightarrow
 \int_{\mathbb T^2}\log|r_\eta|\,\mathrm d\mu.
\]
Thus the left-hand side has the same limit.
Since $\log|\zeta-\cdot|\in C(\mathcal E)$,
Lemma~\ref{lem:fv-dos} and \eqref{eq:gamma-mu}
imply that the right-hand side converges to
$L_\mu(\zeta)$. This proves \eqref{eq:riccati-gamma}.

Taking imaginary parts in \eqref{eq:riccati} gives
\[
Y_\eta(Tz)-\eta=\frac{Y_\eta(z)}{|r_\eta(z)|^2},\qquad
2\log|r_\eta(z)|=\log Y_\eta(z)-\log(Y_\eta(Tz)-\eta).
\]
By \eqref{eq:riccati-gamma}, $T$-invariance and $-\log(1-s)\ge s$ for $0<s<1$, we obtain
\[
2L_\mu(\zeta)
=\int_{\mathbb T^2}-\log\biggl(1-\frac{\eta}{Y_\eta(Tz)}\biggr)\,\mathrm d\mu(z)
\ge\eta\int_{\mathbb T^2}\frac{\mathrm d\mu(z)}{Y_\eta(z)}.
\qedhere
\]
\end{proof}

\begin{proof}[Proof of Lemma~\ref{lem:conjugacy}]
Disintegrate $\mathrm d\rho(z,w)=\mathrm d\mu(z)\,\mathrm d\sigma_z(w)$. For $w=u+iv\in\mathbb H$, define the positive definite matrix
\[
G(w)=\frac{1}{v}\begin{pmatrix}|w|^2 & u\\ u & 1\end{pmatrix},\qquad S(z)=\int_{\mathbb H}G(w)\,\mathrm d\sigma_z(w).
\]
Since $\det G(w)=1$, $\Tr G(w)=g_{\mathbb H}(w)$ and $G(A\cdot w)=AG(w)A^T$ for every $A\in\mathrm{SL}(2,\mathbb R)$, invariance of $\rho$ yields
\begin{equation}\label{eq:S-cov}
S(Tz)=A(z)S(z)A(z)^T,\qquad \int_{\mathbb T^2}\Tr S(z)\,\mathrm d\mu(z)=\int_{\mathbb T^2\times\mathbb H}g_{\mathbb H}(w)\,\mathrm d\rho(z,w)<\infty.
\end{equation}
By the Cauchy--Schwarz inequality,
\[
\det S=\biggl(\int_{\mathbb H}v\,\mathrm d\sigma_z\biggr)\biggl(\int_{\mathbb H}v^{-1}\,\mathrm d\sigma_z\biggr)+\biggl(\int_{\mathbb H}\frac{u^2}{v}\,\mathrm d\sigma_z\biggr)\biggl(\int_{\mathbb H}\frac{1}{v}\,\mathrm d\sigma_z\biggr)-\biggl(\int_{\mathbb H}\frac{u}{v}\,\mathrm d\sigma_z\biggr)^2\ge 1.
\]
Define $B(z)=S(z)^{1/2}(\det S(z))^{-1/4}$. Then $B(z)$ is real symmetric positive definite with $\det B(z)=1$ and $\Tr(B(z)^2)\le\Tr S(z)$. Taking determinants in \eqref{eq:S-cov} gives $\det S(Tz)=\det S(z)$, whence $B(Tz)^2=A(z)B(z)^2A(z)^T$. Consequently, $R(z)=B(Tz)^{-1}A(z)B(z)$ satisfies $R(z)R(z)^T=I$ and $\det R(z)=1$, proving \eqref{eq:so2-conj}.
\end{proof}

\begin{proof}[Proof of Lemma~\ref{lem:inv-set}]
Since $0<w(z)\le\Tr(B(z)^2)\in L^1(\mu)$, Birkhoff's ergodic theorem yields a finite $T$-invariant limit $w_*(z)$ for $\mu$-almost every $z$. If $h\in L^2(\mathbb T^2)$ is $T$-invariant, its Fourier coefficients satisfy $|\widehat h(k,l+k)|=|\widehat h(k,l)|$ for all $k,l\in\mathbb Z$. For $k\ne 0$, square summability forces $\widehat h(k,l)=0$. Thus every $T$-invariant measurable subset of $\mathbb T^2$ is, modulo null sets, independent of $x$. Choose $K_0\ge 1$ such that $\Omega=(\mathbb T\times Y)\cap\{w_*\le K_0\}$ has positive Haar measure $\beta=|\Omega|>0$ and normalize the restriction of Haar measure to $\Omega$.
\end{proof}

\begin{proof}[Proof of Lemma~\ref{lem:one-shear}]
In the orthonormal basis $\{p_{j_*}/|p_{j_*}|,\,J_0p_{j_*}/|p_{j_*}|\}$, the distinguished shear factor $I+\tau_{j_*}N_{j_*}$ has matrix $\bigl(\begin{smallmatrix}1 & 0\\ \pm s & 1\end{smallmatrix}\bigr)$, whose operator norm is $\sqrt{1+s^2/4}+s/2$. Replacing every other factor $I+\tau_j N_j$ ($j\ne j_*$) by $I$ leaves $\mathrm{SO}(2)$ rotations on both sides of $I+\tau_{j_*}N_{j_*}$ and preserves this norm. Expanding the product of the omitted factors bounds the difference in norm by
\[
(1+s)\Biggl(\prod_{j\ne j_*}(1+|\tau_j|w_j)-1\Biggr)\le(1+s)(e^\lambda-1),
\]
which proves the lemma.
\end{proof}

\section{Spectral criteria and decay estimates}\label{app:spectral}

\begin{proof}[Proof of Lemma~\ref{lem:shnol}]
Let $P(B)=\mathbf 1_B(H)$. Fix $j\in\mathbb Z$ and set
$\mu_j(B)=\langle\delta_j,P(B)\delta_j\rangle$.
For every bounded Borel function $\varphi$ on $\sigma(H)$ and
every $n\in\mathbb Z$, the spectral theorem gives
\[
 |(\varphi(H)\delta_j)(n)|
 \le \|\varphi(H)\delta_j\|_2
 =\|\varphi\|_{L^2(\mu_j)}.
\]
By the Riesz representation theorem, there exist
$u_n\in L^2(\mu_j)$ such that
\[
 (\varphi(H)\delta_j)(n)
 =\int_{\sigma(H)}\varphi(E)u_n(E)\,\mathrm d\mu_j(E),
 \qquad \|u_n\|_{L^2(\mu_j)}\le1.
\]
Taking $n=j$ gives $u_j=1$ $\mu_j$-almost everywhere.

Write $(Hu)(n)=tu(n-1)+V_nu(n)+tu(n+1)$.
Applying the preceding identity to $E\mapsto E\varphi(E)$ yields
\[
 \int_{\sigma(H)}\varphi(E)
 \bigl[tu_{n-1}(E)+(V_n-E)u_n(E)+tu_{n+1}(E)\bigr]
 \,\mathrm d\mu_j(E)=0.
\]
Since $\varphi$ is arbitrary and $\mathbb Z$ is countable,
$u(E)=(u_n(E))_{n\in\mathbb Z}$ solves $Hu(E)=Eu(E)$
at every site for $\mu_j$-almost every $E$.
By Tonelli's theorem,
\[
 \int_{\sigma(H)}\sum_{n\in\mathbb Z}
 \frac{|u_n(E)|^2}{(1+|n|)^2}\,\mathrm d\mu_j(E)
 \le\sum_{n\in\mathbb Z}\frac1{(1+|n|)^2}<\infty.
\]
Thus, for $\mu_j$-almost every $E$,
\[
 u_j(E)=1,\qquad
 |u_n(E)|\le \mathrm C(H,j,E)(1+|n|),\quad n\in\mathbb Z.
\]

By hypothesis, $u(E)\in\ell^2(\mathbb Z)$ for $\mu_j$-almost
every $E\in S$. Hence, writing $\sigma_{\mathrm p}(H)$ for
the set of eigenvalues of $H$, we obtain
\[
 \|P(S\setminus\sigma_{\mathrm p}(H))\delta_j\|_2^2
 =\mu_j(S\setminus\sigma_{\mathrm p}(H))=0
 \qquad (j\in\mathbb Z).
\]
Since $\{\delta_j\}_{j\in\mathbb Z}$ is an orthonormal basis
and $\sigma_{\mathrm p}(H)$ is countable,
the spectral theorem gives the orthogonal decomposition
\[
 \Ran P(S)=
 \bigoplus_{E\in S\cap\sigma_{\mathrm p}(H)}\ker(H-E).
 \qedhere
\]
\end{proof}

\begin{proof}[Proof of Lemma~\ref{lem:exp-comp}]
For $\epsilon>0$, define $v_\epsilon(n)=e^{-c|n|}+\epsilon e^{c|n|}$. Since $u$ is bounded, the ratio $|u(n)|/v_\epsilon(n)$ attains its maximum on $\mathbb Z$ and $v_\epsilon(m\pm(N+1))\le e^{c(N+1)}v_\epsilon(m)$ for every $m\in\mathbb Z$ and $N\ge 0$. If a maximizing site $m$ lay outside a fixed finite interval $[-R,R]$ (with $R$ independent of $\epsilon$), the assumed inequality would yield
\[
1\le 2e^{-(L-c)N+o(N)+c}<1,
\]
a contradiction. Thus every maximizer lies in $[-R,R]$, whence $|u(n)|\le\bigl(\max_{|j|\le R}|u(j)|e^{c|j|}\bigr)v_\epsilon(n)$ for all $n\in\mathbb Z$. Letting $\epsilon\downarrow 0$ proves the lemma.
\end{proof}

\begin{proof}[Proof of Lemma~\ref{lem:transfer-upper}]
Write $p_B=p_B(E)$. For $m=k-h+1\ge 2$, the determinant recurrence gives
\[
P_{[h,k]}=\begin{pmatrix}p_{[h,k]} & -p_{[h+1,k]}\\ p_{[h,k-1]} & -p_{[h+1,k-1]}\end{pmatrix},
\]
while for $m=1$, $P_{[h,h]}=\mathcal{A}_h(E)=\bigl(\begin{smallmatrix}p_{[h,h]} & -1\\ 1 & 0\end{smallmatrix}\bigr)$. Applying \eqref{eq:det-upper} to each entry yields $\|P_{[h,k]}\|\le\exp(mL+\mathrm C_{\mathrm{tr}}m^{1-b})$. Since $\det P_{[h,k]}=1$, the singular values of $P_{[h,k]}$ are reciprocal, so $\|P_{[h,k]}^{-1}\|=\|P_{[h,k]}\|$.
\end{proof}

\begin{proof}[Proof of Lemma~\ref{lem:no-ac}]
Choose $y_*\in\mathbb T$ such that $jy_*+j^2\alpha\notin\mathbb Z$ for every $j\in\mathbb Z\setminus\{0\}$. Write $T_\alpha^n z=(x_n,y_n)$ with $0\le x_n<1$. By equidistribution (see the proof of Lemma~\ref{lem:adjacent-returns}), choose two subsequences along which $y_n\to y_*$ and $x_n\to0^+$ or $x_n\to1^-$, respectively. The corresponding right limits $W_0,W_1$ of $H_z$ satisfy
\[
(W_1-W_0)u=J_f u(0)\delta_0,\qquad u\in\ell^2(\mathbb Z).
\]
If the right half-line restriction of $H_z$ had nonzero absolutely continuous spectrum, then Remling's theorem \cite[Theorem~1.4]{Rem11} (applied after dividing by $t$) would imply that both bounded right limits $W_0,W_1$ are reflectionless on a common Borel set $S\subset\mathbb R$ of positive Lebesgue measure. Writing $h_k(\zeta)=\langle\delta_0,(W_k-\zeta)^{-1}\delta_0\rangle$ for $k=0,1$ and $\zeta\in\mathbb H$, reflectionlessness gives $\operatorname{Re} h_k(E+i0)=0$ for almost every $E\in S$, while the boundary values are finite and nonzero almost everywhere because $h_k$ and $-1/h_k$ are Herglotz functions. By the rank-one resolvent identity,
\[
h_1=\frac{h_0}{1+J_f h_0},\qquad \frac{1}{h_1}-\frac{1}{h_0}=J_f.
\]
Taking real parts on $S$ yields $0=J_f>0$, a contradiction. Reflection treats the left half-line. Since cutting the hopping bond between $-1$ and $0$ is a rank-two self-adjoint perturbation, the Kato--Rosenblum theorem \cite{Kat57,Ros57} proves that $H_z$ has trivial absolutely continuous subspace.
\end{proof}

\begin{proof}[Proof of Lemma~\ref{lem:fv-approx}]
We have $\|u|_C\|_2=O(N^{r+1/2})$ and
\[
 (E+i\eta-H_C(z))u|_C
 =i\eta u|_C+tu(-N-1)\delta_{-N}+tu(N+1)\delta_N.
\]
Apply $(E+i\eta-H_C(z))^{-1}$ and evaluate at $n_0$.
By \eqref{eq:gen-greens} with $R_0=|n_0|$, the boundary
terms are $o(1)$ since $L_\alpha(E)>0$.
Let $\{\varphi_j\}$ be an orthonormal eigenbasis of $H_C(z)$
with eigenvalues $e_j$. Then
\[
 u(n_0)=o(1)+\sum_j
 \frac{i\eta\,\varphi_j(n_0)
 \langle\varphi_j,u|_C\rangle}{E+i\eta-e_j}.
\]
By Cauchy--Schwarz, the terms with $|E-e_j|>\rho$
have total modulus at most
\[
 \frac{\eta}{\rho}\|u|_C\|_2
 =O(N^{p-B_0+r+1/2})=o(1).
\]
If $|\varphi_j(n_0)|<N^{-s}$ for all $j$ with
$|E-e_j|\le\rho$, the remaining terms have total modulus
at most
\[
 N^{-s}\sqrt{2N+1}\,\|u|_C\|_2
 =O(N^{r+1-s})=o(1),
\]
contradicting $u(n_0)\ne0$.
\end{proof}
\section{Determinant comparison and approximation}\label{app:det}

\begin{proof}[Proof of Lemma~\ref{lem:j-form}]
Since $P^{*}JP\ge J$, we have $m(P)\ge 1$. Taking the unit vector $v=\frac{1}{\sqrt{2}}(1,-i)^{T}$, which satisfies $Jv=v$ and hence $v^{*}Jv=1$, and using $\|J\|=1$, we obtain
\[
m(P)^{2}\le v^{*}P^{*}JPv\le |Pv|^{2}\le \|P\|^{2}.
\]
For any two such matrices $P_{1},P_{2}$, we have $(P_{2}P_{1})^{*}J(P_{2}P_{1})\ge P_{1}^{*}JP_{1}\ge J$. Hence, for every $v$ with $v^{*}Jv>0$, $(P_{1}v)^{*}J(P_{1}v)\ge v^{*}Jv>0$ and
\[
\frac{(P_{2}P_{1}v)^{*}J(P_{2}P_{1}v)}{v^{*}Jv}
=\frac{(P_{2}P_{1}v)^{*}J(P_{2}P_{1}v)}{(P_{1}v)^{*}J(P_{1}v)}
\cdot\frac{(P_{1}v)^{*}J(P_{1}v)}{v^{*}Jv}
\ge m(P_{2})^{2}m(P_{1})^{2}.
\]
Taking the infimum over $v^{*}Jv>0$ yields $m(P_{2}P_{1})\ge m(P_{2})m(P_{1})$.

Since $D\ge 0$, for every $k\ge 0$ the inequality $v^{*}Dv\ge kv^{*}Jv$ holds automatically whenever $v^{*}Jv\le 0$, and therefore
\[
D-kJ\ge 0 \iff k\le \inf_{v^{*}Jv>0}\frac{v^{*}Dv}{v^{*}Jv}=m(P)^{2}-1.
\]
Using $J^{2}=I_{2}$, $\det J=-1$, and $\det P=1$, we have
\[
1=\det(JP^{*}JP)=\det(I_{2}+JD)=1+\operatorname{Tr}(JD)-\det D,
\]
so $\operatorname{Tr}(JD)=\det D$ and
\[
\det(D-kJ)=-\det(JD-kI_{2})=(1+k)\det D-k^{2}.
\]
Because $D-kJ$ is Hermitian with $\operatorname{Tr}(D-kJ)=\operatorname{Tr} D\ge 0$, we have 
$$D-kJ\ge 0\iff \det(D-kJ)\ge 0\iff k^{2}\le (1+k)\det D.$$
For $k\ge 0$, this quadratic inequality holds precisely on $[0,k_{\max}]$, where $k_{\max}\ge 0$ is the unique nonnegative root of $k^{2}=(1+k)\det D$. Thus $m(P)^{2}-1=k_{\max}$, which gives $$(m(P)^{2}-1)^{2}=m(P)^{2}\det D.$$
Since $m(P)\ge 1$, it follows that
\[
2\sinh(\log m(P))=m(P)-m(P)^{-1}=\sqrt{\det D},
\]
proving \eqref{eq:mP-formula}.
\end{proof}

\begin{proof}[Proof of Lemma~\ref{lem:det-comp}]
Fix $\delta>0$ and $N\ge2$. Write $H=H_{[0,N-1]}(z)$,
$W=\diag(W_0,\ldots,W_{N-1})$ and, for $0\le s\le\eta$, set
\[
 Z_s=(E+i\delta)I_N-H+isW,\qquad R_s=Z_s^{-1}.
\]
Since $\operatorname{Im}Z_s=\delta I_N+sW\ge\delta I_N$,
\[
 \|R_s\|\le\delta^{-1},\qquad
 B_s:=-\operatorname{Im}R_s
 =R_s^*(\delta I_N+sW)R_s>0.
\]

\emph{Averaged determinant comparison.}
For $\operatorname{Im}Z>0$, define
\[
 \Theta(Z)=\sum_{j=1}^N\arg\lambda_j(Z),
 \qquad 0<\arg\lambda_j(Z)<\pi,
\]
where the eigenvalues are counted with algebraic multiplicity.
Then $\Theta$ is a continuous argument of $\det Z$.
For fixed $y$, set
\[
 \mathcal S(y)=\{x\in\mathbb T:
 q_j(x,y)\in\{0\}\cup\partial I_0
 \text{ for some }0\le j<N\}.
\]
For fixed $s$, on each component of
$\mathbb T\setminus\mathcal S(y)$,
$W$ is constant and $Z_s$ is Lipschitz in $x$.
Since $|\det Z_s|\ge\delta^N$, $\Theta(Z_s)$ is absolutely
continuous there. By \eqref{eq:fprime-lower},
$\partial_x H\ge aW$ almost everywhere. Jacobi's formula gives
\begin{align*}
 \partial_s\log|\det Z_s|
 &=\operatorname{Re}\Tr(iR_sW)=\Tr(B_sW)\ge0,\\
 \partial_x\Theta(Z_s)
 &=-\operatorname{Im}\Tr(R_s\partial_x H)
 =\Tr(B_s\partial_x H)
 \ge a\,\partial_s\log|\det Z_s|.
\end{align*}

At each $x_*\in\mathcal S(y)$, change the diagonal entries
one at a time. A real increment is $J_f$, and an imaginary
increment is $\pm is$. Reverse the latter step if necessary.
With $Z$ the initial matrix of the oriented step and
$h\in\{J_f,is\}$, set
\[
 Z(\tau)=Z+\tau h\delta_j\delta_j^*,\qquad
 r=(Z^{-1})_{jj},\qquad 0\le\tau\le1.
\]
Along this segment $\operatorname{Im}Z(\tau)\ge\delta I_N$.
By the matrix determinant lemma,
\[
 \frac{\det Z(\tau)}{\det Z}=1+\tau hr,\qquad
 \operatorname{Im}r<0.
\]
For $0<\tau\le1$,
\[
 \operatorname{Im}(1+\tau J_fr)<0,\qquad
 \operatorname{Re}(1+\tau isr)=1-\tau s\operatorname{Im}r\ge1.
\]
Thus $\Theta(Z(\tau))-\Theta(Z)$ equals the principal argument
of $1+\tau hr$ by continuity from $\tau=0$. Its absolute value
is less than $\pi$ for a real step and less than $\pi/2$
for an imaginary step. Each $V_j$ jumps once and each $W_j$
at most twice per period. Hence, by periodicity,
\[
 0\le a\int_{\mathbb T}\partial_s\log|\det Z_s|\,\mathrm dx
 \le\int_{\mathbb T}\partial_x\Theta(Z_s)\,\mathrm dx
 =-\sum_{x_*\in\mathcal S(y)}\Delta_{x_*}\Theta(Z_s)
 \le N\pi+2N\frac{\pi}{2}=2\pi N,
\]
where $\Delta_{x_*}$ denotes the right limit minus the left limit.
Integrating in $s$ and $y$ and applying Tonelli's theorem gives
\begin{equation}\label{eq:det-ratio-bound}
 0\le\int_{\mathbb T^2}
 \log\frac{|\det Z_\eta|}{|\det Z_0|}\,\mathrm dz
 \le\frac{2\pi N\eta}{a}.
\end{equation}

\emph{Passage to the Lyapunov exponent.}
The determinant recurrence and Jacobi's complementary minor
identity give
\begin{equation}\label{eq:P-minor-id}
 P_N^{\delta,\eta}
 =t^{-N}\det Z_\eta
 \begin{pmatrix}
  1 & -t(R_\eta)_{00}\\
  t(R_\eta)_{N-1,N-1} & -t^2\det(R_\eta)_{\{0,N-1\}}
 \end{pmatrix},
\end{equation}
where $(R_\eta)_{\{0,N-1\}}$ is the principal submatrix
indexed by $\{0,N-1\}$. Since $\|R_\eta\|\le\delta^{-1}$,
we have $|\det(R_\eta)_{\{0,N-1\}}|\le\delta^{-2}$.
Using the Frobenius norm bound $\|A\|^2\le\Tr(A^*A)$
in \eqref{eq:P-minor-id} gives
\[
 \|P_N^{\delta,\eta}\|
 \le t^{-N}|\det Z_\eta|(1+t^2/\delta^2),
 \qquad
 t^{-N}|\det Z_0|=|e_1^T P_N^{\delta,0}e_1|
 \le\|P_N^{\delta,0}\|.
\]

Take $N=kn$ with $k\ge2$. By Lemma~\ref{lem:j-form},
\[
 \prod_{\ell=0}^{k-1}
 m\bigl(P_n^{\delta,\eta}(T_\alpha^{\ell n}z)\bigr)
 \le m(P_N^{\delta,\eta}(z))\le\|P_N^{\delta,\eta}(z)\|.
\]
By $T_\alpha$-invariance of Haar measure and
\eqref{eq:det-ratio-bound},
\begin{align*}
 \frac1n\int_{\mathbb T^2}\log m(P_n^{\delta,\eta})\,\mathrm dz
 &\le\frac1N\int_{\mathbb T^2}
 \log\|P_N^{\delta,\eta}\|\,\mathrm dz\\
 &\le\frac1N\int_{\mathbb T^2}
 \log\|P_N^{\delta,0}\|\,\mathrm dz
 +\frac{2\pi\eta}{a}+\frac{\log(1+t^2/\delta^2)}{N}.
\end{align*}
Since $P_N^{\delta,0}=A_{E+i\delta}^{(N)}(z)$,
letting $k\to\infty$ with $n$ and $\delta$ fixed yields
\[
 \frac1n\int_{\mathbb T^2}
 \log m(P_n^{\delta,\eta})\,\mathrm dz
 \le L_\alpha(E+i\delta)+\frac{2\pi\eta}{a}.
\]
By \eqref{eq:mP-formula},
$0\le\log m(P_n^{\delta,\eta})\to\log m(P_n^{0,\eta})$
pointwise as $\delta\downarrow0$. Fatou's lemma and
\eqref{eq:gamma-mu} now give \eqref{eq:imag-pot-bound}.
\end{proof}

\begin{proof}[Proof of Lemma~\ref{lem:det-lower}]
The first inequality is immediate if $B_0$ is singular. Otherwise, by Sylvester's determinant identity $\det(I+AB)=\det(I+BA)$,
\[
\frac{|\det(B_0+i\eta W)|}{|\det B_0|}
=\bigl|\det(I+i\eta B_0^{-1}W)\bigr|
=\bigl|\det\bigl(I+i\eta W^{1/2}B_0^{-1}W^{1/2}\bigr)\bigr|.
\]
Since $W^{1/2}B_0^{-1}W^{1/2}$ is self-adjoint, its eigenvalues $\lambda_r$ are real, and hence
\[
\frac{|\det(B_0+i\eta W)|}{|\det B_0|}
=\prod_r(1+\eta^2\lambda_r^2)^{1/2}\ge 1.
\]

Next, set $h_j^{(\eta)}=e_1^T P_j^{0,\eta}$ and
$D_n=(P_n^{0,\eta})^*JP_n^{0,\eta}-J$.
Taking $\delta=0$ in \eqref{eq:P-J-pos}, we obtain
\[
 D_n=\frac{2\eta}{t}\sum_{j=0}^{n-1}W_j (h_j^{(\eta)})^*h_j^{(\eta)}.
\]
Applying the Cauchy--Binet formula, we get
\[
\det D_n=\biggl(\frac{2\eta}{t}\biggr)^2\sum_{0\le i<j<n}W_i W_j\biggl|\det\begin{pmatrix}h_i^{(\eta)}\\ h_j^{(\eta)}\end{pmatrix}\biggr|^2.
\]
For $0\le i<j<n$, using $P_j^{0,\eta}=\mathcal{A}_{j-1}^{0,\eta}\cdots \mathcal{A}_i^{0,\eta}P_i^{0,\eta}$ and $\det P_i^{0,\eta}=1$, we obtain
\[
\biggl|\det\begin{pmatrix}h_i^{(\eta)}\\ h_j^{(\eta)}\end{pmatrix}\biggr|
=\biggl|\det\begin{pmatrix}e_1^T\\ e_1^T \mathcal{A}_{j-1}^{0,\eta}\cdots \mathcal{A}_i^{0,\eta}\end{pmatrix}\biggr|
=\bigl|e_1^T \mathcal{A}_{j-1}^{0,\eta}\cdots \mathcal{A}_i^{0,\eta}e_2\bigr|.
\]
Since $\mathcal{A}_i^{0,\eta}e_2=-e_1$, this equals $1=|D_{(i,i+1)}(E)|$ when $j=i+1$. For $j\ge i+2$, the determinant recurrence for the $(1,1)$-entry and the first part of the lemma (with $B_0=E-H_{(i,j)}$ and $W_{(i,j)}=\operatorname{diag}(W_k)_{k\in(i,j)}$) give
\[
\bigl|e_1^T \mathcal{A}_{j-1}^{0,\eta}\cdots \mathcal{A}_i^{0,\eta}e_2\bigr|
=\bigl|e_1^T \mathcal{A}_{j-1}^{0,\eta}\cdots \mathcal{A}_{i+1}^{0,\eta}e_1\bigr|
=t^{-(j-i-1)}\bigl|\det\bigl(E-H_{(i,j)}+i\eta W_{(i,j)}\bigr)\bigr|
\ge |D_{(i,j)}(E)|.
\]
Substituting this bound into the Cauchy--Binet identity proves \eqref{eq:det-Dn-lower}.
\end{proof}

\begin{proof}[Proof of Lemma~\ref{lem:cont-superadd}]
For $0\le i<j<n$, $D_{(i,j)}(E)$ is the $(1,1)$-entry
of a transfer product of length $j-i-1$. By \eqref{eq:U-def},
$|D_{(i,j)}(E)|\le U^{j-i-1}$. Hence, for $n\ge2$,
\[
 0\le G_n\le\binom{n}{2}^{1/2}U^{n-2}\le nU^n,
 \qquad 0\le A_n\le U^n.
\]
Fix $(\alpha,E)\in\mathbb T\times\mathcal E$.
Outside the null set
\[
 \bigcup_{j=0}^{n-1}
 \{z\in\mathbb T^2:q_j^\alpha(z)\in\{0\}\cup\partial I_0\},
\]
$G_n(z;\cdot,\cdot)$ is continuous at $(\alpha,E)$.
Dominated convergence gives the continuity of $A_n$,
so $A_n^*$ is attained by compactness.

For real symmetric $2\times2$ matrices $B,C\ge0$,
choose an orthonormal basis in which
$B=\diag(b_1,b_2)$ and write $C=(c_{ij})$.
Since $c_{11}c_{22}\ge\det C$,
\[
 \det(B+C)=\det B+\det C+b_1c_{22}+b_2c_{11}
 \ge\bigl(\sqrt{\det B}+\sqrt{\det C}\bigr)^2.
\]
Since
\[
 W_{n+j}(z)=W_j(T_\alpha^n z),\qquad
 h_{n+j}(z)=h_j(T_\alpha^n z)\mathcal T_n(z),
\]
we have, for $n,m\ge1$,
\[
 Q_{n+m}(z)=Q_n(z)+
 \mathcal T_n(z)^T Q_m(T_\alpha^n z)\mathcal T_n(z).
\]
Using $\det\mathcal T_n=1$ and $G_j=\sqrt{\det Q_j}$
from the proof of Lemma~\ref{lem:pointwise-growth},
we obtain
\[
 G_{n+m}(z)\ge G_n(z)+G_m(T_\alpha^n z).
\]
Integrating over $\mathbb T^2$ and using the
$T_\alpha$-invariance of $\mathrm dz$
gives \eqref{eq:superadd}.
\end{proof}

\begin{proof}[Proof of Lemma~\ref{lem:grid-approx}]
Fix $n\ge2$. For $s=x,y,\alpha$ in $[0,1)$, set
$\widetilde s=P^{-1}\lfloor Ps\rfloor$ and write
$\widetilde z=(\widetilde x,\widetilde y)$,
$\widetilde E=\max\{E_r:E_r\le E\}$. Define
\[
 A_{n,P}(\alpha,E)
 :=\frac1n\int_{\mathbb T^2}
 G_n(\widetilde z;\widetilde\alpha,\widetilde E)\,\mathrm dz
 =\frac1{nP^2}\sum_{p,q=0}^{P-1}
 G_n\bigl((p/P,q/P);\widetilde\alpha,\widetilde E\bigr).
\]
Since $(\widetilde\alpha,\widetilde E)$ ranges over the full grid,
$\widehat A_n=\inf_{\mathbb T\times\mathcal E}A_{n,P}$.

Let $\Delta$ denote the change under rounding. For $0\le j<n$,
\[
 |\Delta(x+jy+j^2\alpha)|
 \le\frac{1+j+j^2}{P}\le\frac{d_n}{P},
 \qquad |\Delta E|\le\frac{L_{\mathcal E}}{P}.
\]
For fixed $\alpha$, set
\[
 \mathcal B=\bigcup_{j=0}^{n-1}
 \left\{z\in\mathbb T^2:
 \dist_{\mathbb T}\bigl(q_j^\alpha(z),\{0\}\cup\partial I_0\bigr)
 \le\frac{d_n}{P}\right\}.
\]
Each $q_j^\alpha$ is Haar distributed and
$\{0\}\cup\partial I_0$ contains at most three points. Hence
$|\mathcal B|\le6nd_n/P$. By Lemma~\ref{lem:cont-superadd},
both values of $G_n/n$ lie in $[0,U^n]$, so
\[
 \frac1n\int_{\mathcal B}|\Delta G_n|\,\mathrm dz
 \le U^n|\mathcal B|\le\frac{6nd_nU^n}{P}.
\]

For $z\notin\mathcal B$, rounding preserves all $W_j$ and
does not cross the jump of $f$. Thus
\[
 \|\Delta \mathcal{A}_j^{0,0}\|
 \le\frac{|\Delta E|+|\Delta V_j|}{t}
 \le\frac{L_{\mathcal E}+Md_n}{Pt}.
\]
Since $D_{(i,j)}$ is the $(1,1)$-entry of
$\mathcal{A}_{j-1}^{0,0}\cdots \mathcal{A}_{i+1}^{0,0}$,  it follows from
\eqref{eq:U-def} that
\[
 |\Delta D_{(i,j)}|
 \le\sum_{k=i+1}^{j-1}
 U^{j-1-k}\|\Delta \mathcal{A}_k^{0,0}\|U^{k-i-1}
 \le\frac{nU^{n-1}(L_{\mathcal E}+Md_n)}{Pt}.
\]
By the reverse triangle inequality in \eqref{eq:Gn-def}, we have
\[
 \frac{|\Delta G_n|}{n}
 \le\frac1n\left(\sum_{0\le i<j<n}
 W_iW_j|\Delta D_{(i,j)}|^2\right)^{1/2}
 \le\max_{0\le i<j<n}|\Delta D_{(i,j)}|.
\]
Combining the two estimates and using $P\ge nH_n$, we obtain
\begin{align*}
 |\widehat A_n-A_n^*|
 &\le\sup_{(\alpha,E)\in\mathbb T\times\mathcal E}
 |A_{n,P}(\alpha,E)-A_n(\alpha,E)|\\
 &\le\frac{6nd_nU^n}{P}
 +\frac{nU^{n-1}(L_{\mathcal E}+Md_n)}{Pt}
 \le\frac{H_n}{P}\le\frac1n.\qedhere
\end{align*}
\end{proof}

\section*{Competing interests}

The authors declare that they have no conflict of interest.



\section*{Data availability}

The manuscript has no associated data.

\section*{AI statement}

The authors declare that the main ideas of this paper are their own. ChatGPT 6.2 Astra (OpenAI) was used to assist with literature searches, language editing, and checking calculations and mathematical arguments. The authors reviewed and verified all AI-assisted material included in the paper and take full responsibility for the accuracy, originality, and integrity of the entire paper.


\begin{thebibliography}{99}
\setlength{\itemsep}{2pt plus 1pt}

\bibitem{Bou00}
J.~Bourgain,
\emph{Positive Lyapounov exponents for most energies},
in Geometric Aspects of Functional Analysis, Lecture Notes in Math. \textbf{1745}, Springer, 2000, 37--66.

\bibitem{Bou02a}
J.~Bourgain,
\emph{Estimates on Green's functions, localization and the quantum kicked rotor model},
Ann. of Math. (2) \textbf{156} (2002), 249--294.

\bibitem{Bou02b}
J.~Bourgain,
\emph{On the spectrum of lattice Schr\"odinger operators with deterministic potential},
J. Anal. Math. \textbf{87} (2002), 37--75.

\bibitem{Bou02c}
J.~Bourgain,
\emph{On the spectrum of lattice Schr\"odinger operators with deterministic potential (II)},
J. Anal. Math. \textbf{88} (2002), 221--254.

\bibitem{Bou05}
J.~Bourgain,
\emph{Green's Function Estimates for Lattice Schr\"odinger Operators and Applications},
Ann. of Math. Stud. \textbf{158}, Princeton University Press, 2005.

\bibitem{BGS01}
J.~Bourgain, M.~Goldstein and W.~Schlag,
\emph{Anderson localization for Schr\"odinger operators on $\mathbb Z$ with potentials given by the skew-shift},
Comm. Math. Phys. \textbf{220} (2001), 583--621.

\bibitem{CSW26}
H.~Cao, Y.~Shi and P.~Wang,
\emph{Localization for Lipschitz monotone quasi-periodic operators
with power-law hopping},
arXiv:2611.17799 (2026).

\bibitem{CSZ25}
H.~Cao, Y.~Shi and Z.~Zhang,
\emph{Localization for Lipschitz monotone quasi-periodic
Schr\"odinger operators on $\mathbb Z^d$ via Rellich functions analysis},
Comm. Math. Phys. \textbf{406} (2025), no.~5, Paper No.~102.

\bibitem{CCIF79}
G.~Casati, B.~V.~Chirikov, F.~M.~Izraelev and J.~Ford,
\emph{Stochastic behavior of a quantum pendulum under a periodic perturbation},
in Stochastic Behavior in Classical and Quantum Hamiltonian Systems,
G.~Casati and J.~Ford (eds.), Lecture Notes in Phys. \textbf{93}, Springer, Berlin, 1979, 334--352.

\bibitem{DT97}
M.~Drmota and R.~F.~Tichy,
\emph{Sequences, Discrepancies and Applications},
Lecture Notes in Math. \textbf{1651},
Springer-Verlag, Berlin, 1997.
\bibitem{FGP82}
S.~Fishman, D.~R.~Grempel and R.~E.~Prange,
\emph{Chaos, quantum recurrences, and Anderson localization},
Phys. Rev. Lett. \textbf{49} (1982), 509--512.

\bibitem{GK91}
S.~W.~Graham and G.~Kolesnik,
\emph{Van der Corput's Method of Exponential Sums},
London Math. Soc. Lecture Note Ser. \textbf{126},
Cambridge University Press, Cambridge, 1991.

\bibitem{GPF84}
D.~R.~Grempel, R.~E.~Prange and S.~Fishman,
\emph{Quantum dynamics of a nonintegrable system},
Phys. Rev. A \textbf{29} (1984), 1639--1647.

\bibitem{GF88}
M.~Griniasty and S.~Fishman,
\emph{Localization by pseudorandom potentials in one dimension},
Phys. Rev. Lett. \textbf{60} (1988), 1334--1337.

\bibitem{HLS20a}
R.~Han, M.~Lemm and W.~Schlag,
\emph{Effective multi-scale approach to the Schr\"odinger cocycle over a skew-shift base},
Ergodic Theory Dynam. Systems \textbf{40} (2020), 2788--2853.

\bibitem{HLS20b}
R.~Han, M.~Lemm and W.~Schlag,
\emph{Weyl sums and the Lyapunov exponent for the skew-shift Schr\"odinger cocycle},
J. Spectr. Theory \textbf{10} (2020), 1139--1172.

\bibitem{HJ71}
D.~C.~Herbert and R.~Jones,
\emph{Localized states in disordered systems},
J. Phys. C: Solid State Phys. \textbf{4} (1971), 1145--1161.

\bibitem{JK19}
S.~Jitomirskaya and I.~Kachkovskiy,
\emph{All couplings localization for quasiperiodic operators with monotone potentials},
J. Eur. Math. Soc. \textbf{21} (2019), 777--795.

\bibitem{JK24}
S.~Jitomirskaya and I.~Kachkovskiy,
\emph{Sharp arithmetic localization for quasiperiodic operators with monotone potentials},
arXiv:2407.00703 (2024).

\bibitem{JLS26}
S.~Jitomirskaya, N.~Levi and T.~Stoiber,
\emph{(Sharp arithmetic) localization beyond transversality},
arXiv:2610.17139 (2026).

\bibitem{Kac19}
I.~Kachkovskiy,
\emph{Localization for quasiperiodic operators with unbounded monotone potentials},
J. Funct. Anal. \textbf{277} (2019), 3467--3490.

\bibitem{KPS22}
I.~Kachkovskiy, L.~Parnovski and R.~Shterenberg,
\emph{Convergence of perturbation series for unbounded monotone quasiperiodic operators},
Adv. Math. \textbf{409} (2022), Part B, Paper No.~108647.

\bibitem{KPS25}
I.~Kachkovskiy, L.~Parnovski and R.~Shterenberg,
\emph{Perturbative diagonalization and spectral gaps of quasiperiodic operators
on $\ell^2(\mathbb Z^d)$ with monotone potentials},
Comm. Math. Phys. \textbf{406} (2025), no.~6, Paper No.~125.

\bibitem{Kat57}
T.~Kato,
\emph{Perturbation of continuous spectra by trace class operators},
Proc. Japan Acad. \textbf{33} (1957), 260--264.

\bibitem{Kru12}
H.~Kr\"uger,
\emph{An explicit skew-shift Schr\"odinger operator with positive Lyapunov exponent at small coupling},
arXiv:1206.1362 (2012).

\bibitem{MRBSR95}
F.~L.~Moore, J.~C.~Robinson, C.~F.~Bharucha, B.~Sundaram and M.~G.~Raizen,
\emph{Atom optics realization of the quantum $\delta$-kicked rotor},
Phys. Rev. Lett. \textbf{75} (1995), 4598--4601.

\bibitem{Rem11}
C.~Remling,
\emph{The absolutely continuous spectrum of Jacobi matrices},
Ann. of Math. (2) \textbf{174} (2011), 125--171.

\bibitem{Ros57}
M.~Rosenblum,
\emph{Perturbation of the continuous spectrum and unitary equivalence},
Pacific J. Math. \textbf{7} (1957), 997--1010.

\bibitem{SY20}
J.~Shi and X.~Yuan,
\emph{Anderson localization for Jacobi matrices associated with high-dimensional skew shifts},
Chin. Ann. Math. Ser. B \textbf{41} (2020), 495--510.

\bibitem{SY21}
J.~Shi and X.~Yuan,
\emph{Anderson localization for a generalized Maryland model with potentials given by skew shifts},
J. Spectr. Theory \textbf{11} (2021), 1297--1311.

\bibitem{Shi23}
Y.~Shi,
\emph{Localization for almost-periodic operators with power-law long-range
hopping: a Nash--Moser iteration type reducibility approach},
Comm. Math. Phys. \textbf{402} (2023), 1765--1806.

\bibitem{SW26}
Y.~Shi and L.~Wen,
\emph{All coupling Anderson localization in the quantum kicked rotor model},
arXiv:2611.18320 (2026).

\bibitem{Tao19}
K.~Tao,
\emph{Non-perturbative positive Lyapunov exponent of Schr\"odinger equations and its applications to skew-shift mapping},
J. Differential Equations \textbf{266} (2019), 3559--3579.

\bibitem{Teschl00}
G.~Teschl,
\emph{Jacobi Operators and Completely Integrable Nonlinear Lattices},
Mathematical Surveys and Monographs \textbf{72}, American Mathematical Society, Providence, RI, 2000.

\bibitem{Tho72}
D.~J.~Thouless,
\emph{A relation between the density of states and range of localization for one dimensional random systems},
J. Phys. C: Solid State Phys. \textbf{5} (1972), 77--81.

\end{thebibliography}
\end{document}